\documentclass[11pt,reqno]{amsart}
\usepackage{amssymb,mathrsfs,graphicx,subfigure, enumerate}
\usepackage{amsmath,amsfonts,amssymb,amscd,amsthm,bbm}
\usepackage{extpfeil}
\usepackage{graphicx,colortbl}
\usepackage{float}
\usepackage{epsfig}
\usepackage{caption}
\usepackage{hyperref}
\usepackage{bm}
\graphicspath{{Figure/}}
\allowdisplaybreaks
\usepackage{comment}
\usepackage[margin=1in]{geometry}

\makeatletter
\@namedef{subjclassname@2020}{\textup{2020} Mathematics Subject Classification}
\makeatother

\title[]{Asymptotic Stability of Composite Waves and Relaxation Limit for the Navier--Stokes--Cattaneo--Christov System}

\author[Kang]{Moon-Jin Kang}
\address[Moon-Jin Kang]{\newline Department of Mathematical Sciences \newline Korea Advanced Institute of Science and Technology, Daejeon  34141, Republic of Korea}
\email{moonjinkang@kaist.ac.kr}

\author[Kim]{Nayeon Kim}
\address[Nayeon Kim]{\newline Department of Mathematical Sciences \newline Korea Advanced Institute of Science and Technology, Daejeon  34141, Republic of Korea}
\email{ny2347@kaist.ac.kr}

\author[Oh]{HyeonSeop Oh}
\address[HyeonSeop Oh]{\newline Department of Mathematical Sciences \newline Korea Advanced Institute of Science and Technology, Daejeon  34141, Republic of Korea}
\email{ohs2509@kaist.ac.kr}

\author[Ueda]{Yoshihiro Ueda}
\address[Yoshihiro Ueda]{\newline Faculty of Maritime Sciences, \newline Kobe University, Kobe 658-0022, Japan}
\email{ueda@maritime.kobe-u.ac.jp}
\date{\today}

\allowdisplaybreaks

\begin{document}
	\newtheorem{theorem}{Theorem}[section]
	\newtheorem{lemma}{Lemma}[section]
	\newtheorem{corollary}{Corollary}[section]
	\newtheorem{proposition}{Proposition}[section]
	\newtheorem{remark}{Remark}[section]
	\newtheorem{definition}{Definition}[section]
	
	\renewcommand{\theequation}{\thesection.\arabic{equation}}
	\renewcommand{\thetheorem}{\thesection.\arabic{theorem}}
	\renewcommand{\thelemma}{\thesection.\arabic{lemma}}
	\newcommand{\bbr}{\mathbb R}
	\newcommand{\bbz}{\mathbb Z}
	\newcommand{\bbn}{\mathbb N}
	\newcommand{\bbs}{\mathbb S}
	\newcommand{\bbp}{\mathbb P}
	\newcommand{\bbt}{\mathbb T}
    \newcommand{\cP}{\mathcal{P}}
	\renewcommand{\>}{\rangle}
	\newcommand{\e}{\varepsilon}
    \newcommand{\vt}{\vartheta}
	\newcommand{\pa}{\partial}
	\newcommand{\tU}{\widetilde{U}}
	\newcommand{\tu}{\tilde{u}}
	\newcommand{\tv}{\tilde{v}}
	\newcommand{\tw}{\tilde{w}}
	\newcommand{\tth}{\tilde{\theta}}
    \newcommand{\tq}{\tilde{q}}
    \newcommand{\tp}{\tilde{p}}
    \newcommand{\ds}{\delta_S}
    \newcommand{\dr}{\delta_R}
	
	\newcommand{\rd}{\partial}
	\newcommand{\na}{\nabla}
	
	\newcommand{\infi}{\infty}
	\newcommand{\R}{\mathbb{R}}	
	\newcommand{\sX}{\dot{X}}
	\newcommand{\bB}{\mathbf{B}}
	\newcommand{\bG}{\mathbf{G}}
	\newcommand{\bS}{\mathbf{S}}
	\newcommand{\bD}{\mathbf{D}}
	\newcommand{\bX}{\mathbf{X}}
	\newcommand{\bY}{\mathbf{Y}}
    \newcommand{\bJ}{\mathbf{J}}
    \newcommand{\bQ}{\mathbf{Q}}
	\newcommand{\cB}{\mathcal{B}}
	\newcommand{\cG}{\mathcal{G}}
	\newcommand{\cS}{\mathcal{S}}
	\newcommand{\cD}{\mathcal{D}}
    \newcommand{\cE}{\mathcal{E}}
    \newcommand{\tB}{\widetilde{\mathbf{B}}}
	
	
	\newcommand{\norm}[1]{\left\lVert#1\right\rVert}
	\newcommand{\beq}{\begin{equation}}
    \newcommand{\eeq}{\end{equation}}

    \newcommand{\eps}{\varepsilon }

    \numberwithin{equation}{section}
    \def \x {\xi}
    \def \th {\theta}
    \def \s {\sigma}

    \subjclass[2020]{35Q35, 76N06, 35B40} 
	
	\keywords{Navier--Stokes--Cattaneo system; Asymptotic behavior; Relaxation limit; Shock; Rarefaction}
	
	\thanks{\textbf{Acknowledgment.} This work was carried out at the Ulsan National Institute of Science and Technology (UNIST) in November 2025 and at Kobe University in April 2026. The authors are grateful to both institutions for their warm hospitality. M.-J. Kang, N. Kim and H. Oh were partially supported by the National Research Foundation of Korea (RS-2024-00361663). }
    
	\begin{abstract} 
       We consider the one-dimensional Navier--Stokes--Cattaneo--Christov system, a model for viscous and heat-conducting compressible flows with the Cattaneo--Christov law, which is a relaxation of Fourier's law to account for finite-speed heat propagation. We establish the asymptotic stability of a composite wave consisting of a rarefaction wave and a viscous shock, up to a time-dependent shift for the shock, provided that the initial perturbation and the shock strength are sufficiently small. Notably, the strength of the rarefaction wave can be arbitrarily large. Furthermore, we prove that solutions to this system near the composite wave converge to the corresponding solutions of the Navier--Stokes--Fourier system as the relaxation parameter tends to zero.
	\end{abstract}
    
\maketitle

\tableofcontents
\section{Introduction}
\setcounter{equation}{0}
The motion of a one-dimensional compressible viscous and heat-conducting fluid in Eulerian coordinates $(t,y)$ is governed by the conservation laws of mass, momentum, and total energy:
\begin{equation}\label{eq:fluid}
\begin{cases}
        &\rho_t + (\rho u)_y = 0, \\
    &(\rho u)_t + (\rho u^2 + p(\rho,e))_y = (\mu u_y)_y, \\
    &(\rho E)_t + \big((\rho E + p(\rho,e)) u\big)_y + q_y =(\mu uu_y)_y, \\
\end{cases}
\end{equation}
where $\rho>0$ is the density, $u$ is the fluid velocity, $e$ is the specific internal
energy, and $E:=e+\frac{u^2}{2}$ is the specific total energy. Moreover, $\mu>0$ denotes the viscosity coefficient, and $q$ denotes the heat
flux. We consider a polytropic ideal gas, where the constitutive relations are given by
\[
    p=p(\rho,e)=(\gamma-1)\rho e
      =R\rho \theta,
    \qquad
    e=\frac{R}{\gamma-1}\theta,
\]
where $\theta>0$ is the absolute temperature, $R>0$ is the gas constant, and $\gamma>1$ is the adiabatic constant.

A classical constitutive relation for heat conduction is given by Fourier's law:
\begin{equation*}
    q = - \kappa \theta_y,
\end{equation*}
where $\kappa>0$ denotes the heat conductivity coefficient. However, Fourier's law leads to the well-known \textit{paradox of heat conduction}, namely the unphysical prediction of the infinite speed of heat propagation.

To address this physical defect, Cattaneo \cite{C48} introduced a relaxation term into Fourier’s law to account for the delayed response of the heat flux to the temperature gradient, yielding the Maxwell--Cattaneo law:
\[
\tau q_t + q + \kappa \theta_y = 0,
\]
where $\tau>0$ denotes the relaxation time of the heat flux.
For a medium at rest with constant coefficients, this law yields a damped wave equation for the temperature, allowing thermal disturbances to propagate at a finite speed (see, for example, \cite{CKX25}).

However, the classical Maxwell--Cattaneo law is not Galilean invariant. Christov and Jordan \cite{CJ05} addressed this issue by replacing the partial time derivative of the heat flux with the material derivative. Subsequently, Christov \cite{C09} proposed a frame-indifferent formulation using Oldroyd's upper-convected derivative. In one space dimension, these two formulations coincide and take the form
\begin{equation}\label{eq:CC}
\tau(q_t+uq_y)+q+\kappa\theta_y=0.
\end{equation}
We refer to the system \eqref{eq:fluid} coupled with \eqref{eq:CC} as the Navier--Stokes--Cattaneo--Christov (NSCC) system.

In Lagrangian mass coordinates $(t,x)$, the NSCC system is given by
\begin{equation}\label{eq:tx_sys}
\begin{cases}
    &v_t - u_x = 0, \\
    &u_t + p(v,\th)_x = \left(\mu \frac{u_x}{v}\right)_x, \\
    &E_t + (p(v,\th) u)_x + q_x = \mu \left(\frac{uu_x}{v}\right)_x, \\
    &\tau q_t + q + \kappa \frac{\theta_x}{v} = 0,
\end{cases}
\end{equation}
where $v:=1/\rho$ is the specific volume, and the pressure is given by
\[
    p=p(v,\theta):=\frac{R\theta}{v}.
\]
We impose the initial condition
\[
(v,u,\th,q)(0,x) = (v_0,u_0,\th_0,q_0)(x)
\]
with fixed end states $(v_\pm, u_\pm, \th_\pm, 0)$ such that
\begin{equation}\label{eq:IC}
    \inf_{x \in \mathbb{R}} v_0(x) > 0, \quad \inf_{x \in \mathbb{R}} \theta_0(x) > 0, \quad (v_0,u_0,\th_0,q_0) \to (v_\pm, u_\pm, \th_\pm, 0) \, \, \text{as } x \to \pm \infty.
\end{equation}
In this paper, we study the long-time behavior of solutions to the NSCC system \eqref{eq:tx_sys}-\eqref{eq:IC} when the far-field states $(v_\pm, u_\pm, \th_\pm, 0)$ are connected by a rarefaction curve and a shock curve, as described in Section~\ref{sec:asym}.

We also investigate the relaxation limit toward the Navier--Stokes--Fourier (NSF) system:
\begin{equation}\label{eq:NSF}
\begin{cases}
    &v_t - u_x = 0, \\
    &u_t + p(v,\th)_x = \left(\mu \frac{u_x}{v}\right)_x, \\
    &E_t + (p(v,\th) u)_x = \left(\kappa \frac{\theta_x}{v} \right)_x+\mu \left(\frac{uu_x}{v}\right)_x,
\end{cases}
\end{equation}
as the relaxation time $\tau>0$ tends to zero. In this limit, the heat-flux equation formally reduces to Fourier’s law, so that the NSCC system recovers the classical NSF system. One of our aims is to rigorously justify this limiting process by establishing the convergence of solutions of the NSCC system to those of the NSF system.

\subsection{Asymptotic Profiles}\label{sec:asym}
In this subsection, we introduce the wave curves associated with the Riemann problem for the Euler system and then construct the corresponding profiles used in the stability analysis. Throughout this paper, we consider a composite wave consisting of a 1-rarefaction wave connecting $(v_-,u_-,\theta_-,0)$ to $(v_m,u_m,\theta_m,0)$ and a 3-shock wave connecting $(v_m,u_m,\theta_m,0)$ to $(v_+,u_+,\theta_+,0)$.
The corresponding asymptotic profile consists of a smooth approximate 1-rarefaction wave and a viscous 3-shock wave.

The associated Euler system is given by 
\begin{equation}\label{eq:euler}
    \begin{cases}
        &v_t-u_x=0, \\
        &u_t+p(v,\theta)_x = 0, \\
        &E_t + \left(p(v,\theta)u\right)_x = 0.
    \end{cases}
\end{equation}
Equivalently, writing the Euler system in the conservative variables $U=(v,u,E)$, the first and third eigenvalues of the corresponding flux Jacobian are
\begin{equation*}
    \lambda_1(v,\theta) = -\sqrt{\frac{\gamma p(v,\theta)}{v}} = -\frac{\sqrt{\gamma R\theta}}{v}, 
    \qquad \lambda_3(v,\theta) = \sqrt{\frac{\gamma p(v,\theta)}{v}} = \frac{\sqrt{\gamma R\theta}}{v}.
\end{equation*}

\subsubsection{Approximate rarefaction wave}
Let $s_- := s(v_-,\theta_-)$
where the specific entropy is given by
\begin{equation}\label{def:sp_ent}
    s(v,\theta)=\frac{R}{\gamma-1}\ln{\left(\theta v^{\gamma-1}\right)} + \text{constant}.
\end{equation}

For the left state $(v_-,u_-,\theta_-,0)$, we define the 1-rarefaction curve of the associated Euler system, embedded in the hyperplane $q=0$, by 
\begin{equation*}
    \begin{aligned}
        R_1(v_-,u_-,\theta_-, 0) := \Bigg\{(v,u,\theta, 0)\,\Bigg|\,& v>v_-,\quad s(v,\theta)=s_-,\quad u=u_--\int_{v_-}^{v}\lambda_1(s_-,v')\,dv'\Bigg\},
    \end{aligned}
\end{equation*}
where $\lambda_1(s,v) = -\sqrt{\frac{\gamma p(v,s)}{v}}$ with $p(v,s)$ denoting the pressure expressed in terms of $(v,s)$.
Assume that 
\[
(v_m,u_m,\theta_m,0) \in R_1(v_-,u_-,\theta_-,0).
\]
Then the corresponding Riemann solution of the Euler system \eqref{eq:euler} is the 1-rarefaction wave $(v^r,u^r,\theta^r)(x/t)$ connecting $(v_-,u_-,\theta_-)$ and $(v_m,u_m,\theta_m)$. 

Following \cite{MN92}, we construct a smooth approximation of the rarefaction wave $(v^r, u^r, \theta^r)$, using a smooth solution of the inviscid Burgers equation.
Set $w_- := \lambda_1(v_-,\theta_-)$, $w_m := \lambda_1(v_m,\theta_m)$.
Then $w_- < w_m$. We consider the Cauchy problem
\begin{equation}\label{eq:inv_Bur}
    \begin{cases}
        &w_t + ww_x = 0, \\
        &w(0,x) = w_0(x) := \frac{w_m + w_-}{2} + \frac{w_m-w_-}{2}K_l\int_0^{\e_R x}\frac{1}{(1+y^2)^l}\,dy.
    \end{cases}
\end{equation}
Here, $l\ge 14$ is a fixed constant, and $K_l >0$ is chosen so that 
\begin{equation*}
    K_l\int_0^\infty (1+y^2)^{-l}\,dy = 1.
\end{equation*}
Here, $0<\e_R \leq 1$ is a sufficiently small length-scale parameter to be chosen later. Using the method of characteristics, 
$w$ is smooth and monotone, connecting the two constant states $w_-$ and $w_m$ with an initial transition layer of width $O(\e_R^{-1})$ (see, for example, \cite{MN86,MN92}).

For a fixed $\e_R >0$, we introduce the smooth approximate 1-rarefaction wave $(v^R,u^R,\theta^R)(t,x)$ through
\begin{equation}\label{def:sr}
    \begin{cases}
        &\lambda_1(v^R,\theta^R) = w(1+t,x), \\
        &z_1(v^R,u^R) = z_1(v_-,u_-) = z_1(v_m,u_m), \\
        &s(v^R,\theta^R) = s(v_-,\theta_-) = s(v_m,\theta_m),
    \end{cases}
\end{equation}
where $w(t,x)$ denotes the smooth solution defined in \eqref{eq:inv_Bur}, and 
\begin{equation*}
    z_1(v,u) := u + \int^v \lambda_1(s,v')\,dv'.
\end{equation*}
Note that $z_1$ and $s$ in \eqref{def:sr} are Riemann invariants of the Euler system associated with the first characteristic field.

Since the approximate rarefaction wave is constructed from the Euler system, we supplement it with a heat-flux component consistent with the equilibrium limit of the Cattaneo law by defining
\begin{equation}\label{def:qr}
q^R=-\frac{\kappa}{v^R}\theta^R_x.
\end{equation}
Thus, $q^R$ coincides with the Fourier heat flux associated with the approximate rarefaction profile.

By this construction, $(v^R,u^R,E^R)$ satisfies the Euler system
\begin{equation}\label{eq:rare}
    \begin{cases}
        &v^R_t - u^R_x = 0, \\
        &u^R_t + p(v^R,\theta^R)_x = 0, \\
        &E^R_t + \left(p(v^R,\theta^R)u^R\right)_x = 0,
    \end{cases}
\end{equation}
where
\begin{equation*}
    E^R:= \frac{R}{\gamma-1}\theta^R + \frac{(u^R)^2}{2}.
\end{equation*}
We recall the following properties of the smooth approximate rarefaction wave. 

\begin{lemma}\cite[Lemma 2.2]{NSFK}\label{lem:rar_prop}
    Let $\dr:= |v_m-v_-| \sim |u_m-u_-| \sim |\theta_m-\theta_-|$ and $\lambda_{1-}:= \lambda_1(v_-,\theta_-)$, $\lambda_{1m} := \lambda_1(v_m,\theta_m)$. Then, the smooth approximate 1-rarefaction wave $(v^R,u^R,\theta^R)(t,x)$ satisfies the following properties.
    \begin{enumerate}
        \item For all $t\ge 0$, $x \in \R$,
        \begin{equation}\label{eq:uvtr}
            u^R_x(t,x)=\frac{2v^R}{\gamma+1}w_x(1+t,x) >0,\quad v^R_x = \frac{v^Ru^R_x}{\sqrt{R\gamma\theta^R}}>0,\quad \theta^R_x = -\frac{(\gamma-1)\theta^Rv^R_x}{v^R} <0.
        \end{equation}
        
        \item For any $1\le p\le \infty$, there exists a constant $C_{p,l}>0$ such that, for all $t>0$,
        \begin{equation*}
            \begin{aligned}
                &\|(v^R_x, u^R_x, \theta^R_x)(t,\cdot)\|_{L^p(\R)} \le C_{p,l}\min\left\{\dr\e_R^{1-1/p},\frac{\dr^{1/p}}{(1+t)^{1-1/p}}\right\}, \\
                &\|\partial^j_x(v^R,u^R,\theta^R)(t,\cdot)\|_{L^p(\R)} \le C_{p,l}\min\left\{\dr\e_R^{j-1/p},\frac{\dr^{1/p}+\dr^{(j-1)/l}}{(1+t)^{1-(j-1)/l}}\right\},\quad j=2,\,3,\,4.
            \end{aligned}
        \end{equation*}
        Moreover, there exists a positive constant $C_l$ such that
        \begin{equation*}
            |\partial_x^j(v^R,u^R,\theta^R)(t,x)|\le C_l\e_R^{j-1}\left|(v^R_x,u^R_x,\theta^R_x)(t,x)|\right|,\quad j=2,3,4,\quad t\ge0,\quad x\in\R.
        \end{equation*}
        
        \item (Left tail) For all $t\ge 0$ and $x \le \lambda_{1-}(1+t)$, there exists a positive constant $C_l$ such that 
        \begin{equation*}
            \begin{aligned}
                \left|(v^R,u^R,\theta^R)(t,x)-(v_-,u_-,\theta_-)\right| &\le \frac{C_l\dr}{\left(1+\left(\e_R|x -\lambda_{1-}(1+t)|\right)^2\right)^{l/2}}, \\
                \left|(v^R_x,u^R_x,\theta^R_x)(t,x)\right| &\le \frac{C_l\dr\e_R}{\left(1+\left(\e_R|x -\lambda_{1-}(1+t)|\right)^2\right)^{l}}.
            \end{aligned}
        \end{equation*}

        \item (Right tail) For all $t\ge 0$ and $x \ge \lambda_{1m}(1+t)$, there exists a positive constant $C_l$ such that 
        \begin{equation*}
            \begin{aligned}
                \left|(v^R,u^R,\theta^R)(t,x)-(v_m,u_m,\theta_m)\right| &\le \frac{C_l\dr}{\left(1+\left(\e_R|x -\lambda_{1m}(1+t)|\right)^2\right)^{l/2}}, \\
                \left|(v^R_x,u^R_x,\theta^R_x)(t,x)\right| &\le \frac{C_l\dr\e_R}{\left(1+\left(\e_R|x -\lambda_{1m}(1+t)|\right)^2\right)^{l}}.
            \end{aligned}
        \end{equation*}

        \item Let $(v^r,u^r,\theta^r)(x/t)$ be the $1$-rarefaction wave connecting $(v_-,u_-,\theta_-)$ to $(v_m,u_m,\theta_m)$. Then,
        \[\lim_{t\to\infty}\,\sup_{x\in\R}\left|\left(v^R,u^R,\theta^R\right)(t,x) - \left(v^r,u^r,\theta^r\right)(x/t)\right| = 0.\]
    \end{enumerate}
\end{lemma}
In what follows, we assume without loss of generality that $\delta_R \geq 1$, replacing $\delta_R$ by $\max\{\delta_R,1\}$ in Lemma~\ref{lem:rar_prop} if necessary.
\subsubsection{Viscous shock wave}
We define the 3-shock curve of the associated Euler system, embedded in the hyperplane $q=0$, as follows. For the intermediate state $(v_m,u_m,\theta_m,0)$, let $S_3(v_m,u_m,\theta_m,0)$ denote the set of states $(v,u,\theta,0)$ for which there exists $\sigma>0$ satisfying the Rankine--Hugoniot conditions
\begin{equation}\label{eq:RH_cond}
    \begin{cases}
        &-\sigma(v-v_m) - (u-u_m) = 0, \\
        &-\sigma(u-u_m)+(p(v,\theta)-p(v_m,\theta_m)) = 0, \\
        &-\sigma(E-E_m) + (p(v,\theta)u-p(v_m,\theta_m)u_m) = 0,
    \end{cases}
\end{equation}
together with the Lax entropy condition
\begin{equation*}
    \lambda_3(v,\theta) < \sigma < \lambda_3(v_m,\theta_m).
\end{equation*}

Here, $E_m = \frac{R}{\gamma-1}\theta_m + \frac{u_m^2}{2}$. For any $(v_+,u_+,\theta_+,0)\in S_3(v_m,u_m,\theta_m,0)$, it follows from the Rankine--Hugoniot conditions \eqref{eq:RH_cond} that the shock speed $\sigma$ is given by 
\begin{equation*}
    \sigma = \sqrt{-\frac{p(v_+,\theta_+)-p(v_m,\theta_m)}{v_+-v_m}}.
\end{equation*}

The corresponding Riemann solution of the Euler system is the 3-shock
\begin{equation*}
    (v^s,u^s,\theta^s)(t,x) = 
    \begin{cases}
        (v_m,u_m,\theta_m), \quad &x<\sigma t, \\
        (v_+,u_+,\theta_+), \quad &x>\sigma t.
    \end{cases}
\end{equation*}

A viscous 3-shock, denoted by $(v^S,u^S,\theta^S,q^S)(\xi) = (v^S,u^S,\theta^S,q^S)(x-\sigma t)$, which is the viscous counterpart of the inviscid shock wave $(v^s,u^s,\theta^s)$, is a traveling wave solution of the full NSCC system connecting $(v_m,u_m,\th_m,0)$ to $(v_+,u_+,\th_+,0)$ given by
\begin{equation}\label{eq:vs}
\begin{cases}
    & - \sigma (v^S)' - (u^S)' = 0, \\
    & - \sigma (u^S)' + (p(v^S,\theta^S))' = \left(\mu \frac{(u^S)'}{v^S}\right)', \\
    & -\sigma(E^S)' + \left(p(v^S,\theta^S) u^S + q^S\right)' = \left(\mu \frac{u^S(u^S)'}{v^S}\right)', \\
    & -\tau \sigma (q^S)' + q^S + \frac{\kappa}{v^S} (\theta^S)' = 0,
\end{cases}
\end{equation}
and
\[
\lim\limits_{\xi\to-\infty}(v^S,u^S,\theta^S,q^S)(\xi) = (v_m,u_m,\theta_m,0), \quad
\lim\limits_{\xi\to+\infty}(v^S,u^S,\theta^S,q^S)(\xi) = (v_+,u_+,\theta_+,0),
\]
where $E^S := \frac{R}{\gamma-1}\theta^S + \frac{(u^S)^2}{2}$.

The existence and quantitative properties of the viscous 3-shock wave are established in \cite{KKO26}. We recall these results in the following lemma.
\begin{lemma}\label{thm:ex}
For any constant state $U_m=(v_m,u_m,\th_m,0)$, there exists a positive constant $M_{m}>0$ (depending on $U_m$) such that the following holds.

There exist $\delta>0$ and $C>0$ such that, for any $0<\tau < M_m$ and right end state $U_+=(v_+,u_+,\th_+,0)$ with $U_+ \in S_3(U_m)$ and $0<|v_m - v_+|:=\delta_S<\delta$, there exists a unique viscous 3-shock wave $U^S=(v^S,u^S,\theta^S,q^S)$ to the NSCC system \eqref{eq:tx_sys} with $v^S(0) = \frac{v_m + v_+}{2}$, for which $v^S, u^S, \theta^S$ are monotone.

More precisely, we have
\begin{equation}\label{est:vsmon}
    (v^S)'>0, \quad (u^S)'<0, \quad (\th^S)'<0, \quad \forall \x \in \mathbb{R},
\end{equation}
and
\begin{equation*}
    q^S >0, \quad \forall \x \in \mathbb{R}.
\end{equation*}
Let $A>0$ be the constant defined by 
\[
A = \frac{R\gamma}{\kappa (\gamma-1)^2 + R\gamma \mu}\frac{\sigma_m(\gamma+1)}{2}.
\]
Then, the following estimate holds:
\begin{equation}\label{est:Jac}
    |(v^S)' - A(v_+ - v^S)(v^S-v_m)| \leq C\delta_S (v_+ - v^S)(v^S-v_m), \quad \forall \x \in \mathbb{R}. 
\end{equation}
As a consequence, the following quantitative estimates hold:
\begin{equation*}
\begin{aligned}
|(v^S - v_+,u^S - u_+,\th^S - \th_+)| &\leq C\delta_S e^{-C\delta_S |\x|}, \quad \forall \x>0, \\
|(v^S - v_m,u^S - u_m,\th^S - \th_m)| &\leq C\delta_S e^{-C\delta_S |\x|}, \quad \forall \x<0,\\
|((v^S)',(u^S)',(\th^S)')| &\leq C\delta_S^2 e^{-C\delta_S |\x|}, \quad \forall \x \in \mathbb{R}. 
\end{aligned}
\end{equation*}
In addition, we have $|(v^S)'| \sim |(u^S)'| \sim |(\th^S)'|$, and 
\begin{equation*}
\begin{aligned}
\left|q^S\right| &\leq C\big|((v^S)', (u^S)', (\theta^S)')\big|,\\
\left|(q^S)'\right| + \left|\left((v^S)^{(n)}, (u^S)^{(n)}, (\theta^S)^{(n)}, (q^S)^{(n)} \right)\right|&\leq C\delta_S \big|((v^S)', (u^S)', (\theta^S)')\big|, \quad n=2,3.
\end{aligned}
\end{equation*}
Furthermore, the following estimates hold:
\begin{equation}\label{est:ratio}
\begin{aligned}
\left|(u^S)' + \sigma_m (v^S)' \right| &\leq C\delta_S |(v^S)'|, \quad \xi \in \mathbb{R},\\
\left|(\theta^S)' + \frac{(\gamma-1)p_m}{R}(v^S)' \right| &\leq C\delta_S |(v^S)'|, \quad \xi \in \mathbb{R},
\end{aligned}
\end{equation}
where
\[
p_m := \frac{R\theta_m}{v_m}, \quad \sigma_m := \sqrt{\frac{\gamma p_m}{v_m}} = \frac{\sqrt{\gamma R \theta_m}}{v_m},
\]
which satisfies 
\[
|\sigma - \sigma_m| \leq C\delta_S.
\]
\end{lemma}
\begin{remark}
    We remark that the constant $C>0$ in Lemma~\ref{thm:ex} is independent of $\tau$.
\end{remark}

\subsection{Main results}
We now state the main results of this paper. Throughout the remainder of the paper, we use the notation
\[
U:=(v,u,\theta,q),
\]
with the same convention for superscripts and subscripts, for example,
$U^S=(v^S,u^S,\theta^S,q^S)$. In particular,
\[
U_-:=(v_-,u_-,\theta_-,0),\qquad
U_m:=(v_m,u_m,\theta_m,0),\qquad
U_+:=(v_+,u_+,\theta_+,0).
\]

First, we prove that the superposition of 1-rarefaction and viscous 3-shock is time-asymptotically stable under small $H^2$ perturbations.
\begin{theorem}\label{thm:st}
Suppose $1 < \gamma \le 2$. For any left end state $U_-=(v_-,u_-,\th_-,0)$ and for any $U_m \in R_1(U_-)$, there exist positive constants $\delta_0$, and $\e_{*}$ such that the following holds.

For any $0<\tau<M_m$ (where $M_m$ is defined in Lemma~\ref{thm:ex}), and $U_+ \in S_3(U_m)$ with $\delta_S = |v_m- v_+| \le \delta_0$, there exists $\e_R \in (0,1]$ such that the following holds. Let $U^R$ be the smooth approximate $1$-rarefaction wave connecting $U_-$ to $U_m$, defined in \eqref{def:sr} with length-scale parameter $\e_R$. Let $U^S$ be the viscous 3-shock wave connecting $U_m$ to $U_+$.

If the initial data $U_0$ satisfy
\begin{equation}\label{hyp:id}
\begin{aligned}
&\|(v_0,u_0,\theta_0)-(v^R,u^R,\th^R)(0,\cdot)\|_{L^2(-\infty,0)}\\
&\quad+ \|(v_0,u_0,\theta_0)-(v^R,u^R,\theta^R)(0,\cdot) - (v_+ - v_m, u_+ - u_m,\th_+ - \th_m)\|_{L^2(0,\infty)} \\
&\quad + \|(v_{0x},u_{0x},\theta_{0x})\|_{H^1(\mathbb{R})} + \|\sqrt{\tau}q_{0}\|_{H^2(\R)}
< \e_{*},
\end{aligned}
\end{equation}
then the NSCC system \eqref{eq:tx_sys} admits a unique global-in-time solution $U(t,x)$. Moreover, there exists a Lipschitz shift $X(t)$ such that 
\begin{align*}
&(v,u,\theta,q)(t,x) - \left((v^R,u^R,\theta^R,q^R)(t,x) + (v^S,u^S,\theta^S,q^S)(x-\sigma t - X(t)) -(v_m,u_m,\theta_m,0)\right) \\
&\qquad \in C(0,\infty;H^2(\mathbb{R})),\\
&(v_x,\theta_x)(t,x)- \left((v^R_x,\theta^R_x)(t,x) + (v^S_x,\theta^S_x)(x-\sigma t - X(t))\right)\in L^2(0,\infty;H^1(\R)), \\
&(u_x,q)(t,x) - \left(u^R_x,q^R)(t,x) + (u^S_x,q^S)(x-\sigma t - X(t)) \right)\in L^2(0,\infty;H^2(\R)),
\end{align*}

In addition, as $t \to +\infty$, we have
\begin{equation}\label{est:ltb}
\begin{aligned}
\sup_{x \in \mathbb{R}}\bigg|&(v,u,\theta,q)(t,x) - \bigg((v^r,u^r,\theta^r,0)\left(\frac{x}{t}\right) \\
&\qquad + (v^S,u^S,\theta^S,q^S)(x-\sigma t - X(t)) -(v_m,u_m,\theta_m,0) \bigg)\bigg| \to 0,
\end{aligned}
\end{equation}
where $(v^r,u^r,\theta^r)\left(\frac{x}{t}\right)$ is the self-similar 1-rarefaction wave of the Euler system connecting $(v_-,u_-,\theta_-)$ to $(v_m,u_m,\theta_m)$.

Moreover, the speed of the shift $X(t)$ converges to zero:
\[
\dot{X}(t) \to 0 \, \, \text{as } t \to +\infty.
\]
\end{theorem}
\begin{remark}
    Theorem~\ref{thm:st} requires the shock strength to be small but allows the rarefaction strength to be large. Moreover, the smallness parameter $\delta_0$ for the shock strength is independent of that for the initial perturbation  $\e_*$.
\end{remark}
\begin{remark}
     As in \cite{HKLO26}, we assume that $1<\gamma\leq 2$. This assumption covers the physically relevant range $1<\gamma\leq 5/3$ for classical ideal gases. For example, monatomic ideal gases have $\gamma=5/3$. In our analysis, the upper bound $\gamma\leq 2$ is needed only to establish the monotonicity of $v^R\theta^R$, which allows us to estimate the diffusion term even when the rarefaction wave has large strength.
\end{remark}
Finally, we establish the relaxation limit from the NSCC system to the NSF system (\eqref{eq:tx_sys} with $\tau = 0$) 
as the relaxation parameter $\tau>0$ goes to zero.
\begin{theorem}\label{thm:rl}
For each \(0<\tau<M_m\), assume that \((v_0,u_0,\theta_0,q_0^\tau)\) satisfies the assumption \eqref{hyp:id} in Theorem~\ref{thm:st}. 
Let $U^\tau=(v^\tau,u^\tau,\theta^\tau,q^\tau)$ be the corresponding global-in-time solution to the NSCC system given by Theorem~\ref{thm:st}. Then, up to a subsequence, for any $T>0$,
\[
(v^\tau,u^\tau,\theta^\tau)
\to (v^0,u^0,\theta^0)
\quad\text{in }C([0,T];H^1_{\mathrm{loc}}(\mathbb{R})), \, \, \text{as } \tau \to 0+,
\]
where \((v^0,u^0,\theta^0)\) is a strong solution to the NSF system \eqref{eq:NSF} with initial data \((v_0,u_0,\theta_0)\). Moreover, as $\tau\to0+$, we have
\[
\begin{aligned}
q^\tau \rightharpoonup -\kappa\frac{\theta_x^0}{v^0}
\, \, \text{in }L^2(0,T;H^1(\mathbb{R})).
\end{aligned}
\]
\end{theorem}
\subsection{Related results}
The long-time behavior of solutions to the compressible Navier--Stokes and Navier--Stokes--Fourier systems has been extensively studied, particularly in connection with the stability of elementary waves and their superpositions. For the one-dimensional barotropic Navier--Stokes equations, Matsumura and Nishihara established the stability of rarefaction waves \cite{MN86}. They also proved the stability of viscous shock profiles using the anti-derivative method \cite{MN85}. Kang, Vasseur, and Wang \cite{KVW23} established the time-asymptotic stability of composite waves consisting of a viscous shock and a rarefaction wave by applying the $a$-contraction method. Subsequently, Kang, Vasseur, and Wang \cite{KVW-NSF} applied this approach to the Navier--Stokes--Fourier system and proved the stability of composite waves consisting of a viscous shock, a viscous contact wave, and a rarefaction wave. For stability results concerning other wave patterns in these systems, we also refer to \cite{HKK23, HLS10, HL25, LX88}.

The stability of nonlinear waves and the associated relaxation limits have also been studied for Cattaneo-type systems. Nakamura and Kawashima \cite{NK18} considered a $2\times2$ hyperbolic system obtained by coupling a scalar conservation law with Cattaneo's law. They established the existence and asymptotic stability of shock profiles and analyzed the relaxation limit to the corresponding scalar viscous conservation law. Subsequently, Nakamura, Nakamura, and Kawashima \cite{NNK19} proved the asymptotic stability of rarefaction waves in both the whole space and the half space. For the one-dimensional barotropic Navier--Stokes equations with Maxwell-type stress relaxation, Guan and Hu established the asymptotic stability of composite waves consisting of a viscous shock and a rarefaction wave \cite{GH26sr}, as well as those consisting of two viscous shocks \cite{GH26ss}. They also justified the relaxation limit to the classical Navier--Stokes equations in both settings.

For non-isentropic compressible fluid flows, stability near constant equilibria and relaxation limits to the NSF system have been studied by Hu and Racke \cite{HR16, HR17, HR20} and Crin-Barat, Kawashima, and Xu \cite{CKX25}. For distinct far-field states, Hu, Yuan, and Zhang \cite{HYZ26} proved the asymptotic stability of rarefaction waves for a one-dimensional compressible flow model with Cattaneo-type heat-flux relaxation and Maxwell-type stress relaxation. However, to the best of our knowledge, both the nonlinear asymptotic stability of traveling wave profiles for the one-dimensional NSCC system and the relaxation limit to the NSF system in this setting have remained open problems. 

The dissipative structures of thermoelastic systems with Cattaneo-type heat conduction have been extensively investigated by Racke and Ueda \cite{RU16}. 
In this paper, they analyzed thermoelastic plate equations in the whole space and showed that the Cattaneo law leads to regularity-loss decay, in contrast to the corresponding Fourier model. 
This analysis was subsequently extended to quasilinear thermoelastic plate equations, where global existence and decay estimates for small initial data were established \cite{RU17}. 
From a different perspective, Kawashima and Ueda \cite{KU16} studied the Euler--Cattaneo--Maxwell system and investigated its mathematical entropy and dissipative structure. 

These studies were further developed to more general thermoelastic models. 
In particular, Racke and Ueda \cite{RU20} considered thermoelastic plates with two temperatures and clarified how the choice between Fourier and Cattaneo heat conduction affects the decay rates and stability properties. More recently, Quintanilla, Racke, and Ueda \cite{QRU23} investigated thermoelastic Green--Lindsay plates in bounded and unbounded domains, establishing decay estimates and revealing the influence of the constitutive coupling on the dissipative behavior. These results demonstrate the importance of structural analysis in understanding the stability and long-time behavior of hyperbolic systems with relaxation mechanisms.

\vspace{3mm}

\noindent\textbf{$\bullet$ The $a$-contraction method and applications to relaxation systems.}
The $a$-contraction method has been developed to study shock stability in both the inviscid setting \cite{GKV,KV16,Krupa21,V16} and the viscous setting \cite{EEK26,HKL,KO25,KO26,Kang-V-1,KV21,KV-Inven}. This approach also provides a framework for studying the stability of composite waves, as demonstrated by Kang, Vasseur, and Wang \cite{KVW23, KVW-NSF} for the barotropic Navier--Stokes and Navier--Stokes--Fourier systems.

This method has also been applied to hyperbolic systems with relaxation. For the Jin--Xin relaxation of a scalar conservation law, Kageura and Ueda \cite{KU25} established the asymptotic stability of traveling wave profiles using this approach. 
Guan and Hu \cite{GH26ss,GH26sr} applied the $a$-contraction method to investigate the stability of composite waves for the barotropic Navier--Stokes equations with Maxwell-type stress relaxation.

In the present paper, we apply the $a$-contraction method to the one-dimensional NSCC system, as a relaxation model for the NSF system. We establish the asymptotic stability of a generic composite wave consisting of a viscous shock and a large rarefaction wave, and justify the relaxation limit to the NSF system as the heat-flux relaxation time tends to zero.

\subsection{Idea of proof}

 We may control perturbations 
\[
(\varphi,\psi,\vartheta,Q)
:=
(v-\widetilde v,u-\widetilde u,
 \theta-\widetilde\theta,q-\widetilde q),
\]
of the composite wave $\widetilde U=U^R+(U^S)^X-U_m$, for the approximate rarefaction $U^R$ and the viscous
shock $(U^S)^X$ shifted by a time-dependent shift $X(t)$. \\
To control the $L^2$-estimate of the perturbations, we may apply the $a$-contraction method to the NSCC system.
Based on this method, a natural $L^2$-type metric measuring the perturbations would be the weighted relative entropy for the fluid variables $(v,u,\theta)$ combined with a suitably weighted energy for the heat-flux perturbation $Q$. Unlike the NSF
system, however, the NSCC system does not directly provide dissipation
of the temperature gradient through this combined metric.
Such thermal dissipation is essential for controlling the leading
quadratic terms generated by the shock. So, to get the desired thermal dissipation, we  introduce a compensator composed by coupling the temperature gradient to the heat-flux
perturbation and so, consider the modified energy in \eqref{est:zero}:
\[
\begin{aligned}
\mathcal E_0(t)
:={}
\int_{\mathbb R}
a\widetilde\theta\,\eta(U\mid\widetilde U)\,d\xi
+\frac{1}{3}\frac{\tau}{\kappa}
\int_{\mathbb R}
\frac{a\widetilde v}{2\widetilde\theta}Q^2\,d\xi
+\frac{2}{3}\tau
\int_{\mathbb R}
\frac{a}{\theta}\,\vartheta_\xi Q\,d\xi.
\end{aligned}
\]
The coefficients $1/3$ and $2/3$ serve two purposes.
As in Lemma \ref{lem:rel_1}, one is to cancel the crossing term of temperature and heat-flux, and the other is to retain
sufficient thermal dissipation: 
\[
D_{\theta_1}:=\frac{2}{3}
\int_{\mathbb R}
\frac{\kappa a}{v\theta}|\vartheta_\xi|^2\,d\xi,
\]
As mentioned in Remark~3.1, it is not enough merely to recover
a positive amount of thermal dissipation: its coefficient is sufficient to control the leading quadratic shock terms, based on the
$a$-contraction method.

The approximate rarefaction of large amplitude is handled by using some monotonicity property, and choosing a suitable parameter $\varepsilon_R\ll1$ for a large layer width $\varepsilon_R^{-1}$.  First, since the rarefaction does not change the entropy, 
$v^R\theta^R=C(v^R)^{2-\gamma}$, so that $1<\gamma\leq 2$ and
$v^R\leq v_m$ imply  $v^R\theta^R\leq v_m\theta_m$.
This  monotonicity allows us to compare the coefficient of $D_{\theta_1}$ with that of the shock without requiring the
rarefaction strength to be small. 
This accurate coefficient is crucial to control  the leading quadratic shock terms.
Second, choosing the parameter
$\varepsilon_R=\sqrt{\delta_S}$, we control the rarefaction approximation
errors and wave interactions by terms that can be absorbed into the
dissipation, together with remainders whose time integrals are
sufficiently small.

Finally, we derive first-order and second-order energy estimates for the perturbations using suitable weights that cancel the highest-order terms (see Lemma~\ref{lem:estJ} and Lemma~\ref{lem:estK}). We multiply these estimates by a sufficiently large constant (see, Section~\ref{sec:lemH1} and Section~\ref{sec:lemH2}), depending on the upper bound $M_m$ for $\tau$. We then combine them with the lower-order energy estimate and the dissipation estimates for $\varphi$ and $\vartheta$. This yields an $H^2$ estimate for $(\varphi,\psi,\vartheta,\sqrt{\tau}Q)$ uniformly in $0<\tau<M_m$. A standard continuation argument then gives global existence,
while the dissipation estimates imply time-asymptotic stability
of the composite wave and $\dot X(t)\to 0$ as $t\to\infty$.\\

The proof of Theorem \ref{thm:rl} relies on the estimates established for Theorem  \ref{thm:st}, which are uniform in the relaxation time \(\tau\). These estimates give uniform \(L^\infty(0,T;H^2)\) bounds for the perturbations and \(L^2(0,T;H^1)\) bounds for their time derivatives. Together with compactness of the shock profiles and the shifts, the Aubin--Lions lemma implies, up to a subsequence, the strong convergence of \((v^\tau,u^\tau,\theta^\tau)\) in \(C([0,T];H^1_{\mathrm{loc}}(\mathbb R))\). Meanwhile, heat-flux dissipation gives weak compactness of \(q^\tau\) in \(L^2(0,T;H^1)\), and the uniform bound on \(\sqrt{\tau}\,q^\tau\) implies that \(\tau q_t^\tau\to0\) in distributional sense. Therefore, passing to the limit in the Cattaneo law  identifies the limiting heat flux as \(q^0=-\kappa\theta_x^0/v^0\). Then, the strong convergence  allows passage to the limit in the remaining equations, yielding a strong solution of the Navier--Stokes--Fourier system with the prescribed initial data. 

\subsection{Organization of the paper}
The paper is organized as follows. In Section~\ref{sec:pfthm}, we state the local existence result and the a priori estimates. In Section~\ref{sec:l2}, we derive $L^2$-energy estimates using the method of $a$-contraction with shifts. In Sections~\ref{sec:h1} and ~\ref{sec:h2}, we establish higher-order energy estimates for the perturbation and complete the proof of Theorem~\ref{thm:st}. Finally, in Section~\ref{sec:rl}, we justify the relaxation limit by proving that solutions of the NSCC system converge to those of the NSF system as $\tau\to0$.



\section{Proof of Theorem~\ref{thm:st}}\label{sec:pfthm}
For convenience, we work in a frame moving at the viscous shock speed $\sigma$. Setting $\xi=x-\sigma t$, we rewrite \eqref{eq:tx_sys} in the $(t,\xi)$-coordinates as follows:
\begin{equation}\label{eq:t_xi_sys}
\begin{cases}
    &v_t - \sigma v_\xi - u_\xi = 0, \\
    &u_t - \sigma u_\xi + p(v, \theta)_\xi = \left(\mu \frac{u_\xi}{v}\right)_\xi, \\
    &E_t - \sigma E_\xi + (p(v, \theta) u)_\xi + q_\xi = \mu \left(\frac{u u_\xi}{v}\right)_\x, \\
    &\tau (q_t - \sigma q_\xi) + q + \frac{\kappa}{v} \theta_\xi = 0.
\end{cases}
\end{equation}
\subsection{Local-in-time existence}
We first state the local-in-time existence of solutions to the NSCC system \eqref{eq:t_xi_sys} with different far-field states at $\x=-\infty$ and $\x=+\infty$. The proof follows from a standard iteration argument (see, for example, \cite{CDNP20}), so we omit it.
\begin{proposition}\label{prop:loc}
Let $\underline{v}, \underline{u}, \underline{\th}$ be smooth functions such that 
\[
(\underline{v}, \underline{u}, \underline{\th})(\x) = (v_\pm, u_\pm, \th_\pm) \, \, \text{for } \pm \x \geq 1.
\]
For any constants $M_0, M_1, \underline{\kappa}_0, \overline{\kappa}_0, \underline{\kappa}_1$, and $\overline{\kappa}_1$ with $0<M_0<M_1$ and $\underline{\kappa}_1 < \underline{\kappa}_0 < \overline{\kappa}_0 < \overline{\kappa}_1$, there exists a constant $T_0>0$ such that if 
\[
\begin{aligned}
    \|(v_0 - \underline{v}, u_0 - \underline{u}, \th_0 - \underline{\th}, \sqrt{\tau} q_0) \|_{H^2(\mathbb{R})} \leq M_0, \quad \underline{\kappa}_0 \leq v_0(\x), \th_0(\x) \leq \overline{\kappa}_0,
\end{aligned}
\]
the NSCC system \eqref{eq:t_xi_sys} admits a unique solution $(v,u,\th,q)$ on $[0,T_0]$ such that 
\[
\begin{aligned}
    (v - \underline{v}, u - \underline{u}, \th - \underline{\th}, q) \in C([0,T_0];H^2(\mathbb{R})), \quad u - \underline{u} \in L^2(0,T_0;H^3(\mathbb{R})),
\end{aligned}
\]
and
\[
\begin{aligned}
   \|(v - \underline{v}, u - \underline{u}, \th - \underline{\th}, \sqrt{\tau}  q)\|_{L^\infty(0,T_0;H^2(\mathbb{R}))} \leq M_1, \quad \underline{\kappa}_1 \leq v(t,\x), \th(t,\x) \leq \overline{\kappa}_1, \quad \forall(t,\xi)\in [0,T_0]\times \R.  
\end{aligned}
\]
\end{proposition}

\subsection{Construction of a shift and a weight}
We define the shift $X(t)$ as a solution to the ODE:
\begin{equation}\label{def:shift}
\left\{
\begin{aligned}
        \sX(t) &= -\frac{M}{\ds}\int_\R a(t,\xi)\Bigg[u^S_\xi(\xi-X(t))(u-\tu) \\
        &\qquad\qquad + \frac{p(\tv,\tth) v^S_\xi(\xi-X(t))}{\tv}(v-\tv) + \frac{R\theta^S_\xi(\xi-X(t))}{(\gamma-1)\tth}(\theta-\tth)\Bigg]\,d\xi,\\
        X(0) &= 0,
\end{aligned}
    \right.
\end{equation}
where $(v,u,\th,q)$ is a solution to the NSCC system \eqref{eq:tx_sys}, the constant $M$ is defined as 
\begin{equation}\label{def:M}
    M := \frac{2\alpha_m}{(\sigma_m)^2}\frac{\mu R\gamma}{\mu R\gamma + \kappa(\gamma-1)^2}\left(1+\frac{4\kappa(\gamma-1)^2}{3\mu R\gamma}\right),
\end{equation}
and $\alpha_m>0$ is defined in \eqref{def:alm}. Here, $(\tv,\tu,\tth,\tq)(t,\xi)$ appearing in \eqref{def:shift}
denotes a composite wave consisting of a rarefaction wave and a shifted viscous shock, and is defined by
\begin{equation}\label{def:cw}
    \begin{aligned}
        & (\tv,\tu,\tth, \tq)(t,\xi) \\
        & := \bigg(v^R(t,\xi+\sigma t) + v^S(\xi-X(t))-v_m, \, u^R(t,\xi+\sigma t) + u^S(\xi-X(t))-u_m, \\
        & \qquad \theta^R(t,\xi+\sigma t) + \theta^S(\xi-X(t))-\theta_m,\, q^S(\xi-X(t))-\kappa\frac{\theta^R_\xi(t,\xi+\sigma t)}{v^R(t,\xi+\sigma t)}\bigg).
    \end{aligned}
\end{equation}
Moreover, the weight function $a$ is defined as
\begin{equation}\label{def:a}
a(t,\xi) := 1 + \frac{1}{\sqrt{\ds}}(v^S(\xi-X(t))-v_m).
\end{equation}
Notice that 
\[
1 < a(t,\xi) < 1+\sqrt{\ds},\quad a_\xi(t,\xi)=\frac{v^S_\xi(\x - X(t))}{\sqrt{\ds}}>0,\quad |a_\x| \sim \frac{|u^S_\xi(\x-X(t))|}{\sqrt{\ds}}\sim\frac{|\theta^S_\xi(\x - X(t))|}{\sqrt{\ds}}.
\]
$\bullet$ {\bf Convention.} Unless we need to distinguish between shifted and unshifted viscous
shocks, as in Section~\ref{sec:rl}, we suppress the shift in the notation and write $u^S$ for $u^S(\xi-X(t))$. We use the same convention for the other components of the viscous shock.

Unless otherwise specified, we omit the spatial domain from function-space notation; for example, $L^p$ denotes $L^p(\mathbb{R})$.
\subsection{A priori estimates}
We now state the $H^2$ a priori estimates, which are crucial
for proving Theorem~\ref{thm:st}.
The positive constant $C_0$ in the following proposition is independent
of $\tau$, and this uniformity is also essential for the
compactness argument in the proof of Theorem~\ref{thm:rl}.
\begin{proposition}\label{prop:apri}
For given constant states $U_-$ and $U_m \in R_1(U_-)$, there exist positive constants $\delta_0$, $\e_1$, and $C_0$ such that the following holds. \\
For any fixed $\tau < M_m$, and $U_+ \in S_3(U_m)$ satisfying $\ds:= |v_+ - v_m| < \delta_0$, there exists $\e_R>0$ (depending only on the shock strength $|v_+ - v_m|$) such that the following holds.
Let $U=(v, u, \theta, q)$ be a solution to \eqref{eq:t_xi_sys} on $[0, T]$ for some $T > 0$, and let $(\tv, \tu, \tth, \tq)$ be the composite wave defined in \eqref{def:cw}.
If $U$ satisfies
\[
(v-\tilde{v},\theta - \tth, q - \tq) \in C([0,T];H^2(\mathbb{R})), \quad (u-\tu) \in C([0,T];H^2(\mathbb{R})) \cap L^2(0,T;H^3(\mathbb{R})),
\]
and
\[
\sup_{t \in [0,T]} \|(v-\tilde{v}, u-\tilde{u}, \theta-\tilde{\theta}, \sqrt{\tau}(q-\tilde{q}))(t,\cdot)\|_{H^2} \le \e_1,
\]
then for all $t \le T$, we have
    \begin{equation}\label{est:apri}
        \begin{aligned}
            &\|(v-\tv, u-\tu, \theta-\tth, \sqrt{\tau}(q-\tq))(t, \cdot)\|_{H^2}^2 + \ds\int_{0}^{t}|\sX(s)|^2\,ds \\
            &\quad + \int_{0}^{t}\left(\cG^S + \cG^R\right)\,ds + \int_{0}^{t} \|(v-\tv,\theta-\tth)_\xi\|_{H^1}^2\,ds + \int_{0}^{t}\|(u-\tu)_{\xi}\|_{H^2}^2\,ds +\int_{0}^{t}\|q-\tq\|_{H^2}^2\,ds \\
            &\le C_0 \|\big(v_0-\tv(0,\cdot), u_0-\tu(0,\cdot), \theta_0-\tth(0,\cdot), \sqrt{\tau}(q_0-\tq(0,\cdot)) \big)\|_{H^2}^2 + C_0\delta_0^{1/8},
        \end{aligned}
    \end{equation}
    where $\cG^S$ and $\cG^R$ are defined as 
    \begin{equation}\label{def:G^sr}
        \cG^S(U) := \int_\R |v^S_\xi||(v-\tv, u-\tu, \theta-\tth)|^2\,d\xi, \quad \cG^R(U) := \int_\R|v^R_\xi||(v-\tv,\theta-\tth)|^2\,d\xi.
    \end{equation}
\end{proposition}
\begin{remark}
   We will choose the smoothing parameter $\e_R$ in the construction of $U^R$ so that the wave interaction terms estimated in Lemmas~\ref{lem:int_est} and~\ref{lem:cP_i} are sufficiently small. To this end, we will later set $\e_R=\sqrt{\ds}$.
\end{remark}
\subsection{Conclusion}
Proposition~\ref{prop:loc} and Proposition~\ref{prop:apri}, together with a standard continuation argument, yield global-in-time existence and extend the a priori estimates \eqref{est:apri} to the whole-time interval $[0,\infty)$. The time-asymptotic stability \eqref{est:ltb} then follows by showing that
\[
g(t):=\|(v-\tv,u-\tu,\th-\tth,q-\tq)_x(t)\|_{L^2}^2
\in W^{1,1}(\mathbb R_+).
\]
The arguments are analogous to those in \cite{KVW23, HKLO26}, so we omit the details.

\section{Lower-order energy estimates}\label{sec:l2}
\setcounter{equation}{0}
This section is devoted to proving Lemma~\ref{lem:L2}, which provides $L^2$ estimates for the perturbations of $(v,u,\th,q)$. Before stating Lemma~\ref{lem:L2}, we introduce the following notation:
        \beq\label{def:dis_terms}
            \begin{aligned}
                D_{\theta_1} &:= \frac{2}{3} \int_\R a \frac{\kappa}{v\theta} |(\theta-\tth)_\xi|^2 \,d\xi, \quad & D_{u_1} &:= \int_\R a \frac{\mu}{v} |(u-\tu)_\xi|^2 \,d\xi, \quad & D_{q_1} &:= \int_\R \frac{v}{\kappa} |(q-\tq)_\xi|^2 \,d\xi, \\
                D_{v_1} &:= \int_\R \frac{R\theta}{v} |(v-\tv)_\xi|^2 \,d\xi, \quad & D_{v_2} &:= \int_\R \frac{R\theta}{v} |(v-\tv)_{\xi\xi}|^2 \,d\xi, \quad & D_{u_2} &:= \int_\R \frac{\mu\theta}{v} |(u-\tu)_{\xi\xi}|^2 \,d\xi, \\
                D_{q_2} &:= \int_\R \frac{v}{\kappa} |(q-\tq)_{\xi\xi}|^2 \,d\xi, \quad & D_{\theta_2} &:= \int_\R \frac{\kappa}{v} |(\theta-\tth)_{\xi\xi}|^2 \,d\xi, \quad & D_{u_3} &:= \int_\R \frac{\mu\theta}{v} |(u-\tu)_{\xi\xi\xi}|^2 \,d\xi,
            \end{aligned}
        \eeq
        and
        \begin{equation}\label{def:bQ}
            \begin{aligned}
                \bQ(U) := \frac{1}{3}\left[\int_\R\frac{\tau\sigma}{\kappa}\left(\frac{a\tv}{\tth}\right)_\xi\frac{(q-\tq)^2}{2}\,d\xi +\int_\R\frac{a\tv}{\tth\kappa}(q-\tq)^2\,d\xi\right].
            \end{aligned}
        \end{equation}

        Furthermore, we introduce the following shorthand notations for the pressure terms: 
        \[
        p := p(v,\theta), \quad p^S := p(v^S,\theta^S),\quad p^R := p(v^R,\theta^R), \quad \tp := p(\tv,\tth) \quad \text{and} \quad p_m := p(v_m,\theta_m). 
        \]

\begin{lemma}\label{lem:L2}
    Under the hypotheses as in Proposition~\ref{prop:apri}, there exist positive constants $C$ and $C_1>0$ such that, for any $t \in [0,T]$,
    \begin{equation}\label{est:L2}
    \begin{aligned}
        &\|(v-\tv, u-\tu, \th - \tth, \sqrt{\tau}(q-\tq))(t,\cdot)\|_{L^2}^2\\
        &\quad + \delta_S \int_0^t |\dot{X}(s)|^2\,ds + \int_0^t (\cG^R + \cG^S + \bQ)\,ds + \int_0^t (D_{u_1} + D_{\th_1})\,ds \\
        &\leq C\|(v_0-\tv, u_0 - \tu, \th_0 - \tth, \sqrt{\tau}(q_0  - \tq))(0,\cdot)\|_{L^2}^2 + \|(\th_0- \tth)_{\x}(0,\cdot)\|_{L^2}^2 \\
        &\quad + C_1\left((\tau + \tau^2)\int_0^t D_{q_1}\,ds + \tau\|\vt_\x(t,\cdot)\|_{L^2}^2 \right) + C(\e_1^{\frac{1}{2}} + \delta_S^{\frac{1}{4}} + (\delta_R\e_R)^{\frac{1}{2}})\int_0^t (D_{q_1} + D_{v_1})\,ds + C\delta_0^{\frac{1}{8}}.
    \end{aligned}
    \end{equation}
\end{lemma}


\subsection{Evolution of the zeroth-order energy}
In this subsection, we derive an identity for the time evolution of the Lyapunov functional appearing in \eqref{est:zero}.

Under the change of variables $(t,x)$ to $(t,\x)$ with $\xi = x-\sigma t$, the smooth approximate rarefaction wave $(v^R,u^R,\theta^R)$, which satisfies \eqref{eq:rare} by construction, satisfies
\begin{equation}\label{eq:sr_sys}
\begin{cases}
    & v^R_t - \sigma v^R_\xi - u^R_\xi = 0, \\
    & u^R_t - \sigma u^R_\xi + p(v^R,\theta^R)_\xi = 0, \\
    & \frac{R}{\gamma-1}(\theta^R_t - \sigma \theta^R_\xi ) + p(v^R,\theta^R) u^R_\xi = 0.
\end{cases}
\end{equation}

By \eqref{eq:vs}, the shifted viscous 3-shock wave
$(v^S,u^S,\theta^S,q^S)$ satisfies the following system in the
nonconservative variables $(v,u,\theta,q)$:
\begin{equation}\label{eq:tw_sys}
\begin{cases}
    & v^S_t - \sigma v^S_\xi - u^S_\xi = -\sX(t)v^S_\xi, \\
    & u^S_t - \sigma u^S_\xi + p(v^S,\theta^S)_\xi = \left(\mu \frac{u^S_\xi}{v^S}\right)_\xi-\sX(t)u^S_\xi, \\
    & \frac{R}{\gamma-1}(\theta^S_t - \sigma \theta^S_\xi ) + p(v^S,\theta^S) u^S_\xi + q^S_\xi = \mu \frac{(u^S_\xi)^2}{v^S}-\frac{R}{\gamma-1}\sX(t)\theta^S_\xi, \\
    & \tau (q^S_t - \sigma q^S_\xi) + q^S + \frac{\kappa}{v^S} \theta^S_\xi = -\tau\sX(t)q^S_\xi,
\end{cases}
\end{equation}
where $ p(v^S, \theta^S) = R\theta^S/v^S$.
Then, combining \eqref{eq:sr_sys} and \eqref{eq:tw_sys}, we find that the composite wave $(\tv,\tu,\tth,\tq)(t,\xi)$ defined in
\eqref{def:cw} satisfies
\begin{equation}\label{eq:cw_sys}
\begin{cases}
    & \tv_t - \sigma \tv_\xi + \sX(t)v^S_\xi - \tu_\xi = 0, \\
    & \tu_t - \sigma \tu_\xi + \sX(t)u^S_\xi + p(\tv,\tth)_\xi = \left(\mu \frac{\tu_\xi}{\tv}\right)_\xi + \cP_1, \\
    & \frac{R}{\gamma-1}(\tth_t - \sigma \tth_\xi ) + \frac{R}{\gamma-1}\sX(t)\theta^S_\xi + p(\tv,\tth) \tu_\xi + \tq_\xi = \mu \frac{(\tu_\xi)^2}{\tv} + \cP_2, \\
    & \tau (\tq_t - \sigma \tq_\xi) + \tq + \kappa\frac{\tth_\xi}{\tv} + \tau\sX(t)q^S_\xi = \cP_3,
\end{cases}
\end{equation}

where
\begin{equation}\label{def:p}
    \begin{aligned}
        \cP_i := \cP_i^I + \cP_i^R,\quad i=1,2,3,
    \end{aligned}
\end{equation}
with the wave interaction terms
\begin{equation}\label{def:p^I}
    \begin{aligned}
        \cP_1^I &:= \Big(p(\tv,\tth)-p(v^R,\theta^R)-p(v^S,\theta^S)\Big)_\xi -\mu\left(\frac{\tu_\xi}{\tv}-\frac{u^R_\xi}{v^R}-\frac{u^S_\xi}{v^S}\right)_\xi,\\
        \cP_2^I &:= \Big( p(\tv,\tth)\tu_\xi -p(v^R,\theta^R)u^R_\xi-p(v^S,\theta^S)u^S_\xi\Big)-\mu\left(\frac{(\tu_\xi)^2}{\tv}-\frac{(u^R_\xi)^2}{v^R}-\frac{(u^S_\xi)^2}{v^S}\right),\\
        \cP_3^I &:= \kappa\left(\frac{\tth_\xi}{\tv}-\frac{\theta^R_\xi}{v^R}-\frac{\theta^S_\xi}{v^S}\right),
    \end{aligned}
\end{equation}
and the error terms due to the rarefaction wave
\begin{equation}\label{def:p^R}
    \begin{aligned}
        \cP_1^R := -\mu\left(\frac{u^R_\xi}{v^R}\right)_\xi, \quad
        \cP_2^R := -\mu\frac{(u^R_\xi)^2}{v^R} - \kappa\left(\frac{\theta^R_\xi}{v^R}\right)_\xi,\quad
        \cP_3^R := -\tau\kappa\left(\left(\frac{\theta^R_\xi}{v^R}\right)_t-\sigma\left(\frac{\theta^R_\xi}{v^R}\right)_\xi\right).
    \end{aligned}
\end{equation}

We define the perturbation variables $(\phi, \psi, \vartheta, Q)(t, \xi)$ around the composite wave as follows:
\begin{equation*}
    \begin{aligned}
    \phi(t,\xi) = v(t,\xi) - \tv(t,\xi), \quad \psi(t,\xi) = u(t,\xi) - \tu(t,\xi), \\
    \quad \vt(t,\xi) = \theta(t,\xi) - \tth(t,\xi), \quad Q(t,\xi) = q(t,\xi) - \tq(t,\xi).
    \end{aligned}
\end{equation*}

From \eqref{eq:t_xi_sys} and \eqref{eq:cw_sys}, we have:
\begin{equation}\label{eq:pertur_sys}
\begin{cases}
    &\phi_t - \sigma \phi_\xi - \sX(t)v^S_\xi - \psi_\xi = 0, \\
    &\psi_t - \sigma \psi_\xi - \sX(t)u^S_\xi + (p - \tilde{p})_\xi = \mu \left( \frac{u_\xi}{v} - \frac{\tu_\xi}{\tilde{v}} \right)_\xi - \cP_1 , \\
    &\frac{R}{\gamma-1} (\vt_t - \sigma \vt_\xi) - \frac{R}{\gamma-1}\sX(t)\theta^S_\xi + (p u_\xi - \tilde{p} \tu_\xi) + Q_\xi = \mu \left( \frac{u_\xi^2}{v} - \frac{\tu_\xi^2}{\tilde{v}} \right) -\cP_2, \\
    &\tau (Q_t - \sigma Q_\xi) + Q + \kappa\left( \frac{\theta_\xi}{v} - \frac{\tilde{\theta}_\xi}{\tv} \right) - \tau \sX(t)q^S_\xi = -\cP_3.
\end{cases}
\end{equation}

To control the $L^2$ norm of the perturbation $(v-\tv,u-\tu,\th-\tth)$ in the NSCC system, we use the relative entropy of the compressible Euler system ($\mu=\kappa=\tau=0$ in \eqref{eq:t_xi_sys}). 

Note that the Euler system admits the (mathematical) entropy 
\[
\eta((v,u,E)) = -R\ln v - \frac{R}{\gamma-1}\ln \th + const.
\]
The relative entropy, denoted by $\eta((v,u,E)|(\tv,\tu,\widetilde{E}))$, for the Euler system is defined by 
\[
\eta((v,u,E)|(\tv,\tu,\widetilde{E})) = \eta((v,u,E)) - \eta((\tv,\tu,\widetilde{E})) - \nabla_{(v,u,E)} \eta((\tv,\tu,\widetilde{E})) \cdot ((v,u,E) - (\tv,\tu,\widetilde{E})),
\]
where $\widetilde{E} := \frac{\tu^2}{2} + \frac{R}{\gamma-1}\tth$.
For notational convenience, we write
\[
\eta(U|\tU) := \eta((v,u,E)|(\tv,\tu,\widetilde{E})).
\]
Then, $\eta(U|\tU)$ is explicitly given by (see, for example, \cite{KVW-NSF})
\begin{equation*}
    \eta(U|\tU) :=R\left(\frac{v}{\tv}-1-\log\frac{v}{\tv}\right)+\frac{R}{\gamma-1}\left(\frac{\theta}{\tth}-1-\log\frac{\theta}{\tth}\right)+\frac{(u-\tu)^2}{2\tth}.
\end{equation*}
	
Then, using the convex function $\Phi(z) := z-1-\ln z$, $\eta(U|\tU)$ can be rewritten as  
\begin{equation*}
    \eta(U|\tU)=R\Phi\left(\frac{v}{\tv}\right)+\frac{R}{\gamma-1}\Phi\left(\frac{\theta}{\tth}\right)+\frac{(u-\tu)^2}{2\tth}.
\end{equation*}

\begin{lemma}\label{lem:rel_1}
    Let $U$ be the solution to the NSCC system \eqref{eq:t_xi_sys} and $\tU$ be the composite wave defined in \eqref{def:cw}. Then, 
    \begin{equation}\label{est:zero}
        \begin{aligned}
            &\frac{d}{dt}\bigg[\int_\R a\tth\eta(U|\tU)\,d\xi + \frac{1}{3}\frac{\tau}{\kappa}\int_\R a\frac{\tv}{2\tth}Q^2\,d\xi + \frac{2}{3}\tau\int_\R\frac{a}{\theta}\vt_\xi Q\,d\xi \bigg] \\
            &\qquad = \sX(t)\bY(U) - \bJ^{good}(U) + \sum_{i=1}^{6}\bB_i(U) + \bS(U),
        \end{aligned}
    \end{equation}

    where
    \begin{align}
        \bY(U) &:= -\int_\R a_\xi\tth\eta(U|\tU)\,d\xi + \int_\R a\left[-R\theta^S_\xi\Phi\left(\frac{v}{\tv}\right)-\frac{R}{\gamma-1}\theta^S_\xi\Phi\left(\frac{\theta}{\tth}\right)\right]\,d\xi \nonumber\\
        &\quad + \int_\R a\left[u^S_\xi \psi+\frac{v^S_\xi\tp}{\tv} \phi + \frac{R}{\gamma-1}\frac{\theta^S_\xi}{\tth}\vt\right]\,d\xi \nonumber\\
        &\quad + \frac{1}{3}\left[-\frac{\tau}{\kappa}\int_\R a_\xi\frac{\tv Q^2}{2\tth}\,d\xi + \frac{\tau}{\kappa}\int_\R\frac{a\tv}{\tth}Qq^S_\xi\,d\xi - \frac{\tau}{\kappa}\int_\R\frac{a}{\tth}\frac{Q^2}{2}v^S_\xi\,d\xi + \frac{\tau}{\kappa}\int_\R\frac{a}{\tth^2}\tv\frac{Q^2}{2}\theta^S_\xi\,d\xi\right] \nonumber\\
        &\quad + \frac{2}{3}\tau\left[\int_\R\frac{a}{\theta}\vt_\xi q^S_\xi\,d\xi - \int_\R\frac{a_\xi}{\theta}\vt_\xi Q\,d\xi - \int_\R\frac{a}{\theta}Q_\xi\theta^S_\xi\,d\xi\right], \nonumber\\
        \bJ^{good}(U) &:= \sigma\int_\R a_\xi\tth\eta(U|\tU)\,d\xi + \int_\R a\frac{\mu}{v}|\psi_\xi|^2\,d\xi \nonumber\\
        &\quad + \frac{1}{3}\left[\int_\R\frac{\tau\sigma}{\kappa}\left(\frac{a\tv}{\tth}\right)_\xi\frac{Q^2}{2}\,d\xi +\int_\R\frac{a\tv}{\tth\kappa}Q^2\,d\xi\right] + \frac{2}{3}\int_\R\frac{\kappa a}{v\theta}|\vt_\xi|^2\,d\xi, \nonumber\\
        \bB_1(U) &:= \int_\R a\left[R((\theta^R_t-\sigma\theta^R_\xi)-\sigma\theta^S_\xi)\Phi\left(\frac{v}{\tv}\right) - \frac{\tp\tu_\xi}{v\tv}\phi^2\right]\,d\xi \nonumber\\
        &\quad + \int_\R a\left[\frac{R}{\gamma-1}((\theta^R_t-\sigma\theta^R_\xi)-\sigma\theta^S_\xi)\Phi\left(\frac{\theta}{\tth}\right)-\frac{\tu_\xi}{\theta}\vt(p-\tp) + \tp\tu_\xi\frac{\vt^2}{\theta\tth}\right]\,d\xi, \nonumber\\
        \bB_2(U) &:= \int_\R a_\xi \psi(p-\tp)\,d\xi, \nonumber\\
        \bB_3(U) &:= \int_\R a\left[\mu\psi\left(\frac{u_\xi}{v}-\frac{\tu_\xi}{\tv}\right)\right]_\xi\,d\xi + \int_\R a\frac{\vt^2}{\theta\tth}\tq_\xi\,d\xi \nonumber\\
        &\quad + \int_\R a\left[-\mu\tu_\xi\psi_\xi\left(\frac{1}{v}-\frac{1}{\tv}\right) + \mu\frac{\vt}{\theta}\left(\frac{u_\xi^2}{v}-\frac{\tu_\xi^2}{\tv}\right) -\mu \frac{\tu^2_\xi}{\tv}\frac{\vt^2}{\theta\tth}\right]\,d\xi, \nonumber\\
        \bB_4(U) &:= \frac{1}{3}\bigg[-\int_\R\frac{a}{\tth}Q\vt_\xi\left(\frac{\tv}{v}-1\right)\,d\xi - \int_\R\frac{a}{\tth}Q\tth_\xi\left(\frac{\tv}{v}-1\right)\,d\xi + \frac{\tau}{\kappa}\int_\R\frac{aQ^2}{2\tth}(\sigma\tv_\xi + \tu_\xi)\,d\xi \nonumber\\
        &\quad\qquad - \frac{\tau}{\kappa}\int_\R\frac{a}{\tth^2}\tv\frac{Q^2}{2}\frac{\gamma-1}{R}\bigg(\sigma\frac{R}{\gamma-1}\tth_\xi - \tp\tu_\xi-\tq_\xi +\mu \frac{\tu_\x^2}{\tv}\bigg)\,d\xi \bigg], \nonumber\\
        \bB_5(U) &:= \frac{2}{3} \bigg[- \tau \int_\R \frac{a \theta_t}{\theta^2} \vt_\xi Q \,d\xi - \tau \int_\R \left(\frac{a}{\th}\right)_\x \vt_t Q \,d\xi + \int_\R \frac{a \kappa}{\theta} \vt_\xi \tth_\xi \frac{\phi}{v \tv} \,d\xi \nonumber \\
        &\quad \qquad + \tau \frac{\gamma - 1}{R} \int_\R \frac{a}{\theta} Q_\xi (p u_\xi - \tp \tu_\xi) \,d\xi + \tau \frac{\gamma - 1}{R} \int_\R \frac{a}{\theta} |Q_\xi|^2 \,d\xi \nonumber\\
        &\quad \qquad - \mu \tau \frac{\gamma - 1}{R} \int_\R \frac{a}{\theta} Q_\xi \left( \frac{u_\xi^2}{v} - \frac{\tu_\xi^2}{\tv} \right) \,d\xi \bigg]\nonumber\\
        \bB_6(U) &:= \int_\R \frac{a_\xi}{\theta}\vt Q\,d\x -\int_\R a\frac{\theta_\xi\vt}{\theta^2}Q\,d\xi + \frac{1}{3}\int_\R a\left(\frac{1}{\th} - \frac{1}{\tth}\right)Q\vt_\xi\,d\x, \nonumber\\
        \bS(U) &:= -\int_\R a\left[\cP_1\psi + \cP_2\frac{\vt}{\tth}\right]\,d\xi + \frac{1}{3}\left[-\int_\R\frac{a\tv}{\tth\kappa}Q\cP_3\,d\xi - \frac{\tau}{\kappa}\frac{\gamma-1}{R}\int_\R\frac{a\tv}{\tth^2}\frac{Q^2}{2}\cP_2\,d\xi\right] \nonumber\\
        &\quad +\frac{2}{3}\left[-\int_\R\frac{a}{\theta}\vt_\xi\cP_3\,d\xi +\tau \frac{\gamma-1}{R}\int_\R \frac{a}{\theta}Q_\xi\cP_2\,d\xi\right]. \label{def:S}
    \end{align}
\end{lemma}

\begin{proof}
    First, note that
    \begin{equation}\label{eq:rel_0}
    \begin{aligned}
        &\frac{d}{dt} \int_\R a \tth \eta(U|\tU)\, d\xi = - \sX(t) \int_\R a_\xi \tth \eta(U|\tU)\, d\xi + \int_\R a \partial_t \left[ R \tth \Phi \left( \frac{v}{\tv} \right) + \frac{R \tth}{\gamma - 1} \Phi \left( \frac{\theta}{\tth} \right) + \frac{\psi^2}{2} \right]\, d\xi.
    \end{aligned}
    \end{equation}
    Following the computation in \cite[Lemma 4.3]{KVW-NSF}, we obtain
    \begin{equation}\label{eq:rel_1}
        \partial_t \left[ R \tth \Phi \left( \frac{v}{\tv} \right) \right] - \partial_\xi \left[ R \sigma \tth \Phi \left( \frac{v}{\tv} \right) \right] = R (\tth_t - \sigma \tth_\xi) \Phi \left( \frac{v}{\tv} \right) + \sX(t) v^S_\xi \frac{\tp}{\tv}\phi + R \tth \left( \frac{1}{\tv} - \frac{1}{v} \right) \psi_\xi - \frac{\tp \tu_\xi}{v \tv} \phi^2.
    \end{equation}
    Similarly, using $\eqref{eq:cw_sys}_3$ and $\eqref{eq:pertur_sys}_3$, we have
    \begin{equation}\label{eq:rel_2}
        \begin{aligned}
            &\partial_t \left[ \frac{R \tth}{\gamma - 1} \Phi \left( \frac{\theta}{\tth} \right) \right] - \partial_\xi \left[ \frac{R \sigma \tth}{\gamma - 1} \Phi \left( \frac{\theta}{\tth} \right) \right] \\
            &\quad= \frac{R}{\gamma - 1} (\tth_t - \sigma \tth_\xi) \Phi \left( \frac{\theta}{\tth} \right) + \sX(t) \frac{R}{\gamma - 1} \frac{\theta^S_\xi}{\tth} \vt - \frac{R}{v} \vt \psi_\xi - \frac{\tu_\xi}{\theta} \vt (p - \tp) + \tp \tu_\xi \frac{\vt^2}{\theta \tth}\\
            &\quad  - \frac{\vt}{\theta} \left( Q_\xi + \left( 1 - \frac{\theta}{\tth} \right) \tilde{q}_\xi \right) + \mu \frac{\vt}{\theta} \left( \frac{u_\xi^2}{v} - \frac{(\tu_\xi)^2}{\tv} - \frac{\vt}{\tth} \frac{(\tu_\xi)^2}{\tv} \right) - \frac{\vt}{\tth} \cP_2.
        \end{aligned}
    \end{equation}

    Using $\eqref{eq:pertur_sys}_2$, we can get 
    \begin{equation}\label{eq:rel_3}
        \begin{aligned}
            \partial_t \left[ \frac{\psi^2}{2} \right] - \partial_\xi \left[ \sigma \frac{\psi^2}{2} \right] & = \sX(t) u^S_\xi \psi - \big[ (p - \tp)\psi \big]_\xi + (p - \tp)\psi_\xi \\
            &\quad + \left[ \mu \left( \frac{u_\xi}{v} - \frac{\tu_\xi}{\tv} \right)\psi \right]_\xi - \frac{\mu}{v} |\psi_\xi|^2 - \mu \psi_\xi \tu_\xi \left( \frac{1}{v} - \frac{1}{\tv} \right) - \psi \cP_1.
        \end{aligned}
    \end{equation}

    Therefore, summing \eqref{eq:rel_1}, \eqref{eq:rel_2}, and \eqref{eq:rel_3} yields
    \begin{equation*}
        \begin{aligned}
            &\partial_t \left[ R \tth \Phi \left( \frac{v}{\tv} \right) + \frac{R \tth}{\gamma - 1} \Phi \left( \frac{\theta}{\tth} \right) + \frac{\psi^2}{2} \right] \\
            &= \sigma \partial_\xi \left[ \tth \eta(U|\tU) \right] + (\tth_t - \sigma \tth_\xi) \left[ R \Phi \left( \frac{v}{\tv} \right) + \frac{R}{\gamma - 1} \Phi \left( \frac{\theta}{\tth} \right) \right]+ \sX(t) \left[ \frac{v^S_\xi \tp}{\tv}\phi + \frac{R}{\gamma - 1} \frac{\theta^S_\xi}{\tth} \vt + u^S_\xi \psi \right] \\
            &\quad - \frac{\tp \tu_\xi}{v \tv} \phi^2 - \frac{\tu_\xi}{\theta} \vt (p - \tp) + \partial_\xi \left[ \mu \psi \left( \frac{u_\xi}{v} - \frac{\tu_\xi}{\tv} \right) - (p - \tp)\psi \right] - \mu \psi_\xi \tu_\xi \left( \frac{1}{v} - \frac{1}{\tv} \right) + \mu \frac{\vt}{\theta} \left( \frac{u_\xi^2}{v} - \frac{\tu_\xi^2}{\tv} \right)  \\
            &\quad- \cP_1 \psi - \cP_2 \frac{\vt}{\tth} - \frac{\mu}{v} |\psi_\xi|^2 - \mu \frac{\vt^2}{\theta \tth} \frac{\tu_\xi^2}{\tv} + \tp \tu_\xi \frac{\vt^2}{\theta \tth} - \frac{\vt}{\theta} Q_\xi + \frac{\vt^2}{\theta \tth} \tilde{q}_\xi.
        \end{aligned}
    \end{equation*}

    Substituting the above equation into \eqref{eq:rel_0} and using the relation 
    \begin{equation*}
        \begin{aligned}
            \tth_t-\sigma\tth_\xi = \theta^R_t -\sigma\theta^R_\xi - \sigma\theta^S_\xi - \sX(t)\theta^S_\xi
        \end{aligned}
    \end{equation*}
    yields the following:
    \begin{equation}\label{eq:rel_l2}
        \begin{aligned}
            &\frac{d}{dt} \int_\R a \tth \eta(U|\tU) \,d\xi \\
            &\quad = \sX(t) \Bigg[ - \int_\R a_\xi \tth \eta(U|\tU)\, d\xi + \int_\R a \left( - R \theta^S_\xi \Phi \left( \frac{v}{\tv} \right) - \frac{R}{\gamma - 1} \theta^S_\xi \Phi \left( \frac{\theta}{\tth} \right) \right) \,d\xi \\
            &\qquad\qquad\quad + \int_\R a \left(u^S_\xi \psi + \frac{v^S_\xi \tp}{\tv} \phi + \frac{R}{\gamma - 1} \frac{\theta^S_\xi}{\tth} \vt \right) \,d\xi \Bigg] \\
            &\quad + \int_\R a_\xi \psi(p - \tp) d\xi + \int_\R a \left[ R \left( (\theta^R_t - \sigma \theta^R_\xi) - \sigma \theta^S_\xi \right) \Phi \left( \frac{v}{\tv} \right) - \frac{\tp \tu_\xi}{v \tv} \phi^2 \right] \,d\xi \\
            &\quad + \int_\R a \left[ \frac{R}{\gamma - 1} \left( (\theta^R_t - \sigma \theta^R_\xi) - \sigma \theta^S_\xi \right) \Phi \left( \frac{\theta}{\tth} \right) - \frac{\tu_\xi}{\theta}\vt(p - \tp) + \tp \tu_\xi \frac{\vt^2}{\theta \tth} \right] \,d\xi \\
            &\quad + \bB_3(U) \underbrace{- \int_\R a\frac{\vt Q_\xi}{\th}\,d\x}_{=:\mathcal{A}_1} - \int_\R a \left[ \cP_1 \psi + \cP_2 \frac{\vt}{\tth} \right] \,d\xi - \left[ \sigma \int_\R a_\xi \tth \eta(U|\tU) \,d\xi + \int_\R a \frac{\mu}{v} |\psi_\xi|^2 \,d\xi \right].
        \end{aligned}
    \end{equation}

    To cancel the term $\mathcal{A}_1$ in \eqref{eq:rel_l2}, we choose a suitable weight in the $L^2$ estimate for $Q$, as follows.
    
    From \eqref{eq:pertur_sys}$_4$, we have 
    \begin{equation}\label{eq:Q21}
    \begin{aligned}
        \frac{d}{dt} \int_\R a \frac{\tau}{\kappa} \frac{\tv Q^2}{2\tth} \,d\xi &= \frac{\tau}{\kappa} \int_\R \left( -\sX(t) a_\xi \right) \frac{\tv Q^2}{2\tth} \,d\xi + \frac{\tau}{\kappa} \int_\R a \frac{\tv}{\tth} QQ_t \,d\xi + \frac{\tau}{\kappa} \int_\R a \left( \frac{\tv}{\tth} \right)_t \frac{Q^2}{2} \,d\xi\\
            &= -\frac{\tau}{\kappa} \sX(t)\int_\R a_\xi \frac{\tv Q^2}{2\tth} \,d\xi + \int_\R \frac{a}{\kappa}\frac{ \tv}{\tth} Q \left[ \tau \sigma Q_\xi - Q + \tau \sX(t) q^S_\xi - \cP_3 \right] \,d\xi \\
            &\quad - \int_\R \frac{a}{\tth} Q \left( \frac{\tv}{v} \theta_\xi - \tth_\xi \right) \,d\xi + \frac{\tau}{\kappa} \int_\R a \left( \frac{\tv}{\tth} \right)_t \frac{Q^2}{2} \,d\xi.
    \end{aligned}
    \end{equation}

    The last two terms can be further decomposed as
    \begin{equation}\label{eq:Q22}
        \begin{split}
            &\begin{aligned}
                 -\int_\R \frac{a}{\tth}Q \left( \frac{\tv}{v} \theta_\xi - \tth_\xi \right)\,d\x = -\int_\R \frac{a}{\tth}Q\vt_\x\,d\x - \int_\R \frac{a}{\tth}Q\vt_\x\left(\frac{\tv}{v} -1\right)\,d\x -  \int_\R \frac{a}{\tth}Q \tth_\x \left(\frac{\tv}{v} -1\right)\,d\x,
            \end{aligned}\\
            &\begin{aligned}
            \frac{\tau}{\kappa}\int_\R a \left( \frac{\tv}{\tth} \right)_t \frac{Q^2}{2} \,d\xi &=  \frac{\tau}{\kappa} \int_\R \frac{a}{\tth} \frac{Q^2}{2} \left( \sigma \tv_\xi - \sX(t) v^S_\xi + \tu_\xi \right) \,d\xi \\
            &\quad - \frac{\tau}{\kappa} \int_\R \frac{a \tv}{\tth^2} \frac{Q^2}{2} \frac{\gamma - 1}{R} \left( \sigma \frac{R}{\gamma - 1} \tth_\xi - \frac{R}{\gamma - 1} \sX(t) \theta^S_\xi - \tp \tu_\xi - \tq_\xi + \mu \frac{\tu_\xi^2}{\tv} + \cP_2 \right) \,d\xi.    
            \end{aligned}
        \end{split}
    \end{equation}
    Substituting \eqref{eq:Q22} into \eqref{eq:Q21} and multiplying \eqref{eq:Q21} by $\frac{1}{3}$, we obtain
    \begin{equation}\label{eq:q_l2}
        \begin{aligned}
            &\frac{d}{dt}\frac{1}{3}\int_\R a \frac{\tau}{\kappa} \frac{\tv Q^2}{2\tth} \,d\xi \\
            &\quad= \dot{X}(t) \frac{1}{3}\left[-\frac{\tau}{\kappa}\int_\R a_\xi\frac{\tv Q^2}{2\tth}\,d\xi + \frac{\tau}{\kappa}\int_\R\frac{a\tv}{\tth}Qq^S_\xi\,d\xi - \frac{\tau}{\kappa}\int_\R\frac{a}{\tth}\frac{Q^2}{2}v^S_\xi\,d\xi + \frac{\tau}{\kappa}\int_\R\frac{a}{\tth^2}\tv\frac{Q^2}{2}\theta^S_\xi\,d\xi\right]\\
            &\qquad - \frac{1}{3}\left[\int_\R\frac{\tau\sigma}{\kappa}\left(\frac{a\tv}{\tth}\right)_\xi\frac{Q^2}{2}\,d\xi +\int_\R\frac{a\tv}{\tth\kappa}Q^2\,d\xi\right] + \bB_4(U) \\
            &\qquad +\frac{1}{3}\left[-\int_\R\frac{a\tv}{\kappa\tth}Q\cP_3\,d\xi - \frac{\tau}{\kappa}\frac{\gamma-1}{R}\int_\R\frac{a\tv}{2\tth^2}Q^2\cP_2\,d\xi\right]\underbrace{- \frac{1}{3}\int_\R \frac{a}{\tth} Q \vt_\xi \,d\xi}_{=:\mathcal{A}_2}.
        \end{aligned}
    \end{equation}

    Now, to obtain the dissipation in $\th$ and cancel the remaining leading-order terms in $\mathcal{A}_1+\mathcal{A}_2$, we also consider an energy functional involving $\vt_\x Q$ with a suitable weight. To this end, we first multiply $\eqref{eq:pertur_sys}_4$ by $\frac{a}{\theta}\vt_\xi$, and integrate with respect to $\xi$ to have
    \[
    \begin{aligned}
        \tau \int_\R \frac{a}{\th}\vt_\x Q_t\,d\xi = \int_\R \frac{a}{\th}\vt_\x \left(\tau\sigma Q_\x - Q -\kappa\left(\frac{\vt_\x}{v} - \tth_\x \frac{\phi}{v\tv}\right) +\tau\dot{X}q_\x^S -\cP_3 \right)\,d\x.
    \end{aligned}
    \]
    
    Using the identity:
    \[
    \begin{aligned}
    \tau \int_\R \frac{a}{\th}\vt_\x Q_t\,d\xi &=  \tau \frac{d}{dt}\int_\R \frac{a}{\th}\vt_\x Q \,d\x - \tau \int_\R \left(\frac{a}{\th}\right)_t\vt_\x Q\,d\xi - \tau \int_\R \frac{a}{\th}\vt_{\x t}Q\,d\x\\
    &=\tau \frac{d}{dt}\int_\R \frac{a}{\th}\vt_\x Q \,d\x + \tau \int_\R \left( \dot{X}\frac{a_\x}{\th} + \frac{a \th_t}{\th^2} \right)\vt_\x Q \,d\x + \tau \int_\R \left(\frac{a}{\th}\right)_\x \vt_t Q\,d\xi + \tau \int_\R \frac{a}{\th}\vt_t Q_\x d\x,
    \end{aligned}
    \]
    we obtain
    \begin{equation}\label{eq:Qth1}
    \begin{aligned}
        \tau \frac{d}{dt} \int_\R \frac{a}{\theta} \vt_\xi Q \,d\xi &= \tau \dot{X}(t)\left[\int_\R \frac{a}{\th}\vt_\x q_\x^S\,d\x - \int_\R \frac{a_\x}{\th}\vt_\x Q\,d\x \right]  - \int_\R \frac{\kappa a}{v\th}|\vt_\xi|^2\,d\x - \int_\R \frac{a}{\th}\vt_\x Q\,d\x\\
        &\quad -\tau\int_\R \frac{a \th_t}{\th^2}\vt_\x Q \,d\x - \tau \int_\R \left(\frac{a}{\th}\right)_\x \vt_t Q \,d\x + \int_\R \frac{a \kappa}{\theta} \vt_\xi \tth_\xi \frac{\phi}{v \tv} \,d\xi - \int_\R \frac{a}{\theta} \vt_\xi \cP_3 \,d\xi\\
        &\quad - \tau \int_\R \frac{a}{\th}(\vt_t - \sigma \vt_\x)Q_\x\,d\x.
    \end{aligned}    
    \end{equation}
    From \eqref{eq:pertur_sys}$_3$, we have
    \begin{equation}\label{eq:Qth2}
    \int_\R \frac{a}{\th}(\vt_t - \sigma \vt_\x)Q_\x \,d\x = \int_\R \frac{a}{\th}\frac{\gamma-1}{R}\left(\frac{R}{\gamma-1}\dot{X}(t)\th_\x^S - (pu_\x - \tp \tu_\x) - Q_\x + \mu\left(\frac{u_\x^2}{v} - \frac{\tu_\x^2}{\tv}\right) - \cP_2 \right)Q_\x\,d\x.
    \end{equation}
    Substituting \eqref{eq:Qth2} into \eqref{eq:Qth1} and multiplying \eqref{eq:Qth1} by $\frac{2}{3}$, we obtain 
    \begin{equation}\label{eq:th_q_l2}
        \begin{aligned}
            &\tau \frac{d}{dt} \frac{2}{3}\int_\R \frac{a}{\theta} \vt_\xi Q \,d\xi \\
            &= \tau \sX(t) \frac{2}{3}\left[ \int_\R \frac{a}{\theta} \vt_\xi q^S_\xi \,d\xi - \int_\R \frac{a_\xi}{\theta} \vt_\xi Q \,d\xi - \int_\R \frac{a}{\theta} Q_\xi \theta^S_\xi \,d\xi \right] - \frac{2}{3}\int_\R \frac{\kappa a}{v \theta} |\vt_\xi|^2 \,d\xi \underbrace{- \frac{2}{3}\int_\R \frac{a}{\theta} \vt_\xi Q \,d\xi}_{=:\mathcal{A}_3} \\
            &\quad + \bB_5(U) - \frac{2}{3}\int_\R \frac{a}{\theta} \vt_\xi \cP_3 \,d\xi + \frac{2}{3}\tau \frac{\gamma - 1}{R}\int_\R \frac{a}{\theta} Q_\xi \cP_2 \,d\xi.
        \end{aligned}
    \end{equation}
    Finally, summing the terms $\mathcal{A}_1$, $\mathcal{A}_2$, and $\mathcal{A}_3$ from \eqref{eq:rel_l2}, \eqref{eq:q_l2}, and \eqref{eq:th_q_l2}, respectively, and using integration by parts, we have
    \begin{equation}\label{der:B6}
    \begin{aligned}
    \mathcal{A}_1 +\mathcal{A}_2 + \mathcal{A}_3 &= -\int_\R \frac{a}{\th}\vt Q_\x \,d\x -\frac{1}{3}\int_\R \frac{a}{\tth} \vt_\x Q\,d\x - \frac{2}{3} \int_\R \frac{a}{\th}\vt_\x Q\,d\x\\
    &= \int_\R \left(\frac{a}{\th}\right)_\x \vt Q\,d\x + \int_\R \frac{a}{\th}\vt_\x Q\,d\x-\frac{1}{3}\int_\R \frac{a}{\tth} \vt_\x Q\,d\x - \frac{2}{3} \int_\R \frac{a}{\th}\vt_\x Q\,d\x\\
    &= \int_\R \left(\frac{a}{\th}\right)_\x \vt Q\,d\x + \frac{1}{3}\int_\R a \left(\frac{1}{\th} - \frac{1}{\tth}\right)\vt_\x Q\,d\x = \bB_6(U).
    \end{aligned}
    \end{equation}
    Therefore, combining \eqref{eq:rel_l2}, \eqref{eq:q_l2}, \eqref{eq:th_q_l2}, and \eqref{der:B6}, we obtain the desired estimate in Lemma~\ref{lem:rel_1}.
    \begin{remark}
       The coefficients $\frac{1}{3}$ and $\frac{2}{3}$ in \eqref{eq:q_l2} and \eqref{eq:th_q_l2} are chosen to cancel the term $\mathcal{A}_1$, while retaining enough dissipation to apply the method of $a$-contraction with shifts; see \eqref{est:D_1} and \eqref{est:lead}.
    \end{remark}

\end{proof}

\subsection{Wave interaction estimates}
\begin{lemma}\label{lem:int_est}
 Let $\cP^I_i$ and $\cP^R_i$, $i=1,\,2,\,3$, be defined by \eqref{def:p^I} and $\eqref{def:p^R}$, respectively. We define $R_i$ for $i=1,2,3$ as
    \begin{equation*}
        \begin{aligned}
            R_1 := |(v^R_\xi,\theta^R_\xi)||(v^S-v_m,\theta^S-\theta_m)|, \quad
            R_2 := |(v^S_\xi,\theta^S_\xi)||(v^R-v_m,\theta^R-\theta_m)|, \quad 
            R_3 := |v^R_\xi||v^S_\xi|.
        \end{aligned}
    \end{equation*}
    Under the assumptions of Proposition~\ref{prop:apri}, there exists a constant $C>0$, independent of $T$, $\dr$, $\ds$, and $\e_R$ such that 
    \begin{equation}\label{eq:Ri_est}
        \begin{aligned}
         \norm{R_1}_{L^2}&\le C\ds\dr\e_R^{1/2}e^{-C\ds t}+C\ds\dr\e_R^{1/2}(1+\e_R^2t^2)^{-l/2},\\
         \norm{R_2}_{L^2}&\le C\dr\ds^{3/2}e^{-C\ds t}+C\dr\ds^{3/2}(1+\e_R^2t^2)^{-l/4},\\
         \norm{R_3}_{L^2}&\le C\ds^2\dr\e_R^{1/2}e^{-C\ds t}+C\ds^2\dr\e_R^{1/2}(1+\e_R^2t^2)^{-l/2}.
        \end{aligned}
    \end{equation}
    
    As a consequence, we have
    \begin{equation*}
        \begin{aligned}
            \|\cP^I_i(t,\cdot)\|_{L^2} &\le C(\ds\dr\e_R^{1/2} + \dr\ds^{3/2})e^{-C\ds t} + C(\ds\dr\e_R^{1/2} +\ds^{3/2}\dr)(1+\e_R^2t^2)^{-\frac{l}{4}}, \\
            \|\cP^R_i(t,\cdot)\|_{L^1} &\le C\min\left\{ \delta_R^2\e_R, \frac{\delta_R + \delta_R^{1/l}}{(1+t)^{1-1/l}} \right\}, \\
            \|\cP_i^R(t,\cdot)\|_{L^2}^2 &\le C \min\left\{\delta_R^4\e_R^{3},\frac{\dr + \dr^{2/l}}{(1+t)^{2-2/l}}\right\}, 
        \end{aligned}
    \end{equation*}
    for all $t \in [0,T]$ and $i=1,2,3$, where $l \ge 14$ is fixed.

    Consequently, if we take $\e_R = \sqrt{\ds}$, we have
    \begin{equation*}
        \int_0^t\|\cP_i(s,\cdot)\|_{L^2}^2 \,ds \le C\ds^{1/2}
    \end{equation*}
    for all $t\in[0,T]$ and $i=1,2,3$.
\end{lemma}

\begin{proof}
Since the estimates for $R_i$, $i=1,2,3$, and $\cP_i^I$, $i=1,2,3$,
follow from the same arguments as in \cite{NSFK},
we omit their proofs. The estimates for $\cP^R_1$ and $\cP^R_2$ can be obtained in the same manner as that for $\cP^R_3$, so it suffices to derive the estimate
for $\cP_3^R$. Recalling \eqref{def:p^R} and using \eqref{eq:sr_sys}, we obtain
\begin{equation*}
    \begin{aligned}
        |\cP^R_3| &\le C \Big[ |\theta^R_{\xi\xi}| + |\theta^R_\xi||v^R_\xi| + |\theta^R_{\xi t}| + |\theta^R_\xi||v^R_t| \Big] \le C \Big[ |(u^R_{\xi\xi}, \theta^R_{\xi\xi})| + |(v^R_\xi, u^R_\xi, \theta^R_\xi)|^2 \Big].
    \end{aligned}
\end{equation*}
Consequently,
\[
\|\cP^R_3\|_{L^1} \le C \Big[ \|(u^R_{\xi\xi}, \theta^R_{\xi\xi})\|_{L^1} + \|(v^R_\xi, u^R_\xi, \theta^R_\xi)\|^2_{L^2} \Big], \quad \|\cP_3^R\|_{L^2}^2 \le C \Big[ \|(u^R_{\xi\xi}, \theta^R_{\xi\xi})\|_{L^2}^2 + \|(v^R_\xi, u^R_\xi, \theta^R_\xi)\|_{L^4}^4 \Big].
\]
Lemma~\ref{lem:rar_prop} yields
\[
\begin{aligned}
    &\|(v^R_\xi, u^R_\xi, \theta^R_\xi)\|_{L^2}\le C \min\left\{\delta_R\e_R^{1/2},\frac{\delta_R^{1/2}}{(1+t)^{1/2}}\right\},\quad  \|(v^R_\xi, u^R_\xi, \theta^R_\xi)\|_{L^4} \le C \min\left\{\delta_R\e_R^{3/4},\frac{\delta_R^{1/4}}{(1+t)^{3/4}}\right\},\\
    &\|(u^R_{\xi\xi},\theta^R_{\xi\xi})\|_{L^1} \le C \min\left\{\delta_R\e_R,\frac{\delta_R + \delta_R^{1/l}}{(1+t)^{1-1/l}}\right\}, \quad \|(u^R_{\xi\xi},\theta^R_{\xi\xi})\|_{L^2} \le C \min\left\{\delta_R\e_R^{3/2},\frac{\dr^{1/2} + \dr^{1/l}}{(1+t)^{1-1/l}}\right\}.
\end{aligned}
\]
Combining these estimates (recall that we have assumed $\delta_R\geq 1$), we conclude that
\[
\|\cP^R_3\|_{L^1} \le C\min\left\{ \delta_R^2\e_R, \frac{\delta_R + \delta_R^{1/l}}{(1+t)^{1-1/l}} \right\}, \quad \|\cP_3^R\|_{L^2}^2 \le C \min\left\{\delta_R^4\e_R^{3},\frac{\dr + \dr^{2/l}}{(1+t)^{2-2/l}}\right\}.
\]
\end{proof}


\subsection{Decompositions}

We decompose $\bB_1(U)$ into a leading-order term $\widetilde{\bB}_1(U)$, a remainder of lower-order terms, and the good term $\cG^R(U)$ defined in \eqref{def:G^sr}, where 
\begin{equation}\label{def:B_1,G^R}
    \begin{aligned}
        \widetilde{\bB}_1(U) &:= \int_\R a v^S_\xi \left(\frac{(\gamma+1)p_m\sigma_m}{2(v_m)^2}\phi^2 + \frac{R\sigma_m}{2v_m\theta_m}\vt^2 - \frac{p_m\sigma_m}{v_m\theta_m}\phi\vt\right)\,d\xi, 
    \end{aligned}
\end{equation}

For this, let
\begin{equation*}
    \begin{aligned}
        \bB_1(U) &= \int_\R a\left[R((\theta^R_t-\sigma\theta^R_\xi)-\sigma\theta^S_\xi)\Phi\left(\frac{v}{\tv}\right) - \frac{\tp\tu_\xi}{v\tv}\phi^2\right]\,d\xi \\
        &\qquad + \int_\R a\left[\frac{R}{\gamma-1}((\theta^R_t-\sigma\theta^R_\xi)-\sigma\theta^S_\xi)\Phi\left(\frac{\theta}{\tth}\right)-\frac{\tu_\xi}{\theta}\vt(p-\tp) + \tp\tu_\xi\frac{\vt^2}{\theta\tth}\right]\,d\xi \\
        & =: \bB_{11}(U) + \bB_{12}(U).
    \end{aligned}
\end{equation*}
Using 
\[
\begin{aligned}
    &\Phi\left(\frac{v}{\tv}\right) = \frac{1}{2\tv^2}\phi^2 + O(|\phi|^3), \quad \Phi\left(\frac{\th}{\tth}\right) = \frac{1}{2\tth^2}\vt^2 + O(|\vt|^3),\\
    &\th_t^R - \sigma \th_\x^R = -\frac{\gamma-1}{R}p^R u_\x^R, \quad -\frac{R}{\gamma-1} \sigma \th_\x^S = -p^S u_\x^S + -q^S_\xi + \mu \frac{(u_\x^S)^2}{v^S} =  -p^S u_\x^S + O(\delta_S)|u_\x^S|,
\end{aligned}
\]
and
\[
p-\tp = \frac{R}{v}\vt - \frac{\tp}{v}\phi,
\]
we obtain the estimates for $\bB_{11}(U)$ and $\bB_{12}(U)$ (see \cite[Section 4.4]{KVW-NSF} for details): 
\begin{equation*}
    \begin{aligned}
        \bB_{11}(U) \leq & - \int_\R a \frac{(\gamma+1)\tp}{2\tv^2} u^R_\xi \phi^2 \,d\xi + C \int_\R a (\e_1 + \delta_S) |u^R_\xi| \phi^2 \,d\xi \\
        & + \int_\R a \left[ \frac{(\gamma+1)p_m \sigma_m}{2\tv^2} v^S_\xi \phi^2 \right] \,d\xi + C \int_\R a (|v^R - v_m| + |\th^R - \th_m| + \delta_S + \e_1) |v^S_\xi| \phi^2 \,d\xi,
    \end{aligned}
\end{equation*}

and
\begin{equation*}
    \begin{aligned}
        \bB_{12}(U) \leq & \int_\R a u^R_\xi \left( -\frac{R}{2\tv\tth} \vt + \frac{\tp}{\tv\tth} \phi \right) \vt \,d\xi + C \int_\R a (\delta_S + \e_1) (|v^S_\xi| + |u^R_\xi|) |(\phi,\vt)|^2 \,d\xi \\
    & + \int_\R a \left[ \frac{\sigma_m v^S_\xi}{2 v_m \theta_m} (R \vt - 2 p_m \phi) \vt\right] \,d\xi + C \int_\R a (|v^R - v_m| + |\th^R - \th_m|) |v^S_\xi| |(\phi,\vt)|^2 \,d\xi.
    \end{aligned}
\end{equation*}

Therefore, combining the above estimates, 
we obtain
\begin{equation*}
    \begin{aligned}
        \bB_1(U) &\leq \widetilde{\bB}_1(U) -\underbrace{\int_\R a u^R_\xi \left[\frac{(\gamma+1)\tp}{2\tv^2}\phi^2 +\frac{R}{2\tv\tth}\vt^2-\frac{\tp}{\tv\tth}\phi\vt\right]\,d\xi}_{=: B} \\
        & \quad + C \int_\R a|(v^R-v_m,\th^R-\th_m)||v^S_\xi||(\phi,\vt)|^2\,d\xi + C(\delta_S+\e_1)\int_\R a(|u^R_\xi|+|v^S_\xi|)|(\phi,\vt)|^2\,d\xi.
    \end{aligned}
\end{equation*}

By using 
\begin{equation*}
    2\phi\vt \leq \frac{2\tth}{\tv}\phi^2 + \frac{\tv}{2\tth}\vt^2,
\end{equation*}

we have
\begin{equation*}
    B \geq \int_\R a \frac{Ru^R_\xi}{2\tv^2}\left[\frac{(\gamma-1)\tth}{\tv}\phi^2 + \frac{\tv}{2\tth}\vt^2\right]\,d\xi \geq C_R\cG^R(U),
\end{equation*}

for some constant $C_R>0$. Thus,
\begin{equation*}
    \begin{aligned}
        \bB_1(U) &\leq \widetilde{\bB}_1(U) - C_R \cG^R(U) \\
        & \quad + C \int_\R a|(v^R-v_m,\th^R-\th_m)||v^S_\xi||(\phi,\vt)|^2\,d\xi + C(\delta_S+\e_1)\int_\R a(|u^R_\xi|+|v^S_\xi|)|(\phi,\vt)|^2\,d\xi.
    \end{aligned}
\end{equation*}

Therefore, from Lemma \ref{lem:rel_1}, we have
\begin{equation}\label{eq:l2_1}
    \begin{aligned}
        &\frac{d}{dt}\bigg[\int_\R a\tth\eta(U|\tU)\,d\xi + \frac{1}{3}\frac{\tau}{\kappa}\int_\R a\frac{\tv}{2\tth}Q^2\,d\xi + \frac{2}{3}\tau\int_\R\frac{a}{\theta}\vt_\xi Q\,d\xi \bigg] \\
        &\qquad \le \sX(t)\bY(U) + \widetilde{\bB}_1(U) + \sum_{i=2}^{7}\bB_i(U) + \bS(U) - C_R\cG^R(U) - \bG(U) -\bD(U) - \bQ(U).
    \end{aligned}
\end{equation}

Here, $\widetilde{\bB}_1(U)$ and $\cG^R(U)$ are as defined in \eqref{def:B_1,G^R} and \eqref{def:G^sr}, respectively, while we define
\begin{equation*}
    \begin{aligned}
        \bB_7(U) &:= C \int_\R a|(v^R-v_m,\th^R-\th_m)||v^S_\xi||(\phi,\vt)|^2\,d\xi + C(\delta_S+\e_1)\int_\R a(|u^R_\xi|+|v^S_\xi|)|(\phi,\vt)|^2\,d\xi,\\
        \bG(U) &:= \sigma\int_\R a_\xi\tth\eta(U|\tU)\,d\xi,\\
        \bD(U) &:= \int_\R a\frac{\mu}{v}|\psi_\xi|^2\,d\xi + \frac{2}{3}\int_\R\frac{\kappa a}{v\theta}|\vt_\xi|^2\,d\xi, \\
        \bQ(U) &:= \frac{1}{3}\left[\int_\R\frac{\tau\sigma}{\kappa}\left(\frac{a\tv}{\tth}\right)_\xi\frac{Q^2}{2}\,d\xi +\int_\R\frac{a\tv}{\tth\kappa}Q^2\,d\xi\right],
    \end{aligned}
\end{equation*}
and the remaining terms are as defined in Lemma \ref{lem:rel_1}.

We also decompose $\bY(U)$ as $\bY(U) := \sum_{i=1}^{4}\bY_i(U)$, where
\begin{align*}
    \begin{aligned}
        \bY_1(U) &:= \int_\R a u^S_\xi \psi\,d\xi + \int_\R a \frac{v^S_\xi\tp}{\tv}\phi \,d\xi + \int_\R a \frac{R}{\gamma-1}\frac{\theta^S_\xi}{\tth}\vt\,d\xi,\\
        \bY_2(U) &:=  - \int_\R a_\xi\tth\eta(U|\tU)\,d\xi - \int_\R a R\theta^S_\xi\Phi\left(\frac{v}{\tv}\right)\,d\xi  - \int_\R a \frac{R}{\gamma-1}\theta^S_\xi\Phi\left(\frac{\theta}{\tth}\right)\,d\xi  ,\\
        \bY_3(U) &:= \frac{1}{3}\frac{\tau}{\kappa}\left[-\int_\R a_\xi\frac{\tv Q^2}{2\tth}\,d\xi + \int_\R\frac{a\tv}{\tth}Qq^S_\xi\,d\xi -  \int_\R\frac{a}{\tth}\frac{Q^2}{2}v^S_\xi\,d\xi + \int_\R\frac{a\tv}{\tth^2}\frac{Q^2}{2}\theta^S_\xi\,d\xi\right],\\
        \bY_4(U) &:= \frac{2}{3}\tau\left[\int_\R\frac{a}{\theta}\vt_\xi q^S_\xi\,d\xi - \int_\R\frac{a_\xi}{\theta}\vt_\xi Q\,d\xi - \int_\R\frac{a}{\theta}Q_\xi\theta^S_\xi\,d\xi\right].
    \end{aligned}
\end{align*}
From the definition of the shift function in \eqref{def:shift}, we have
\begin{equation}\label{eq:sX}
    \sX(t) = -\frac{M}{\delta_S}\bY_1, 
\end{equation}

which yields 
\begin{equation}\label{eq:sXY}
    \sX(t)\bY(U) = -\frac{\delta_S}{M}|\sX(t)|^2 + \sX(t) \sum_{i=2}^{4}\bY_i(U).
\end{equation}

Thus, from \eqref{eq:l2_1}, \eqref{eq:sXY}, and Young's inequality, we have
\begin{equation}\label{eq:l2_2}
    \begin{aligned}
        &\frac{d}{dt}\bigg[\int_\R a\tth\eta(U|\tU)\,d\xi + \frac{1}{3}\frac{\tau}{\kappa}\int_\R a\frac{\tv}{2\tth}Q^2\,d\xi + \frac{2}{3}\tau\int_\R\frac{a}{\theta}\vt_\xi Q\,d\xi \bigg] \\
        &\quad \le -\frac{\delta_S}{2M}|\sX(t)|^2 + \widetilde{\bB}_1(U) +  \bB_2(U) - \bG(U) - \frac{3}{4}\bD(U) \\
        &\qquad -\frac{\delta_S}{4M}|\sX(t)|^2 + \frac{C}{\delta_S} \sum_{i=2}^{4}|\bY_i(U)|^2 + \sum_{i=3}^{7}\bB_i(U) + \bS(U) - C_R\cG^R(U) -\bQ(U) - \frac{1}{4}\bD(U).
    \end{aligned}
\end{equation}

\subsection{Leading order estimates}

\begin{lemma}\label{lem:leading}
    Under the hypotheses as in Proposition \ref{prop:apri}, there exist constants $C_S>0$ and $C>0$ such that 
    \begin{equation*}
        \begin{aligned}
            & -\frac{\delta_S}{2M}|\sX(t)|^2 + \widetilde{\bB}_1 + \bB_2 - \bG - \frac{3}{4}\bD \\
            &\qquad \leq -C_S\cG^S(U) + C\e_1^6\|(\phi,\psi,\vt)_\x\|^2_{L^2} + C\delta_S^{4/3}\left(\delta_R^{4/3}e^{-C\delta_St} + \frac{\delta_R^{4/3}}{(1+\e_R^2t^2)^{l/3}}\right),
        \end{aligned}
    \end{equation*}
    where
    \[
    \cG^S(U) := \int_\R |v^S_\xi||(\phi,\psi,\vt)|^2\,d\xi.
    \]
\end{lemma}

\begin{proof}
    We introduce new variables $y$ and $\omega$ as follows:
    \[
    \omega := u-\tu, \quad \text{and} \quad   y := \frac{v^S(\xi-X(t))-v_m}{\delta_S}.
    \]

    Then, from \eqref{est:vsmon}, the map $\xi \mapsto y$ is well-defined and $y \in [0,1]$. Moreover, it immediately follows that 
    \[
    \frac{dy}{d\xi} = \frac{v^S_\xi}{\delta_S} > 0.
    \]
$\bullet$ \textbf{Estimate of $\big(\bB_2(U) - \bG(U)\big)$}: First, recall that the term $\bB_2 - \bG$ is given by
        \begin{equation*}
            \int_\R a_\xi \psi(p-\tp)\,d\xi - \sigma\int_\R a_\xi\tth\eta(U|\tU)\,d\xi.
        \end{equation*}

        Following the computations as in \cite[Lemma 4.4]{KVW-NSF}, we find that there exists a constant $C > 0$ such that
        \begin{equation*}
            \begin{aligned}
                \psi(p-\tp) - \sigma\tth\eta(U|\tU) &\leq - \frac{R \sigma_m \theta_m}{2(v_m)^2} \left[\phi + \frac{\psi}{\sigma_m} \right]^2 - \frac{R \sigma_m}{2(\gamma - 1)\theta_m} \left[\vt - \frac{(\gamma - 1)\theta_m}{v_m \sigma_m}\psi \right]^2 \\
                &\quad + C \big( |(\phi,\vt)| + \delta_S + |(v^R - v_m, \theta^R - \theta_m)| \big) |(\phi,\psi,\vt)|^2,
            \end{aligned}
        \end{equation*}
        where $\sigma_m = \frac{\sqrt{\gamma R\theta_m}}{v_m}$.         Combining these estimates, we obtain
        \begin{equation}\label{est:B_2G}
            \bB_2(U) - \bG(U) \leq -\bG_1(U) - \bG_2(U) + \bB_{New}(U),
        \end{equation}

        where
        \begin{equation*}
            \begin{aligned}
                \mathbf{G}_1(U) &:= \frac{R\sigma_m\theta_m}{2(v_m)^2}\int_\R a_\xi \left[\phi+\frac{\psi}{\sigma_m}\right]^2\, d\xi, \qquad  \mathbf{G}_2(U) := \frac{R\sigma_m}{2(\gamma -1)\theta_m}\int_\R a_\xi \left[\vt-\frac{(\gamma-1)\theta_m}{v_m\sigma_m}\psi\right]^2\,d\xi, \\
                \mathbf{B}_\text{New}(U) &:= C \delta_S \int_\R a_\xi|(\phi,\psi,\vt)|^2\,d\xi + C \int_\R a_\xi|(\phi,\psi,\vt)|^3\,d\xi\\
                & \quad + C \int_\R a_\xi |(v^R - v_m, \theta^R - \theta_m)| |(\phi,\psi,\vt)|^2\,d\xi.
            \end{aligned}
        \end{equation*}
        To estimate $\bB_\text{New}(U)$, we use \eqref{def:a} to have
        \[
        \delta_S\int_\R a_\xi |(\phi,\psi,\vt)|^2\,d\xi \leq C\sqrt{\delta_S}\cG^S.
        \]
        Following the calculations in \cite[p.~42]{KVW-NSF}, we obtain
        \[
        \int_\R a_\xi  |(\phi,\psi,\vt)|^3\,d\xi \leq C\e_1(\bG_1 +\bG_2 + D_{u_1} +\cG^S).
        \]

        Applying the interpolation inequality and \eqref{eq:Ri_est}, we obtain
\begin{equation}\label{est:Bnint}
    \begin{aligned}
        &\int_\R a_\xi |(v^R-v_m, \theta^R-\theta_m)||(\phi,\psi,\vt)|^2\,d\xi \le \frac{C}{\sqrt{\delta_S}} \int_\R |v^S_\xi| |(v^R-v_m, \theta^R-\theta_m)||(\phi,\psi,\vt)|^2\,d\xi \\
        &\quad \le \frac{C}{\sqrt{\delta_S}} \|R_2\|_{L^2} \|(\phi,\psi,\vt)\|_{L^4}^2  \le \frac{C}{\sqrt{\delta_S}} \|R_2\|_{L^2} \|(\phi,\psi,\vt)\|_{L^2}^{3/2} \|(\phi,\psi,\vt)_\xi\|_{L^2}^{1/2} \\
        &\quad \le \frac{C}{\sqrt{\delta_S}} \e_1^{3/2} \|R_2\|_{L^2} \|(\phi,\psi,\vt)_\xi\|_{L^2}^{1/2} \le C\e_1^6 \|(\phi,\psi,\vt)_\xi\|_{L^2}^2 + \frac{C}{\delta_S^{2/3}} \|R_2\|_{L^2}^{4/3} \\
        &\quad \le C\e_1^6 \|(\phi,\psi,\vt)_\xi\|_{L^2}^2 + C\left( \delta_R\delta_S e^{-C\delta_S t} + \delta_S\delta_R (1+\e_R^2 t^2)^{-l/4} \right)^{4/3}.
    \end{aligned}
\end{equation}

Thus, we have 
\begin{equation}\label{est:B_New}
    \begin{aligned}
        \bB_{New}(U) &\leq C\e_1(\bG_1 +\bG_2 + D_{u_1} )+C(\sqrt{\ds}+ \e_1)\cG^S + C\e_1^6 \|(\phi,\psi,\vt)_\xi\|_{L^2}^2  \\
        &\quad + C\delta_S^{4/3}\left[ \delta_R^{4/3} e^{-C\delta_S t} + \frac{\delta_R^{4/3}}{(1+\e_R^2 t^2)^{l/3}} \right].
    \end{aligned}
\end{equation}
$\bullet$ \textbf{Estimate of $\big(-\frac{\delta_S}{2M}|\sX(t)|^2\big)$}: Recall that $\bY_1$ is defined by 
\[
\bY_1(U) := \int_\R a u^S_\xi \psi \,d\xi + \int_\R a \frac{v^S_\xi\tp}{\tv}\phi \,d\xi + \int_\R a \frac{R}{\gamma-1}\frac{\th_\xi^S}{\tth}\vt\,d\xi =: \bY_{1,1} + \bY_{1,2} + \bY_{1,3}.
\]
Using \eqref{est:ratio}$_1$, $|a-1|\leq C\sqrt{\delta_S}$, and $|\sigma - \sigma_m| \leq C\delta_S$, we have
\begin{equation}\label{eq:y_1_est}
    \left|\bY_{1,1} + \sigma_m\delta_S\int^1_0\omega dy\right| \leq C\delta_S^{3/2}\int^1_0|\omega|\,dy.
\end{equation}

Also, since 
\begin{equation*}
    \begin{aligned}
        \bY_{1,2} &= \int_\R a\frac{v^S_\xi\tp}{\tv}\phi\,d\xi = -\int_\R a\frac{v^S_\xi\tp}{\tv\sigma_m}\psi\,d\xi + \int_\R a\frac{v^S_\xi\tp}{\tv}\left[\phi +\frac{\psi}{\sigma_m}\right]\,d\xi,
    \end{aligned}
\end{equation*}

by using 
\[
|\tp-p_m| \leq C(|\tv-v_m|+|\tth-\theta_m|) \leq C(|(v^R-v_m,\theta^R-\theta_m)| + \delta_S),
\]
we have
\begin{equation}\label{eq:y_2_est}
    \begin{aligned}
        \left|\bY_{1,2} + \frac{p_m\delta_S}{v_m\sigma_m}\int^1_0\omega \,dy\right| &\leq C\sqrt{\delta_S}\int_\R a_\xi \left|\phi + \frac{\psi}{\sigma_m}\right|\,d\xi + C\delta_S^{3/2}\int^1_0 |\omega|\,dy\\
        &\quad + C\int_\R|v^S_\xi||(v^R-v_m,\theta^R-\theta_m)||\psi|\,d\xi.
    \end{aligned}
\end{equation}

Similarly, using \eqref{est:ratio}$_2$, we obtain 
\begin{equation}\label{eq:y_3_est}
    \begin{aligned}
        \left| \bY_{1,3} + \frac{(\gamma-1)p_m\delta_S}{v_m\sigma_m} \int_0^1 \omega\,dy \right| & \le C\delta_S^{3/2} \int_0^1 |\omega|\,dy + C \int_\R |\theta^S_\xi| |\theta^R - \theta_m| |\psi|\,d\xi \\
        &\quad + C\sqrt{\delta_S} \int_\R a_\xi \left|\vt - \frac{(\gamma-1)\theta_m}{v_m\sigma_m}\psi \right|\,d\xi.
    \end{aligned}
\end{equation}

Using \eqref{eq:Ri_est}, we have
\begin{equation}\label{eq:y}
    \begin{aligned}
        &\int_\R |(v^S_\xi,\th^S_\xi)| |(v^R-v_m, \theta^R-\theta_m)| |\psi|\,d\xi\le C\|R_2\|_{L^2} \|\psi\|_{L^2} \le C\e_1 \delta_S^{3/2} \left( \delta_R e^{-C\delta_S t} + \frac{\delta_R}{(1+\e_R^2 t^2)^{l/4}} \right).
    \end{aligned}
\end{equation}

Therefore, using \eqref{eq:sX}, \eqref{eq:y_1_est}, \eqref{eq:y_2_est}, \eqref{eq:y_3_est}, \eqref{eq:y}, and the identity $\sigma_m=\sqrt{\frac{\gamma p_m}{v_m}}$, we have
\begin{align*}
    &\begin{aligned}
        \left|\sX(t)-2\sigma_mM\int^1_0\omega \,dy\right| &\leq C\sqrt{\delta_S}\int^1_0|\omega|\,dy + \frac{C}{\sqrt{\delta_S}}\int_\R a_\xi\left(\left|\phi+\frac{\psi}{\sigma_m}\right| +\left|\vt-\frac{(\gamma-1)\theta_m}{v_m\sigma_m}\psi\right|\right)d\xi \\
        &\quad + C\e_1\sqrt{\delta_S}\left(\delta_R e^{-C\delta_St} + \frac{\delta_R}{(1+\e_R^2t^2)^{l/4}}\right)
    \end{aligned}\\
    &\begin{aligned}
        &\quad \leq C\sqrt{\delta_S}\int_0^1|\omega|\,dy + \frac{1}{\sqrt{\delta_S}}\sqrt{\int_\R a_\x\,d\x}\sqrt{\bG_1 + \bG_2}+ C\e_1\sqrt{\delta_S}\left(\delta_R e^{-C\delta_St} + \frac{\delta_R}{(1+\e_R^2t^2)^{l/4}}\right),
    \end{aligned}
\end{align*}

Using the inequality $-b^2 \leq (a-b)^2 - \frac{a^2}{2}$ for all $a,b \geq 0$, and using $\int_\R a_\x\,d\x \leq C\sqrt{\delta_S}$, we obtain
\begin{equation}\label{est:sX}
    \begin{aligned}
        -\frac{\delta_S}{2M}|\sX(t)|^2 &\leq -(\sigma_m)^2M\delta_S\left(\int^1_0\omega\, dy\right)^2 + C\delta_S^2\int^1_0|\omega|^2 \,dy + C\sqrt{\delta_S}(\bG_1+\bG_2)\\
        & \quad + C\e_1^2\delta_S^2\left(\delta_R^2 e^{-C\delta_St} + \frac{\delta_R^2}{(1+\e_R^2t^2)^{l/2}}\right).
    \end{aligned}
\end{equation}
$\bullet$ \textbf{Estimate of $\big(\widetilde{\bB}_1(U)\big)$}: For the leading-order bad term $\widetilde{\mathbf{B}}_1(U)$, we use the same argument in \cite[(4.57)]{KVW-NSF} to have 
\begin{equation}\label{est:tB_1}
    \widetilde{\bB}_1(U) \le \alpha_m \left( 1 + \sqrt{\delta_S} + \delta_S^{1/4} \right) \delta_S \int_0^1 \omega^2 \,dy + C\delta_S^{1/4}(\bG_1 + \bG_2),
\end{equation}
where the coefficient $\alpha_m$ is defined by
\begin{equation}\label{def:alm}
    \alpha_m = \frac{\gamma(\gamma+1)p_m}{2 v_m^2 \sigma_m}.
\end{equation}
$\bullet$ \textbf{Estimate of $\big(\bD(U)\big)$}: Recall from \eqref{def:dis_terms} that
\[
\bD(U) = D_{u_1} + D_{\theta_1}  = \int_\R a \frac{\mu}{v} |\psi_\xi|^2 \,d\xi + \frac{2}{3}\int_\R a \frac{\kappa}{v\theta} |\vt_\xi|^2 \,d\xi.
\]
To derive the lower bound for $D_{u_1}$, we utilize the property $a \ge 1$ to get
\begin{equation*}
    D_{u_1} \ge \mu \int_\R \left( \frac{1}{v^S} + \left( \frac{1}{v} - \frac{1}{\tv} \right) \right) |\psi_\xi|^2 \,d\xi + \mu \int_\R \left( \frac{1}{\tv} - \frac{1}{v^S} \right) |\psi_\xi|^2 \,d\xi.
\end{equation*}
Using the fact that $v^R - v_m \le 0$, we observe that
\begin{equation*}
    \frac{1}{\tv} - \frac{1}{v^S} = \frac{v^S - \tv}{\tv v^S} = -\frac{v^R - v_m}{\tv v^S} \ge 0.
\end{equation*}
Combining this with the a priori assumption $\|v-\tv\|_{L^\infty} \le C\e_1$, we deduce 
\begin{equation} \label{est:Du1}
    D_{u_1} \ge (1 - C\e_1) \int_0^1 |\partial_y \omega|^2 \left( \frac{\mu}{v^S} \frac{dy}{d\xi} \right) dy.
\end{equation}
Similarly, $D_{\theta_1}$ is bounded from below by
\begin{equation*}
    D_{\theta_1} \ge \frac{2}{3}\kappa \int_\R \left( \frac{1}{v^S\theta^S} + \left( \frac{1}{v\theta} - \frac{1}{\tv\tth} \right) \right) |\vt_\xi|^2 \,d\xi + \frac{2}{3}\kappa \int_\R \left( \frac{1}{\tv\tth} - \frac{1}{v^S\theta^S} \right) |\vt_\xi|^2 \,d\xi.
\end{equation*}
To control the difference in the denominators, we expand it algebraically:
\begin{equation*}
    \begin{aligned}
        \frac{1}{\tv\tth} - \frac{1}{v^S\theta^S} 
        &= \frac{v^S\theta^S - (v^S + v^R - v_m)(\theta^S + \theta^R - \theta_m)}{\tv\tth v^S\theta^S} \\
        &= -\frac{(v^R\theta^R - v_m\theta_m) + (v^S-v_m)(\theta^R-\theta_m) + (\theta^S-\theta_m)(v^R-v_m)}{\tv\tth v^S\theta^S}.
    \end{aligned}
\end{equation*}

By the definition of the 1-rarefaction curve and \eqref{def:sp_ent}, $\theta^R (v^R)^{\gamma-1} = \theta_m (v_m)^{\gamma-1}$, and thus we can express $v^R\theta^R = C(v^R)^{2-\gamma}$. For $1 < \gamma \le 2$, this function is monotonically increasing. 
Since $v^R \le v_m$, it guarantees that $v^R\theta^R - v_m\theta_m \le 0$. Consequently, we obtain
\begin{equation*}
    \frac{1}{\tv\tth} - \frac{1}{v^S\theta^S} \ge -C\delta_S.
\end{equation*}
Using $\|(\phi,\vt)\|_{L^\infty} \le C\e_1$, we arrive at 
\begin{equation} \label{est:Dth1}
    D_{\theta_1} \ge (1 - C(\delta_S + \e_1)) \int_0^1 |\vt_y|^2 \frac{2\kappa}{3\mu \theta_m} \left( \frac{\mu}{v^S} \frac{dy}{d\xi} \right) dy.
\end{equation}

To estimate the Jacobian $\frac{dy}{d\xi}$ appearing in \eqref{est:Du1} and \eqref{est:Dth1}, we use \eqref{est:Jac} and \eqref{def:alm} to obtain
\begin{equation}\label{eq:Jac}
    \left| \frac{1}{y(1-y)} \frac{\mu}{v^S} \frac{dy}{d\xi} - \delta_S \alpha_m \frac{\mu R \gamma}{\mu R \gamma + \kappa(\gamma-1)^2} \right| \le C\delta_S^2.
\end{equation}

By combining \eqref{est:Du1}, \eqref{est:Dth1}, and \eqref{eq:Jac}, we have
\begin{equation*}
    \begin{aligned}
        \bD = D_{u_1} + D_{\theta_1} &\ge \alpha_m \frac{\mu R\gamma}{\mu R\gamma + \kappa(\gamma-1)^2} (1 - C(\delta_S + \e_1)) \delta_S \\
        &\quad \times \left( \int_0^1 y(1-y)|\partial_y \omega|^2 \,dy + \frac{2\kappa}{3\mu\theta_m}\int_0^1 y(1-y)|\vt_y|^2 \,dy \right).
    \end{aligned}
\end{equation*}
Now, we apply the Poincar\'e-type inequality in \cite[Lemma 2.9]{KV21}:
\[
\int_0^1 \left|f - \int_0^1 f\,dy\right|^2 \,dy \leq \frac{1}{2}\int_0^1 y(1-y)|f'|^2 \,dy
\] 
for any $f: [0,1]\rightarrow \R$ satisfying $\int^1_0 y(1-y)|f'|^2\,dy < \infty$, as follows. Denoting the average of $\omega$ with respect to $y$ by $\bar{\omega} := \int_0^1 \omega\,dy$, we obtain
\begin{equation} \label{est:D_1}
    \begin{aligned}
        \bD &\ge 2\alpha_m \frac{\mu R\gamma}{\mu R\gamma + \kappa(\gamma-1)^2} (1 - C(\delta_S + \e_1)) \delta_S \\
        &\quad \times \left[ \int_0^1 \omega^2 \,dy - \bar{\omega}^2 + \frac{2\kappa}{3\mu\theta_m} \left( \int_0^1 \vt^2 \,dy - \left(\int_0^1 \vt \,dy\right)^2 \right) \right].
    \end{aligned}
\end{equation}

From the inequality $(a+b)^2 \geq (1-\delta_S^{1/4})a^2 + (1-\delta_S^{-1/4})b^2$ and Young's inequality, we get
\begin{align*}
    \begin{aligned}
        \int_0^1 \vt^2 \,dy &= \int_0^1 \left| \vt - \frac{(\gamma-1)\theta_m}{v_m\sigma_m}\omega + \frac{(\gamma-1)\theta_m}{v_m\sigma_m}\omega \right|^2 dy \\
        &\ge \left(\frac{(\gamma-1)\theta_m}{v_m\sigma_m}\right)^2 (1-\delta_S^{1/4})\int_0^1 \omega^2 \,dy - C\delta_S^{-1/4}\int_0^1 \left| \vt - \frac{(\gamma-1)\theta_m}{v_m\sigma_m}\omega \right|^2 dy, \\
    \left(\int_0^1 \vt \,dy\right)^2 &\le 2\left(\frac{(\gamma-1)\theta_m}{v_m\sigma_m}\right)^2 \bar{\omega}^2 + 2\int_0^1 \left| \vt - \frac{(\gamma-1)\theta_m}{v_m\sigma_m}\omega \right|^2 dy.
    \end{aligned}
\end{align*}

Using $\sigma_m = \frac{\sqrt{\gamma R\theta_m}}{v_m}$, we finally have
\begin{equation}\label{est:D_2}
    \begin{aligned}
        \bD &\ge 2\alpha_m \left( 1 - C(\delta_S^{1/4} + \e_1) \right) \frac{\mu R\gamma + \frac{2}{3}\kappa(\gamma-1)^2}{\mu R\gamma + \kappa(\gamma-1)^2} \delta_S \int_0^1 \omega^2 \,dy \\
        &\quad - 2\alpha_m \delta_S \frac{\mu R\gamma}{\mu R\gamma + \kappa(\gamma-1)^2} \left[ 1 + \frac{4\kappa(\gamma-1)^2}{3\mu R\gamma} \right] \bar{\omega}^2 - C\delta_S^{1/4}\bG_2.
    \end{aligned}
\end{equation}
$\bullet$ \textbf{Conclusion}: Combining the estimates \eqref{est:B_2G}, \eqref{est:B_New}, \eqref{est:sX}, \eqref{est:tB_1}, \eqref{est:D_2} and applying the smallness of $\delta_S$ and $\e_1$ yields the following inequality:
\begin{equation*}
    \begin{aligned}
        & -\frac{\delta_S}{2M}|\sX(t)|^2 + \widetilde{\bB}_1 + \bB_2 - \bG  - \frac{3}{4}\bD \\
        &\quad\le -\frac{1}{2}(\bG_1 + \bG_2) + C(\sqrt{\delta_S} + \e_1)\cG^S + C\e_1^6 \|(\phi,\psi,\vt)_\xi\|_{L^2}^2 + C\delta_S^{4/3} \left( \delta_R^{4/3} e^{-C\delta_S t} + \frac{\delta_R^{4/3}}{(1+\e_R^2 t^2)^{l/3}} \right) \\
        &\qquad - \alpha_m\left[ \frac{3}{2}(1-C(\delta_S^{1/4} + \e_1)) \frac{\mu R\gamma + \frac{2}{3}\kappa(\gamma-1)^2}{\mu R\gamma + \kappa(\gamma-1)^2} - 1 \right] \delta_S \int_0^1 \omega^2 \,dy \\
        &\qquad + \left[ \frac{3}{2}\alpha_m \frac{\mu R\gamma}{\mu R\gamma + \kappa(\gamma-1)^2} \left( 1 + \frac{4\kappa(\gamma-1)^2}{3\mu R\gamma} \right) - (\sigma_m)^2 M \right] \delta_S \bar{\omega}^2.
    \end{aligned}
\end{equation*}

Choosing the $O(1)$-constant $M$ as in \eqref{def:M}, namely,
\begin{equation*}
    M := \frac{2\alpha_m}{(\sigma_m)^2} \frac{\mu R\gamma}{\mu R\gamma + \kappa(\gamma-1)^2} \left( 1 + \frac{4\kappa(\gamma-1)^2}{3\mu R\gamma} \right),
\end{equation*}
we then obtain
\begin{equation}\label{est:lead}
    \begin{aligned}
        & -\frac{\delta_S}{2M}|\sX(t)|^2 + \widetilde{\bB}_1 + \bB_2 - \bG  - \frac{3}{4}\bD \\
        &\quad \le -\frac{1}{2}(\bG_1 + \bG_2) + C(\sqrt{\delta_S} + \e_1)\cG^S + C\e_1^6 \|(\phi,\psi,\vt)_\xi\|_{L^2}^2 \\
        &\qquad + C\delta_S^{4/3} \left( \delta_R^{4/3} e^{-C\delta_S t} + \frac{\delta_R^{4/3}}{(1+\e_R^2 t^2)^{l/3}} \right) - \frac{\mu R\gamma}{4(\mu R\gamma + \kappa(\gamma-1)^2)}\alpha_m \delta_S \int_0^1 \omega^2 \,dy.
    \end{aligned}
\end{equation}

As in \cite{KVW-NSF}, by using the relation
\[
\delta_S\int^1_0 \omega^2\,dy = \int_\R |v^S_\xi|\psi^2\,d\xi
\]
and applying Young's inequality, 
we deduce
\begin{equation*}
    \begin{aligned}
        & -\frac{\delta_S}{2M}|\sX(t)|^2 + \widetilde{\bB}_1 + \bB_2 - \bG - \frac{3}{4}\bD \\
        &\quad \le -C_S\int_\R|v^S_\xi||(\phi,\psi,\vt)|^2\,d\xi + C\e_1^6 \|(\phi,\psi,\vt)_\xi\|_{L^2}^2 + C\delta_S^{4/3} \left( \delta_R^{4/3} e^{-C\delta_S t} + \frac{\delta_R^{4/3}}{(1+\e_R^2 t^2)^{l/3}} \right),
    \end{aligned}
\end{equation*}
for some constant $C_S>0$.
\end{proof}

\subsection{Estimates for the remaining terms}

In this section, we will estimate the remaining terms of the right hand side of the inequality \eqref{eq:l2_2}. \\
$\bullet$ \textbf{Estimates of $\big(\bY_i(U),i=2,3,4\big)$}: Using the same argument as in \cite[(4.65)]{KVW-NSF}, we have
\begin{equation*}
    \frac{C}{\delta_S}|\bY_2|^2 \le C\e_1\cG^S.
\end{equation*}
    
Also, we have
\begin{equation*}
    \begin{aligned}
        \frac{C}{\delta_S}|\bY_3|^2 &\le \frac{C\tau^2}{\delta_S^2}\left(\int_\R |v^S_\xi|Q^2\,d\xi\right)^2 + \frac{C\tau^2}{\delta_S}\left(\int_\R|q^S_\xi|Q\,d\xi\right)^2 \\
        &\le \frac{C\tau^2}{\delta_S^2}\|v^S_\xi\|_{L^1}\|Q\|_{L^\infty}^2\|v^S_\xi\|_{L^\infty}\bQ +\frac{C\tau^2}{\delta_S}\|q^S_\xi\|_{L^2}^2\|Q\|_{L^2}^2 \le C\tau\e_1^2\delta_S\bQ + C\tau\delta_S^2\bQ.
    \end{aligned}
\end{equation*}

Finally, we obtain
\begin{equation*}
    \begin{aligned}
        \frac{C}{\delta_S}|\bY_4|^2 &\le \frac{C\tau^2}{\delta_S}\big(\|q^S_\xi\|_{L^2}^2 \|\vt_\xi\|_{L^2}^2 + \|a_\xi\|_{L^\infty}^2 \|Q\|_{L^2}^2 \|\vt_\xi\|_{L^2}^2 + \|\theta^S_\xi\|_{L^2}^2 \|Q_\xi\|_{L^2}^2 \big) \\
        &\le C\tau^2\delta_S^2 D_{\theta_1} + C\tau\delta_S^2 \e_1^2 D_{\theta_1} + C\tau^2\delta_S^2 D_{q_1}.
    \end{aligned}
\end{equation*}

Thus, by combining all these estimates, we have
\begin{equation}\label{est:Y}
        \frac{C}{\delta_S}\sum^{4}_{i=2}|\bY_i|^2 \le C(\e_1 + \delta_S)(\cG^S + \bQ + D_{\theta_1} + D_{q_1}).
    \end{equation}
$\bullet$ \textbf{Estimates of $\big(\bB_i(U),i=3,4,5,6,7\big)$}: First, we decompose $\bB_3$ as 
\[
\begin{aligned}
    \bB_3&:= \int_\R a\left[\mu\psi\left(\frac{u_\xi}{v}-\frac{\tu_\xi}{\tv}\right)\right]_\xi\,d\xi + \int_\R a\frac{\vt^2}{\theta\tth}\tq_\xi\,d\xi\\
        &+ \int_\R a\left[-\mu\tu_\xi\psi_\xi\left(\frac{1}{v}-\frac{1}{\tv}\right) + \mu\frac{\vt}{\theta}\left(\frac{u_\xi^2}{v}-\frac{\tu_\xi^2}{\tv}\right) -\mu \frac{\tu^2_\xi}{\tv}\frac{\vt^2}{\theta\tth}\right]d\xi =: \bB_{31} + \bB_{32} + \bB_{33}. 
\end{aligned}
\]

Then, by using integration by parts and Young's inequality, we have
\begin{equation*}
    \begin{aligned}
        |\bB_{31}| &= \left|\int_\R a_\xi\mu \psi \left(\frac{u_\xi}{v} - \frac{\tu_\xi}{\tv}\right)\,d\xi \right| = \left|\int_\R a_\xi\mu \psi \left[\frac{1}{v}\psi_\xi - \frac{\tu_\xi}{v\tv}\phi\right]\,d\xi \right|\le \frac{C}{\sqrt{\ds}}\int_\R|v^S_\xi||\psi|\left(|\psi_\xi| + |\tu_\xi||\phi|\right)\,d\xi \\
        &\le C\sqrt{\ds}(\cG^S + D_{u_1}) + C\sqrt{\ds}\left(\int_\R|v^S_\xi||\psi|^2\,d\xi + \int_\R|\tu_\xi|^2|\phi|^2\,d\xi\right) \\
        &\le C\sqrt{\ds}(\cG^S + D_{u_1} + \e_R\dr\cG^R).
    \end{aligned}
\end{equation*}

For $\bB_{32}$, using Lemma~\ref{thm:ex}, \eqref{def:qr}, and \eqref{eq:uvtr}, we have
\begin{equation}\label{est:qrxi}
    |q^S_\xi| \le C\delta_S|v^S_\xi|, \quad |q^R_\x| \leq C|(\th_{\x\x}^R,|\th_\x^R||v_\x^R|) \leq C|(v^R_{\xi\xi},|v^R_\x|^2)|.
\end{equation}
From the interpolation inequality, and Young's inequality, we have
\begin{equation*}
    \begin{aligned}
        \bB_{32} &\le C\int_\R |\tq_\x||\vt|^2\,d\x \leq  C\int_\R(\delta_S|v_\x^S| + |(v^R_{\xi\xi},|v^R_\x|^2)|)|\vt|^2\,d\xi \\
        &\le C\delta_S \cG^S + C\big(\|v^R_{\xi\xi}\|_{L^1} + \|v^R_\xi\|^2_{L^2} \big) \|\vt\|_{L^\infty}^2 \\
        &\le C\delta_S \cG^S + C\e_1 \big(\|v^R_{\xi\xi}\|_{L^1} + \|v^R_\xi\|_{L^2}^2 \big) \|\vt\|_{L^2}^{1/2} \|\vt_\xi\|_{L^2}^{1/2} \\
        &\le C\delta_S \cG^S + C\e_1 \left[D_{\theta_1} + \big(\|v^R_{\xi\xi}\|_{L^1} + \|v^R_\xi\|_{L^2}^2 \big)^\frac{4}{3}\|\vt\|_{L^2}^{2/3}\right] .
    \end{aligned}
\end{equation*}
Moreover, Lemma~\ref{lem:rar_prop} yields
\begin{equation*}
    \|v^R_{\xi\xi}\|_{L^1} + \|v^R_\xi\|_{L^2}^2 \le C\min\left\{ \delta_R^2\e_R, \frac{\delta_R + \delta_R^{1/l}}{(1+t)^{1-1/l}} \right\}.
\end{equation*}
Consequently,
\begin{equation*}
    \begin{aligned}
        \bB_{32} &\le C\delta_S \cG^S + C\e_1 D_{\theta_1} + C\e_1^{5/3} \min\left\{\delta_R^2\e_R, \frac{\delta_R + \delta_R^{1/l}}{(1+t)^{1-1/l}}\right\}^{4/3}.
    \end{aligned}
\end{equation*}
Using Young's inequality, we can get
\begin{equation*}
    \begin{aligned}
        |\bB_{33}| &\le \int_\R \left[|\tu_\xi||\psi_\xi||\phi| + |\vt|\left(|u_\xi^2 - \tu_\xi^2| + |\tu_\xi|^2|\phi|\right) + |\tu_\xi|^2|\vt|^2\right]\,d\xi \\
        &\le C\int_\R|\tu_\x||\psi_\xi||\phi|\,d\xi + C\int_\R |\vt||\psi_\xi|(|\psi_\xi|+|\tu_\xi|)\,d\xi + C\int_\R |\tu_\x|^2|\vt||(\phi,\vt)|\,d\xi \\
        &\le C\ds\cG^S + C\e_R^{1/2}\dr^{1/2}\cG^R + C\left(\ds + \e_R^{1/2}\dr^{1/2} + \e_1\right)D_{u_1}.
    \end{aligned}
\end{equation*}
Thus, we obtain 
\begin{equation}\label{est:B_3}
\begin{aligned}
    |\bB_3| &\leq C\sqrt{\delta_S}\cG^S + C(\e_R^{1/2}\delta_R)\cG^R +C\left(\ds^{1/2} + \e_R^{1/2}\dr^{1/2} + \e_1\right)D_{u_1} +C\e_1 D_{\theta_1} \\
    &\quad + C\e_1^{5/3} \min\left\{\delta_R^2\e_R, \frac{\delta_R + \delta_R^{1/l}}{(1+t)^{1-1/l}}\right\}^{4/3}.
\end{aligned}
\end{equation}

For $\bB_4$, we use Young's inequality and $\|\phi\|_{L^\infty}\leq C\e_1$ to have 
\[
\begin{aligned}
     \bB_4(U) &:= \frac{1}{3}\bigg[-\int_\R\frac{a}{\tth}Q\vt_\xi\left(\frac{\tv}{v}-1\right)\,d\xi - \int_\R\frac{a}{\tth}Q\tth_\xi\left(\frac{\tv}{v}-1\right)\,d\xi + \frac{\tau}{\kappa}\int_\R\frac{aQ^2}{2\tth}(\sigma\tv_\xi + \tu_\xi)\,d\xi \nonumber\\
        &\quad\qquad - \frac{\tau}{\kappa}\int_\R\frac{a}{\tth^2}\tv\frac{Q^2}{2}\frac{\gamma-1}{R}\bigg(\sigma\frac{R}{\gamma-1}\tth_\xi - \tp\tu_\xi-\tq_\xi +\mu \frac{\tu_\x^2}{\tv}\bigg)\,d\xi \bigg]\\
        &\leq C\int_\R |Q||\phi|(|\vt_\x| + |\tth_\x|)\,d\x + C\tau \int_\R |(\tv_\x,\tu_\x,|\tu_\x|^2,\tth_\x,\tq_\x)||Q|^2\,d\x\\
        &\leq C\e_1(\bQ + D_{\th_1}) + C(\delta_S + (\dr \e_R)^{1/2})(\cG^S + \cG^R) +C\tau \int_\R  |(\tv_\x,\tu_\x,|\tu_\x|^2,\tth_\x,\tq_\x)||Q|^2\,d\x.
\end{aligned}
\]
To estimate the last term, we use \eqref{est:qrxi}, Lemma~\ref{thm:ex}, and Lemma~\ref{lem:rar_prop} to obtain
\begin{equation}\label{est:tUxi}
|(\tv_\x,\tu_\x,|\tu_\x|^2,\tth_\x,\tq_\x)| \leq C|(\tv_\x,|\tv_\x|^2)| \leq C(\delta_S + (\delta_R \e_R)),
\end{equation}
It follows that
\[
C\tau \int_\R  |(\tv_\x,\tu_\x,|\tu_\x|^2,\tth_\x,\tq_\x)||Q|^2\,d\x \leq  C\tau (\delta_S + (\delta_R \e_R)) \bQ.
\]
Therefore, we have 
\begin{equation}\label{est:B_4}
|\bB_4| \leq C(\delta_S + (\dr \e_R)^{1/2})(\cG^S + \cG^R) + C(\e_1 + \tau (\delta_S + (\delta_R \e_R))) \bQ + C\e_1 D_{\th_1}.
\end{equation}
Next, we decompose $\bB_5$ as
\[
\bB_5 := \bB_{51} + \bB_{52},
\]
where 

\[
\begin{aligned}
    \bB_{51}&:=\frac{2}{3} \bigg[- \tau \int_\R \frac{a \theta_t}{\theta^2} \vt_\xi Q \,d\xi - \tau \int_\R \left(\frac{a}{\th}\right)_\x \vt_t Q \,d\xi\bigg] \\
    \bB_{52}&= \frac{2}{3}\bigg[\int_\R \frac{a \kappa}{\theta} \vt_\xi \tth_\xi \frac{\phi}{v \tv} \,d\xi + \tau \frac{\gamma - 1}{R} \int_\R \frac{a}{\theta} Q_\xi (p u_\xi - \tp \tu_\xi) \,d\xi + \tau \frac{\gamma - 1}{R} \int_\R \frac{a}{\theta} |Q_\xi|^2 \,d\xi\\
    & \qquad - \mu \tau \frac{\gamma - 1}{R} \int_\R \frac{a}{\theta} Q_\xi \left( \frac{u_\xi^2}{v} - \frac{\tu_\xi^2}{\tv} \right) \,d\xi\bigg].
\end{aligned}
\]
For $\bB_{51}$, we first have 
\[
|\bB_{51}| \leq C\tau \int_\R (|\th_t||\vt_\x||Q| + ( |a_\xi| + |\theta_\xi| )|\vt_t| |Q| )\,d\x.
\]
Using the equation $\eqref{eq:t_xi_sys}_3$ to replace the time derivative $\theta_t$, and using \eqref{est:tUxi}, we have
\begin{equation*}
    \begin{aligned}
        &\tau \int_\R |\theta_t||\vt_\xi||Q|\,d\xi \le C\tau \int_\R \big|(\theta_\xi,u_\xi,q_\xi,|u_\xi|^2)\big| |\vt_\xi| |Q| \,d\xi \\
        &\quad \le C\tau \int_\R \big(|(\tth_\x,\tu_\x,\tq_\x)| + |(\vt_\x,\psi_\x,Q_\x)| + (|\psi_\x|^2 + |\psi_\x||\tu_\x|)\big) |\vt_\xi| |Q| \,d\xi \\
        &\quad \le C\tau (\delta_S^2 + \e_R\delta_R)(D_{\theta_1}+\bQ) + C\tau\e_1(D_{\theta_1} + D_{u_1} + D_{q_1} + \bQ)\\
        &\quad \le C\tau (\e_1 + \delta_S^2 + \delta_R\e_R) \big(D_{\theta_1} + D_{u_1} + D_{q_1} + \mathbf{Q}\big).
    \end{aligned}
\end{equation*}
Similarly, using \eqref{eq:pertur_sys}$_3$, we have
\begin{equation*}
    \begin{aligned}
        &\tau \int_\R ( |a_\xi| + |\theta_\xi| )|\vt_t| |Q| \,d\xi \\
        &\le C\tau \int_\R (\delta_S + \delta_R\e_R + |\vt_\xi|) \left( |\vt_\xi| + |\sX(t)||\theta^S_\xi| + |p u_\xi - \tilde{p} \tu_\xi| + |Q_\xi| + \left|\frac{u_\xi^2}{v} - \frac{\tu_\xi^2}{\tv}\right| + |\cP_2| \right) |Q| \,d\xi \\
        &\le C\tau(\e_1 + \delta_S + \delta_R\e_R) \big( D_{\theta_1} + D_{u_1} + \ds\cG^S + (\e_R\dr)^{1/2}\cG^R+ D_{q_1} + \mathbf{Q} + \|\cP_2\|_{L^2}^2\big) + C\tau\delta_S^2 |\sX(t)|^2.
    \end{aligned}
\end{equation*}
Therefore, we have 
\[
|\bB_{51}| \le C\tau(\e_1 + \delta_S + \delta_R\e_R) \big( D_{\theta_1} + D_{u_1} + \ds\cG^S + (\e_R\dr)^{1/2}\cG^R+ D_{q_1} + \mathbf{Q} + \|\cP_2\|_{L^2}^2\big) + C\tau\delta_S^2 |\sX(t)|^2.
\]
For $\bB_{52}$, we use Young's inequality to have 
\[
\begin{aligned}
    |\bB_{52}| &\leq C\int_\R |\vt_\xi||\tth_\xi||\phi|\,d\xi + \tau \int_\R |Q_\x|(|\psi_\x| + |p-\tp||\tu_\x|)\,d\x + C\tau D_{q_1} \\
    &\quad + C\tau \int_\R |Q_\xi|\left(|u_\xi^2-\tu_\xi^2| + |\tu_\xi|^2|\phi|\right)\,d\xi \\
    &\le C\ds\cG^S + C\left(\e_R\dr\right)^{1/2}\cG^R+ \frac{1}{10}D_{u_1} + C(\tau + \tau^2)D_{q_1} \\
    &\quad + C\left(\ds + (\e_R\dr)^{1/2} + \e_1\right)(D_{\theta_1} + D_{q_1} + D_{u_1}) .
\end{aligned}
\]
Combining estimates for $\bB_{51}$ and $\bB_{52}$, we obtain 
\begin{equation}\label{est:B_5}
\begin{aligned}
  |\bB_5| &\leq \frac{1}{10}D_{u_1} + C(\tau + \tau^2)D_{q_1} + C\left(\ds + (\e_R\dr)^{1/2} + \e_1\right)(\cG^S + \cG^R + \bQ + D_{\theta_1} + D_{q_1} + D_{u_1})\\  
  &\quad +C\left(\ds + (\e_R\dr) + \e_1\right)\|\cP_2\|_{L^2}^2 + C\tau\delta_S^2 |\sX(t)|^2.
\end{aligned}
\end{equation}
Recall that $\bB_6(U)$ is defined by
\[
\begin{aligned}
    \bB_6(U) &:= \int_\R \frac{a_\xi}{\theta}\vt Q\,d\x -\int_\R a\frac{\theta_\xi\vt}{\theta^2}Q\,d\xi + \frac{1}{3}\int_\R a\left(\frac{1}{\th} - \frac{1}{\tth}\right)Q\vt_\xi\,d\x.
\end{aligned}
\]
Using the relation $a_\xi = \frac{v^S_\xi}{\sqrt{\delta_S}}$, $\|v^S_\x\|_{L^\infty} \leq C\delta_S^2$, and Young's inequality, we obtain
        \begin{equation*}
            \begin{aligned}
                \int_\R \frac{a_\xi}{\theta}\vt Q\,d\xi & \le \frac{C}{\sqrt{\delta_S}}\int_\R |v_\x^S||\vt Q|\,d\xi
                \leq C\sqrt{\delta_S} \int_\R (|v^S_\xi|\vt^2 + Q^2)\,d\xi \leq C\sqrt{\delta_S}(\cG^S + \bQ).
            \end{aligned}
        \end{equation*}
Next, by Young's inequality and $\|\vt\|_{L^\infty} \leq C\e_1$, we obtain
\[
\begin{aligned}
    &\left|-\int_\R a\frac{\theta_\xi\vt}{\theta^2}Q\,d\xi + \frac{1}{3}\int_\R a\left(\frac{1}{\th} - \frac{1}{\tth}\right)Q\vt_\xi\,d\x\right| \leq \int_\R |Q|\big(|\th_\x||\vt| + |\vt||\vt_\x|)\,d\x\\
    &\quad \leq \int_\R |Q|(|\tth_\xi||\vt|+|\vt_\x||\vt|)\,d\x \leq C(\delta_S + (\delta_R \e_R)^{1/2}+\e_1)(\cG^S + \cG^R +D_{\theta_1} + \bQ).
\end{aligned}
\]
Consequently,
\begin{equation}\label{est:B_6}
|\bB_6| \leq C(\delta_S^{1/2} + (\delta_R \e_R)^{1/2}+\e_1)(\cG^S + \cG^R +D_{\theta_1} + \bQ).
\end{equation}
For $\bB_7(U)$, we use \eqref{est:Bnint} to have 
\begin{equation}\label{est:B_7}
        \begin{aligned}
        &\bB_7(U) = C \int_\R a|(v^R-v_m,\th^R -\th_m)||v^S_\xi||(\phi,\vt)|^2\,d\xi + C(\delta_S+\e_1)\int_\R a(|u^R_\xi|+|v^S_\xi|)|(\phi,\vt)|^2\,d\xi \\
        &\quad \leq C\sqrt{\delta_S} \int_\R |a_\xi||(v^R-v_m,\th^R -\th_m)||(\phi,\vt)|^2\,d\xi + C(\delta_S + \e_1)(\cG^S + \cG^R)\\
        &\quad \le  C\sqrt{\delta_S}\e_1^6 \|(\phi,\vt)_\xi\|_{L^2}^2 + C\sqrt{\delta_S}\left( \delta_R\delta_S e^{-C\delta_S t} + \delta_S\delta_R (1+\e_R^2 t^2)^{-l/4} \right)^{4/3} + C(\delta_S + \e_1)(\cG^S + \cG^R).
        \end{aligned}
    \end{equation}
Thus, combining \eqref{est:B_3}, \eqref{est:B_4}, \eqref{est:B_5}, \eqref{est:B_6} and \eqref{est:B_7}, together with Lemma~\ref{lem:int_est}, yields 
\begin{equation}\label{est:B_345}
    \begin{aligned}
        \sum_{i=3}^{7}\bB_i &\le C\left(\e_1 + \sqrt{\delta_S} + (\delta_R\e_R)^{1/2}\right) \big( D_{u_1} + D_{q_1} + D_{\theta_1} + D_{v_1} + \cG^S + \cG^R + \mathbf{Q}\big)\\
        &\quad + C\tau\delta_S^2 |\sX(t)|^2 + C\e_1^{5/3} \min\left\{\delta_R^2\e_R, \frac{\delta_R + \delta_R^{1/l}}{(1+t)^{1-1/l}}\right\}^{4/3} + \frac{1}{10}D_{u_1} + C(\tau + \tau^2)D_{q_1} \\
        &\quad + C\sqrt{\delta_S}\left( \delta_R\delta_S e^{-C\delta_S t} + \delta_S\delta_R (1+\e_R^2 t^2)^{-l/4} \right)^{4/3} + C \min\left\{\delta_R^4\e_R^{3},\frac{\dr + \dr^{2/l}}{(1+t)^{2-2/l}}\right\}\\
        &\quad +C(\ds^2\dr^2\e_R + \dr^2\ds^3)e^{-C\ds t} + C(\ds^2\dr^2\e_R +\ds^{3}\dr^2)(1+\e_R^2t^2)^{-\frac{l}{2}}.
    \end{aligned}
\end{equation}
$\bullet$ \textbf{Estimate of $\bS(U)$}: To estimate $\bS$, we establish the following Lemma. 
\begin{lemma}\label{lem:S}
    Let $\bS(U)$ be defined by \eqref{def:S}.
    Under the assumptions of Proposition~\ref{prop:apri}, there exists a constant $C>0$ such that for all $t \in [0,T]$,
    \begin{equation*}
    \begin{aligned}
        \int_0^t \bS\,ds &\le C \e_1^{1/2}\int_0^t \left( D_{u_1} + D_{\theta_1} \right)\,ds + C\left(\sqrt{\tau}\e_1 + \ds^{1/4}\right)\int_0^t\bQ\,ds \\
    &\quad + C\ds^{1/4}\int_0^t\big( D_{\theta_1} + \tau D_{q_1}\big)\,ds 
    + C\e_1(\e_R^{1/2} + \ds^{1/2}) + C\e_1(\ds\e_R^{-1/2} + \ds^{3/2}\e_R^{-1}) \\
    &\quad + C(\ds^{3/4}\e_R + \ds^{7/4}) + C(\ds^{7/4} + \ds^{7/4}\e_R^{-1}) + C\e_1^{1/2}\e_R^{1/4} + C\ds^{-1/4}\e_R.
    \end{aligned}
\end{equation*}

    In particular, if we take $\e_R = \sqrt{\ds}$, we have
    \begin{equation*}
        \begin{aligned}
            \int_0^t \bS\,ds &\le C \e_1^{1/2}\int_0^t \left( D_{u_1} + D_{\theta_1} \right)\,ds + C\left(\sqrt{\tau}\e_1 + \ds^{1/4}\right)\int_0^t\bQ\,ds \\
            &\quad + C\ds^{1/4}\int_0^t\big( D_{\theta_1} + \tau D_{q_1}\big)\,ds 
            + C\ds^{1/8}.
        \end{aligned}
    \end{equation*}
\end{lemma}
\begin{proof}
We first decompose $\bS$ into three terms as follows:
\[
\bS \leq C\int_\R |\cP_1||\psi|\,d\x + C\int_\R |\cP_2|\big( |\vt| + \tau |Q|^2 + \tau |Q_\xi| \big) \,d\xi + C \int_\R |\cP_3| \big( |Q| + |\vt_\xi| \big) \,d\xi =: \bS_1 +\bS_2 + \bS_3.
\]
Using \eqref{def:p}, interpolation inequality and the a priori assumption, we have
\[
\begin{aligned}
    &\bS_1 \leq \int_\R \big( |\cP_1^R| + |\cP_1^I| \big) |\psi| \,d\xi \leq \|\cP_1^I\|_{L^2}\|\psi\|_{L^2}+\|\cP_1^R\|_{L^1}\|\psi\|_{L^\infty} \\
    &\quad \leq C\e_1\|\cP_1^I\|_{L^2} + \|\cP_1^R\|_{L^1}\|\psi\|_{L^2}^{1/2}\|\psi_\x\|_{L^2}^{1/2} \leq C\e_1\|\cP_1^I\|_{L^2} + C\e_1^{1/2}\|\cP_1^R\|_{L^1}^{4/3} + C\e_1^{1/2}D_{u_1}.
\end{aligned}
\]
For $\bS_2$, we use the interpolation inequality and the a priori assumption to have 
\[
\begin{aligned}
   &\int_\R |\cP_2^I|\big( |\vt| + \tau |Q|^2 + \tau |Q_\xi| \big)\,d\x \leq \big(\|\vt\|_{L^2} + \|\sqrt{\tau}Q\|_{L^4}^2 + \tau \|Q_\x\|_{L^2}\big)\|\cP_2^I\|_{L^2}\\
    &\quad \leq C\big(\e_1 +C\|\sqrt{\tau}Q\|_{L^2}^{3/2}\|\sqrt{\tau}Q_\xi\|_{L^2}^{1/2} + \sqrt{\tau}\|\sqrt{\tau}Q_\xi\|_{L^2} \big) \|\cP_2^I\|_{L^2} \leq C(\e_1 + \e_1^2 + \sqrt{\tau}\e_1)\|\cP_2^I\|_{L^2}.
\end{aligned}
\]
From the interpolation inequality and Young's inequality, we obtain
\[
\begin{aligned}
    &\int_\R |\cP_2^R|\big( |\vt| + \tau |Q|^2 + \tau |Q_\xi| \big)\,d\x \leq \|\cP_2^R\|_{L^1}\|\vt\|_{L^\infty} +\|\sqrt{\tau}Q\|_{L^4}^2\|\cP_2^R\|_{L^2} + \tau \|Q_\x\|_{L^2}\|\cP_2^R\|_{L^2}\\
    &\quad \leq C\|\cP_2^R\|_{L^1}\|\vt\|_{L^2}^{1/2}\|\vt_\xi\|_{L^2}^{1/2} + C\tau\|Q\|_{L^2}\|Q\|_{L^\infty}\|\cP^R_2\|_{L^2} +C\tau\|Q_\xi\|_{L^2} \|\cP_2^R\|_{L^2}\\
    &\quad \leq C\e_1^{1/2}\big(\|\cP_2^R\|_{L^1}^{4/3} + D_{\th_1}\big) + C\sqrt{\tau}\e_1(\|Q\|_{L^2}^2 + \|\cP_2^R\|_{L^2}^2 ) +C\tau\big(\ds^{1/4}D_{q_1} + \ds^{-1/4}\|\cP_2^R\|_{L^2}^2 \big).
\end{aligned}
\]
For the last inequality, we used the fact that 
\[
\sqrt{\tau}\|Q\|_{L^\infty} \leq C\e_1.
\]
For $\bS_3$, we use Young's inequality to have
\[
\bS_3 \leq C\delta_S^{-1/4}\big(\|\cP_3^I\|_{L^2}^2 +\|\cP_3^R\|_{L^2}^2 \big) + C\delta_S^{1/4}\big(\bQ + D_{\th_1}\big).
\]
Combining all these estimates, we obtain
\[
\begin{aligned}
    \bS &\le C \e_1\| (\cP_1^I, \cP_2^I) \|_{L^2} + C \e_1^{1/2}\left(\| (\cP_1^R, \cP_2^R) \|_{L^1}^{4/3} + D_{u_1} + D_{\theta_1} \right) + C\sqrt{\tau}\e_1\bQ \\
        &\quad + C \ds^{-1/4}\left(\| \cP_3^I \|_{L^2}^2 +  \| (\cP_2^R, \cP_3^R) \|_{L^2}^2\right) + C\ds^{1/4}\big( \bQ + D_{\theta_1} + \tau D_{q_1}\big).
\end{aligned}
\]
Finally, using the decay estimates in Lemma~\ref{lem:int_est}, we obtain the following bound for $\bS$:
\begin{equation}\label{est:S}
    \begin{aligned}
        \bS
        &\le C \e_1^{1/2}\left( D_{u_1} + D_{\theta_1} \right) + C\left(\sqrt{\tau}\e_1 + \ds^{1/4}\right)\bQ + C\ds^{1/4}\big( D_{\theta_1} + \tau D_{q_1}\big) \\
        &\quad + C\e_1(\ds\dr\e_R^{1/2} + \dr\ds^{3/2})e^{-C\ds t} + C\e_1(\ds\dr\e_R^{1/2} +\ds^{3/2}\dr)(1+\e_R^2t^2)^{-\frac{l}{4}} \\
        &\quad + C(\ds^{7/4}\dr^2\e_R + \dr^2\ds^{11/4})e^{-C\ds t} + C(\ds^{7/4}\dr^2\e_R +\ds^{11/4}\dr^2)(1+\e_R^2t^2)^{-\frac{l}{2}} \\
        &\quad + C\e_1^{1/2}\min\left\{ \delta_R^2\e_R, \frac{\delta_R + \delta_R^{1/l}}{(1+t)^{1-1/l}} \right\}^{4/3} + C \ds^{-1/4} \min\left\{\delta_R^4\e_R^{3},\frac{\dr + \dr^{2/l}}{(1+t)^{2-2/l}}\right\} .
    \end{aligned}
\end{equation}

As a consequence, integrating \eqref{est:S} over $[0,t]$ for any $0\le t \le T$ yields the desired estimate.
\end{proof}

$\bullet$ \textbf{Conclusion}: Since $\e_1, \e_R, \delta_S$ are assumed to be sufficiently small, we can combine \eqref{eq:l2_2}, Lemma \ref{lem:leading}, and the estimates \eqref{est:Y}, \eqref{est:B_345}, and Lemma~\ref{lem:int_est} to obtain
\begin{equation*}
    \begin{aligned}
        &\frac{d}{dt}\bigg[\int_\R a\tth\eta(U|\tU)\,d\xi + \frac{1}{3}\frac{\tau}{\kappa}\int_\R a\frac{\tv}{2\tth}Q^2\,d\xi + \frac{2}{3}\tau\int_\R\frac{a}{\theta}\vt_\xi Q\,d\xi \bigg] \\
        &\le -\frac{\delta_S}{8M}|\sX(t)|^2 - C(\cG^S + \cG^R ) -\frac{1}{2}\bQ - \frac{1}{8}\bD + \bS \\
        &\quad + C\left(\e_1^{1/2} + \ds^{1/2} + (\delta_R\e_R)^{1/2}\right) \big( D_{q_1} + D_{v_1} \big) + C(\tau + \tau^2) D_{q_1} \\
        &\quad + C\delta_S^{4/3}\delta_R^{4/3}\left(e^{-C\delta_St} + \frac{1}{(1+\e_R^2t^2)^{l/3}}\right) + C\e_1^{5/3}\min\left\{ \delta_R^2\e_R, \frac{\delta_R + \delta_R^{1/l}}{(1+t)^{1-1/l}} \right\}^{4/3} \\
        &\quad + C \min\left\{\delta_R^4\e_R^{3},\frac{\dr + \dr^{2/l}}{(1+t)^{2-2/l}}\right\} +C(\ds^2\dr^2\e_R + \dr^2\ds^3)e^{-C\ds t} + C(\ds^2\dr^2\e_R +\ds^{3}\dr^2)(1+\e_R^2t^2)^{-\frac{l}{2}}.
    \end{aligned}
\end{equation*}

Integrating the above inequality on $[0,t]$ for any $0\leq t \leq T$, using Young's inequality:
\[
\frac{2}{3}\tau \int_\R \frac{a}{\theta}\vt_\x Q \,d\x \geq - \frac{1}{12}\frac{\tau}{\kappa}\int_\R\frac{a\tv}{2\tth}Q^2 - C\tau\int_\R |\vt_\x|^2,
\]
for some $C>0$, and using Lemma~\ref{lem:S}, we obtain the desired estimates in Lemma~\ref{lem:L2}. Here, we choose $\e_R = \sqrt{\ds}$ and $l \ge 14$, and use
\[
\int_\R a\tth\eta(U|\tU)\,d\xi \sim \| (\phi,\psi,\vt) \|_{L^2}^2.
\]

\section{$H^1$ energy estimates}\label{sec:h1}
\setcounter{equation}{0}
In this section, we establish the following $H^1$-estimates for the perturbation $(\phi,\psi,\vt,Q)$.
\begin{lemma}\label{lem:mainH1}
 Under the hypotheses of Proposition~\ref{prop:apri}, there exists a positive constant $C_3$ such that the following estimates hold for all $t\in[0,T]$
\begin{equation*}
    \begin{aligned}
    &\| (\phi, \psi, \vt, \sqrt{\tau}Q)(t,\cdot)\|_{L^2}^2 + \|(\phi, \psi, \vt, \sqrt{\tau}Q)_\x(t,\cdot)\|_{L^2}^2 \\
    & + \ds\int_0^t|\sX(s)|^2\,ds + \int_0^t\left(\cG^R + \cG^S + \bQ \right)\,ds + \int_0^t \big(D_{v_1} + D_{u_1} + D_{\theta_1}  +D_{q_1} + D_{u_2}\big) \,ds \\
    &\quad \leq C_3 \big(\| (\phi_0, \psi_0, \vt_0, \sqrt{\tau}Q_0)\|_{L^2}^2 +\|(\phi_0, \psi_0, \vt_0, \sqrt{\tau}Q_0)_\x\|_{L^2}^2\big) + C_3\delta_0^{1/8},
    \end{aligned}
\end{equation*}
where the dissipation terms $D_{f_i}$ are defined in \eqref{def:dis_terms} and the terms $\bQ$, $\cG^S$, $\cG^R$ are defined in \eqref{def:bQ} and \eqref{def:G^sr}, respectively.
    \end{lemma}
Before establishing $H^1$ energy estimates, we need the following lemma.
\begin{lemma}\label{lem:cP_i}
    Fix $\e_R = \sqrt{\ds}$.
    For $\cP_i$ defined in \eqref{def:p}, there exists a positive constant $C$ such that the following estimate holds: 
    \begin{equation*}
        \begin{aligned}
            \int_0^t \big(\|(\cP_1)_\xi\|_{L^2}^2 + \|(\cP_2)_{\xi}\|_{H^1}^2+ \|(\cP_3)_{\xi}\|_{H^1}^2 \big)\,ds &\le C\delta_S. 
        \end{aligned}
    \end{equation*}
\end{lemma}
The proof, which follows by direct calculation, is deferred to Appendix~\ref{app:Pi}.

\subsection{First order energy estimates}

Before proving Lemma~\ref{lem:mainH1}, note that 
        \begin{equation*}
            \begin{aligned}
                (pu_\xi - \tp\tu_\xi)_\xi &= \big((p-\tp)\psi_\xi + \tu_\xi(p-\tp) + \tp\psi_\xi \big)_\xi \\
                &= (p-\tp)_\xi\psi_\xi + (p-\tp)\psi_{\xi\xi} + \tu_{\xi\xi}(p-\tp) + \tu_\xi(p-\tp)_\xi + \tp_\xi\psi_\xi + \tp\psi_{\xi\xi}.
            \end{aligned}
        \end{equation*}
        Since
        \begin{equation}\label{eq:p_xi}
        \begin{aligned}
            |(p-\tp)_\xi| &= \left|\frac{R\vt_\xi}{v} + R\tth_\xi\left(\frac{1}{v} - \frac{1}{\tv}\right) -\frac{R\theta}{v^2}\phi_\xi - \frac{R\tv_\xi\vt}{v^2} - R\tth\tv_\xi\left(\frac{1}{v^2} - \frac{1}{\tv^2}\right)\right|\\
            &\leq C\big(|(\phi,\vt)_\x| + |(\tv,\tth)_\x||(\phi,\vt)|\big),
        \end{aligned}
        \end{equation}
        we have
        \begin{equation}\label{est:pu_xi}
            \begin{aligned}
                \left|(pu_\xi - \tp\tu_\xi)_\xi\right| &\le C\e_1\left(|\psi_\xi| +  |(\tv,\tth)_\x||(\phi,\vt)| + |\psi_{\xi\xi}|\right) + C|\tu_{\xi\xi}||(\phi,\vt)| \\
                &\quad + C(\ds^2 + \dr\e_R)\left(|(\phi,\vt)_\x| + |(\tv,\tth)_\x||(\phi,\vt)| + |\psi_\xi|\right) + C|\psi_{\xi\xi}|.
            \end{aligned}
        \end{equation}

First, we derive estimates for the first-order derivatives of the perturbation \((\phi,\psi,\vartheta,Q)\).
\begin{lemma}\label{lem:H1}
    Under the hypotheses of Proposition~\ref{prop:apri}, there exists a positive constant $C$ such that, for all $t \in [0,T]$,
    \begin{equation}\label{est:Uh1}
    \begin{aligned}
        &\|(\phi,\psi,\vt,\sqrt{\tau}Q)_\x(t,\cdot)\|_{L^2}^2 +\int_0^t (D_{q_1} + D_{u_2}) \,ds \\
        &\leq C \|(\phi_0,\psi_0,\vt_0,\sqrt{\tau}Q_0)_\x\|_{L^2}^2 +C\int_0^t|\mathcal{J}|\,ds +C\delta_S^2\int_0^t |\dot{X}(s)|^2\,ds \\
        &\quad + C\big(\ds^{1/4} + (\dr\e_R)^{1/2}+ \e_1^{1/2}\big) \int_0^t\big( D_{u_1} + D_{v_1} + D_{\theta_1} + \cG^S + \cG^R \big)\,ds + C\ds^{1/2},
    \end{aligned}
    \end{equation}
    where $\mathcal{J}$ is defined by 
    \begin{equation}\label{def:J}
        \mathcal{J} := \int_\R R \frac{\th^2}{v^2}\phi_{\x}\psi_{\x\x}\,d\x - \int_\R \theta \psi_\x (p-\tp)_{\x\x}\,d\x + \int_\R (p u_\x - \tp \tu_\x)\vt_{\x\x}\,d\x.
    \end{equation}
\end{lemma}

\begin{proof}
\textit{Step 1. Estimates of $\phi_\x$:} Differentiating equation $\eqref{eq:pertur_sys}_1$ with respect to $\xi$, multiplying the result by $\left(R\frac{\theta^2}{v^2}\phi_\xi\right)$, and integrating over $\R$ yields
\begin{equation}\label{eq:v_xi}
\begin{aligned}
    \frac{d}{dt}\frac{R}{2}\int_\R\frac{\theta^2}{v^2}|\phi_\xi|^2\,d\xi &=\frac{R}{2}\int_\R\left[\left(\frac{\theta^2}{v^2}\right)_t - \sigma\left(\frac{\theta^2}{v^2}\right)_\x\right]|\phi_\xi|^2\,d\xi +\sX(t)\int_\R R\frac{\theta^2}{v^2}v^S_{\xi\xi}\phi_\xi\,d\xi \underbrace{+R\int_\R\frac{\theta^2}{v^2}\psi_{\xi\xi}\phi_\xi\,d\xi}_{=:\mathcal{J}_1} \\
    &=: \sum_{i=1}^2 F_i +\mathcal{J}_1.
\end{aligned}
\end{equation}
$\bullet$ \textbf{Estimate of $F_1$}: Using the equations $\eqref{eq:t_xi_sys}$, 
\begin{equation*}
    \begin{aligned}
        |F_1| &\le C\int_\R|\theta_t-\sigma\theta_\xi||\phi_\xi|^2\,d\xi +C\int_\R|v_t-\sigma v_\xi||\phi_\xi|^2\,d\xi \\
        &\le C\int_\R\left|-pu_\xi-q_\xi+\mu\frac{u^2_\xi}{v}\right||\phi_\xi|^2\,d\xi + C\int_\R|u_\xi||\phi_\xi|^2\,d\xi \le C\left(\e_1+\ds^2+\dr\e_R\right)\left(D_{v_1}+D_{q_1}\right).
    \end{aligned}
\end{equation*}
$\bullet$ \textbf{Estimate of $F_2$}: Applying Young's inequality yields
\begin{equation*}
    \begin{aligned}
        |F_2| &\le C\ds|\sX(t)|\int_\R|v^S_{\xi}||\phi_\xi|\,d\xi \le C\ds\left(\ds|\sX(t)|^2 + D_{v_1}\right).
    \end{aligned}
\end{equation*}
Substituting the estimates for $F_1$ and $F_2$ into \eqref{eq:v_xi} yields
\begin{equation}\label{est:phi_x}
    \frac{d}{dt}\frac{R}{2}\int_\R\frac{\theta^2}{v^2}|\phi_\xi|^2\,d\xi \le C\ds^2|\sX(t)|^2+C\left(\e_1+\ds+\dr\e_R\right)\left(D_{v_1}+D_{q_1}\right) +\mathcal{J}_1.
\end{equation}
\medskip

\textit{Step 2. Estimates of $\psi_\x$:} Differentiating equation $\eqref{eq:pertur_sys}_2$ with respect to $\xi$, multiplying the result by $\theta\psi_\xi$, and integrating over $\R$ yields
\begin{equation*}
    \begin{aligned}
        \frac{d}{dt}\int_\R\frac{\theta}{2}|\psi_\xi|^2\,d\xi &= \sX(t)\int_\R \theta u_{\xi\xi}^S\psi_{\xi}\,d\xi + \mu\int_\R\theta\left(\frac{u_\xi}{v}-\frac{\tu_\xi}{\tv}\right)_{\x\xi}\psi_{\xi}\,d\xi + \int_\R\cP_1\left(\theta\psi_{\xi}\right)_\xi\,d\xi \\
        &\quad +\int_\R\frac{|\psi_\xi|^2}{2}(\theta_t-\sigma\theta_\xi)\,d\xi \underbrace{- \int_\R\theta(p-\tp)_{\xi\xi}\psi_{\xi}\,d\xi}_{\mathcal{J}_2} \,=: \sum_{i=1}^{4}K_i +\mathcal{J}_2.
    \end{aligned}
\end{equation*}
$\bullet$ \textbf{Estimate of $K_1$}: Applying Young's inequality yields
    \begin{equation*}
        \begin{aligned}
            |K_1| &= \left|\sX(t)\int_\R \theta u_{\xi\xi}^S\psi_{\xi}\,d\xi\right| \le C\ds|\sX(t)|\int_\R|u^S_{\xi}||\psi_\xi|\,d\xi \le C\ds\left(\ds|\sX(t)|^2 + D_{u_1}\right).
        \end{aligned}
    \end{equation*}
$\bullet$ \textbf{Estimate of $K_2$}: 
Taking integration by parts, we have
\begin{equation*}
    K_2 = -\mu\int_\R\theta_\xi\left(\frac{u_\x}{v}-\frac{\tu_\xi}{\tv}\right)_\xi\psi_\xi\,d\xi- \mu\int_\R\theta\left(\frac{u_\x}{v}-\frac{\tu_\xi}{\tv}\right)_\xi\psi_{\xi\xi}\,d\xi.
\end{equation*}
By using 
    \begin{equation*}
        \begin{aligned}
            \left(\frac{u_\xi}{v}-\frac{\tu_\xi}{\tv}\right)_\xi &= \frac{u_{\xi\xi}}{v}-\frac{\tu_{\xi\xi}}{\tv}-\frac{u_\xi v_\xi}{v^2}+\frac{\tu_\xi \tv_\xi}{\tv^2} \\
            &= \frac{\psi_{\xi\xi}}{v} + \tu_{\xi\xi}\left(\frac{1}{v}-\frac{1}{\tv}\right) - \frac{u_\xi}{v^2}\phi_\xi - \frac{\psi_\xi\tv_\xi}{v^2} -\tu_\xi\tv_\xi\left(\frac{1}{v^2}-\frac{1}{\tv^2}\right),
        \end{aligned}
    \end{equation*}
    
    we have
    \begin{equation*}
        \begin{aligned}
            K_2 &= -\mu\int_\R\left(\theta_\xi\psi_\xi + \theta\psi_{\xi\xi}\right)\left(\frac{\psi_{\xi\xi}}{v} + \tu_{\xi\xi}\left(\frac{1}{v}-\frac{1}{\tv}\right) - \frac{u_\xi}{v^2}\phi_\xi - \frac{\psi_\xi\tv_\xi}{v^2} -\tu_\xi\tv_\xi\left(\frac{1}{v^2}-\frac{1}{\tv^2}\right)\right)\,d\xi \\
            &\le -\mu\int_\R\frac{\theta}{v}|\psi_{\xi\xi}|^2\,d\xi + C\int_\R\left(|\tu_{\xi\xi}||\phi| + |u_\xi||\phi_\xi| + |\psi_\xi||\tv_\xi| + |\tu_\xi||\tv_\xi||\phi|\right)\left(|\theta_\xi||\psi_\xi|+|\psi_{\xi\xi}|\right)\,d\xi \\
            &\quad +C\int_\R|\psi_{\xi\xi}||\theta_\xi||\psi_\xi|\,d\xi \\
            &\le - D_{u_2} + C(\ds^2 + (\e_R\dr)^{1/2} + \e_1)(\cG^S + \cG^R + D_{v_1} + D_{u_1} + D_{u_2}).
        \end{aligned}
    \end{equation*}
$\bullet$ \textbf{Estimate of $K_3$}: By Young's inequality, we have
\begin{equation*}
    \begin{aligned}
        |K_3| &\le \int_\R|\cP_1|\left(|\theta_\xi||\psi_\xi|+|\psi_{\xi\xi}|\right)\,d\xi \le \frac{1}{4}D_{u_2} +C\left(\e_1+\ds^2+\e_R\dr\right)D_{u_1}+ C\|\cP_1\|_{L^2}^2.
    \end{aligned}
\end{equation*}
$\bullet$ \textbf{Estimate of $K_4$}: From the equation $\eqref{eq:t_xi_sys}_3$, we have
\begin{equation*}
    \begin{aligned}
        |K_4|&\le C\int_\R|\psi_\xi|^2\left|-pu_\xi-q_\xi+\mu\frac{u^2_\xi}{v}\right|\,d\xi \le C\left(\e_1+\ds^2+\dr\e_R\right)\left(D_{u_1}+D_{q_1}\right).
    \end{aligned}
\end{equation*}

Summing the above estimates yields
\begin{equation}\label{est:psi_x}
    \begin{aligned}
        &\frac{d}{dt}\int_\R\frac{\theta|\psi_\xi|^2}{2}\,d\xi + \frac{1}{2}D_{u_2} \\
        &\le\mathcal{J}_2 + C\ds^2|\sX(t)|^2 + C(\ds + (\e_R\dr)^{1/2} + \e_1)(\cG^S + \cG^R + D_{u_1}+D_{q_1}+D_{v_1}) +C\|\cP_1\|_{L^2}^2.
    \end{aligned}
\end{equation}


\medskip

\textit{Step 3. Estimates for $\vt_\x$ and $Q_\x$:} Multiplying $\eqref{eq:pertur_sys}_3$ by $-\vt_{\xi\xi}$ and integrating over $\R$ yields
\begin{equation}\label{eq:th_1}
    \begin{aligned}
        &\frac{R}{\gamma-1}\frac{d}{dt}\int_\R \frac{|\vt_\xi|^2}{2}\,d\xi -\int_\R Q_\xi \vt_{\xi\xi}\,d\xi \\
        &= \underbrace{\int_\R (pu_\xi - \tp\tu_\xi)\vt_{\xi\xi}\,d\xi}_{=:\mathcal{J}_3}  + \mu\int_\R\left(\frac{u_\xi^2}{v} - \frac{\tu_\xi^2}{\tv}\right)_\xi\vt_\xi\,d\xi +\frac{R}{\gamma-1}\int_\R\sX(t)\theta^S_{\xi\xi}\vt_\xi\,d\xi + \int_\R\cP_2\vt_{\xi\xi}\,d\xi.
    \end{aligned}
\end{equation}


Multiplying $\eqref{eq:pertur_sys}_4$ by $-\left(\frac{v}{\kappa}Q_\xi\right)_\xi$ and integrating over $\R$ yields
\begin{equation}\label{eq:q_1}
    \begin{aligned}
        &\frac{\tau}{\kappa}\frac{d}{dt}\int_\R \frac{v|Q_\xi|^2}{2}\,d\xi + \int_\R Q_\xi\vt_{\xi\xi}\,d\xi + \int_\R\frac{v}{\kappa}|Q_\xi|^2\,d\xi \\
        & = \frac{\tau}{\kappa}\int_\R\frac{v_t|Q_\xi|^2}{2}\,d\xi - \frac{\tau\sigma}{\kappa}\int_\R\frac{v_\xi|Q_\xi|^2}{2}\,d\xi +\frac{\tau}{\kappa}\sX(t)\int_\R vq^S_{\xi\xi}Q_\xi\,d\xi +\int_\R\frac{\vt_\xi v_\xi}{v} Q_\xi\,d\xi \\
        &\quad - \int_\R v\tth_{\xi\xi}Q_\xi\left(\frac{1}{v} - \frac{1}{\tv}\right)\,d\xi - \int_\R v\tth_\xi\left(\frac{1}{v}-\frac{1}{\tv}\right)_\xi Q_\xi\,d\xi + \frac{1}{\kappa}\int_\R \cP_3(vQ_\xi)_\xi\,d\xi.
    \end{aligned}
\end{equation}
    
Summing the resulting identities \eqref{eq:th_1}, \eqref{eq:q_1}, we obtain
\begin{equation}\label{est:thq_1}
\begin{aligned}
    \frac{d}{dt}\int_\R \left(\frac{R}{\gamma-1}\frac{|\vt_\xi|^2}{2} + \frac{\tau}{\kappa}\frac{v|Q_\xi|^2}{2} \right)\,d\xi + \frac{1}{\kappa}\int_\R v|Q_\xi|^2 \,d\xi = \sum_{i=1}^{8} I_i + \mathcal{J}_3,
\end{aligned}
\end{equation}

where $\mathcal{J}_3$ is defined in \eqref{eq:th_1}, and 
\begin{equation*}
    \begin{aligned}
        I_1 &:= \sX(t)\int_\R\left[\frac{R}{\gamma-1} \theta^S_{\xi\xi} \vt_\xi + \frac{\tau}{\kappa} v q^S_{\xi\xi} Q_\xi \right]\,d\xi,
        \quad & I_2 &:= \mu \int_\R \left(\frac{u_\xi^2}{v} - \frac{\tu_\xi^2}{\tv}\right)_\xi \vt_\xi \,d\xi, \\
        I_3 &:= \int_\R \cP_2\vt_{\xi\xi}\,d\xi, 
        \quad & I_4 &:= \int_\R \frac{\vt_\xi v_\xi}{v}Q_\xi\,d\xi, \\
        I_5 &:= \int_\R \frac{\tth_{\xi\xi}}{\tv} \phi Q_\xi \,d\xi , &\quad I_6 &:= \frac{\tau}{2\kappa}\int_\R \big(v_t - \sigma v_\xi\big)|Q_\xi|^2 \,d\xi, \\
        I_7 &:= \int_\R v\tth_\xi \left(\frac{v_\xi}{v^2}-\frac{\tv_\xi}{\tv^2}\right) Q_\xi \,d\xi,
        &\quad I_8 &:= \frac{1}{\kappa}\int_\R \cP_3\big(v Q_\xi\big)_\xi \,d\xi.
    \end{aligned}
\end{equation*}
        
$\bullet$ \textbf{Estimate of $I_1$}: By Young's inequality and Lemma~\ref{thm:ex}, we have
\begin{equation*}
    \begin{aligned}
        I_1 &\le C|\sX(t)| \left(\|\theta^S_{\xi\xi}\|_{L^2}\|\vt_\xi\|_{L^2} + \tau\|q^S_{\xi\xi}\|_{L^2}\|Q_\xi\|_{L^2} \right) \\
        &\le C\ds|\sX(t)|\|v^S_\xi\|_{L^2}\left(\|\vt_\xi\|_{L^2} + \tau \|Q_\xi\|_{L^2} \right) \le C\ds \left( D_{\theta_1} + \tau D_{q_1} + \ds^3|\sX(t)|^2 \right).
    \end{aligned}
\end{equation*}
$\bullet$ \textbf{Estimate of $I_2$}: Note that a direct calculation yields
    \begin{equation}\label{est:i3}
        \begin{aligned}
            \left(\frac{u_\xi^2}{v} - \frac{\tu_\xi^2}{\tv}\right)_\xi &= \frac{2u_\xi}{v}\psi_{\xi\xi} + \frac{2\tu_{\xi\xi}}{v}\psi_\xi + 2\tu_\xi\tu_{\xi\xi}\left(\frac{1}{v} - \frac{1}{\tv}\right) - \frac{u_\xi^2}{v^2}\phi_\xi - \frac{\tv_\xi}{v^2}(u_\xi + \tu_\xi)\psi_\xi - \tu_\xi^2\tv_\xi\left(\frac{1}{v^2} - \frac{1}{\tv^2}\right) 
        \end{aligned}
    \end{equation}
    
    Using the above identity, along with Young's inequality and the interpolation inequality, we obtain
    \[
    \begin{aligned}
        |I_2| &\leq C\int_\R |\vt_\xi|\Big(|\phi||(\tu_{\x\x}\tu_\x,\tu_{\x}^2\tv_\x)| + |(\phi_\x,\psi_\x)||(\tu_{\x\x},u_\x^2,\tv_\x u_\x,\tv_\x \tu_\x)|+|\psi_{\x\x}||u_\x| \Big)\,d\x\\
        &\le C(\ds^2 + \dr\e_R + \e_1)(\cG^S +\cG^R + D_{v_1}+D_{u_1}+D_{\th_1} + D_{u_2}).
    \end{aligned}
    \]
$\bullet$ \textbf{Estimates of $I_3$, $I_4$, and $I_5$}: Applying integration by parts and Young's inequality, we have
\begin{equation*}
    \begin{aligned}
        |I_3| &= \left|- \int_\R \vt_\xi\left(\cP_2\right)_\xi\,d\xi\right| \le \ds^{1/4}D_{\theta_1} + C\ds^{-1/4}\|\left(\cP_2\right)_\xi\|_{L^2}^2,\\
        |I_4| &\le C\int_\R\left(|v^S_\xi|+|v^R_\xi|+|\phi_\xi|\right)|\vt_\xi||Q_\xi|\,d\xi \le C(\ds^2+\dr\e_R + \e_1)(D_{\theta_1}+D_{q_1}),\\
        |I_5| &\le C\int_\R \left(|\theta^S_{\xi\xi}|+|\theta^R_{\xi\xi}|\right)|\phi||Q_\xi|\,d\xi \le C\left(\ds^2 + (\dr\e_R)^{1/2}\right)\left(D_{q_1}+\cG^S +\cG^R\right).
    \end{aligned}
\end{equation*}
$\bullet$ \textbf{Estimate of $I_6$}: Using $\eqref{eq:t_xi_sys}_1$, we have
\begin{equation*}
    \begin{aligned}
        I_6 &\le C\tau\int_\R |u_\xi||Q_\xi|^2 \,d\xi \le C\tau\int_\R \left(|\tu_\xi|+|\psi_\xi|\right)|Q_\xi|^2\,d\xi \le C\tau\left(\ds^2+\dr\e_R\right)D_{q_1} + C\tau\|\psi_\xi\|_{L^\infty}\|Q_\xi\|_{L^2}^2.
    \end{aligned}
\end{equation*}

By the interpolation inequality, Young's inequality, and the a priori assumption, we obtain
\begin{equation*}
    \begin{aligned}
        \tau\|\psi_\xi\|_{L^\infty}\|Q_\xi\|_{L^2}^2
        &\le C\tau\|\psi_\xi\|_{L^2}^{1/2}\|\psi_{\xi\xi}\|_{L^2}^{1/2}\|Q_\xi\|_{L^2}^2  \le C\tau\|\psi_\xi\|_{L^2}^{1/2}\left(\|\psi_{\xi\xi}\|_{L^2}^{2} + \|Q_\xi\|_{L^2}^{8/3}\right) \\
        &\le C\tau\e_1^{1/2}D_{u_2} + C\tau^{2/3}\e_1^{7/6}D_{q_1}.
    \end{aligned}
\end{equation*}

Consequently,
\begin{equation*}
    I_6 \le C\tau\e_1^{1/2}D_{u_2} + C\tau^{2/3}\left(\ds^2+\dr\e_R + \e_1\right)D_{q_1}.
\end{equation*}
$\bullet$ \textbf{Estimates of $I_7$ and $I_8$}: Using integration by parts and Young's inequality, we obtain
\begin{align*}
    &\begin{aligned}
        I_7 &\le C\int_\R |\tth_\xi||Q_\xi|\left(|\phi_\xi| + |\tv_\xi||\phi|\right)\,d\xi \le C\left(\ds^2 + \dr\e_R\right)\left(D_{q_1} + D_{v_1} +\cG^S + \cG^R \right),
    \end{aligned}\\
    &\begin{aligned}
        I_8 & = -\frac{1}{\kappa}\int_\R \left(\cP_3\right)_\xi v Q_\xi \,d\xi \le C\int_\R\left|\left(\cP_3\right)_\xi\right||Q_{\xi}| \,d\xi\le \ds^{1/4}D_{q_1} + C\ds^{-1/4}\|\left(\cP_3\right)_\xi\|_{L^2}^2.
    \end{aligned}
\end{align*}

\medskip
Substituting the estimates for $I_i$ into \eqref{est:thq_1} and recalling \eqref{def:dis_terms}, we arrive at
\begin{equation}\label{est:thq_2}
\begin{aligned}
    &\frac{d}{dt}\int_\R \left(\frac{R}{\gamma-1}\frac{|\vt_\xi|^2}{2} + \frac{\tau}{\kappa}\frac{v|Q_\xi|^2}{2} \right)\,d\xi + \frac{1}{2}D_{q_1} \\
    &\le \mathcal{J}_3 + C\ds^2|\sX(t)|^2 + C\big(\ds^{1/4} + (\dr\e_R)^{1/2}+ \e_1^{1/2}\big) \big( D_{u_1} + D_{v_1} + D_{\theta_1} + D_{u_2} + \cG^S + \cG^R \big) \\
    &\quad + C\delta_S^{-\frac{1}{4}}\|(\cP_2,\cP_3)_\xi\|_{L^2}^2 .
    \end{aligned}
\end{equation}

\medskip

\textit{Step 4. Conclusion:} 
Combining \eqref{est:phi_x}, \eqref{est:psi_x}, and \eqref{est:thq_2}, and using the fact that 
\[
\mathcal{J} = \mathcal{J}_1 + \mathcal{J}_2 + \mathcal{J}_3,
\]
we obtain
\begin{equation*}
\begin{aligned}
    &\frac{d}{dt}\int_\R \left(\frac{R\theta^2}{v^2}\frac{|\phi_\xi|^2}{2}+\frac{\theta|\psi_\xi|^2}{2}+\frac{R}{\gamma-1}\frac{|\vt_\xi|^2}{2} + \frac{\tau}{\kappa}\frac{v|Q_\xi|^2}{2} \right)\,d\xi +\frac{1}{4}\left(D_{u_2}+D_{q_1}\right) \\
    &\le \mathcal{J} + C\big(\ds^{1/4} + (\dr\e_R)^{1/2}+ \e_1^{1/2}\big) \big( D_{u_1} + D_{v_1} + D_{\theta_1} + \cG^S + \cG^R \big) \\
    &\quad + C\ds^2|\sX(t)|^2 + C\|\cP_1\|_{L^2}^2 + C\delta_S^{-\frac{1}{4}}\|(\cP_2,\cP_3)_\xi\|_{L^2}^2 .
    \end{aligned}
\end{equation*}
Integrating the above inequality on $[0,t]$ for any $0\leq t \leq T$, and using Lemma~\ref{lem:int_est} and Lemma~\ref{lem:cP_i}, we obtain the desired estimates in Lemma~\ref{lem:H1}.
\end{proof}

\begin{lemma}\label{lem:estJ}
    Under the hypotheses of Proposition~\ref{prop:apri}, there exists a positive constant $C$ such that for all $t \in [0,T]$,
    \begin{equation}\label{est:J}
        |\mathcal{J}| \leq  C\big(\delta_S + (\e_R\delta_R)^{1/2}\big)\big(\cG^S + \cG^R + D_{v_1} + D_{u_1} + D_{\th_1} + D_{u_2}\big),
    \end{equation}
    where $\mathcal{J}$ is defined in \eqref{def:J}.
\end{lemma}
\begin{proof}
    Using the identity:
    \[
    \theta \, p_{\x\x} = p \theta_{\x\x} - \left(R\frac{\th^2}{v^2}v_\x \right)_\x,
    \]
    we obtain
    \[
    \th (p-\tp)_{\x\x} = p \vt_{\x\x} - \left(R\frac{\th^2}{v^2}\phi_\x\right)_\x - \left(\left(R\frac{\th^2}{v^2} - R\frac{\tth^2}{\tv^2}\right)\tv_\x \right)_\x + (p-\tp) \tth_{\x\x} - \vt \tp_{\x\x}.
    \]
    Combining this with the identity
    \[
    p u_\x - \tp \tu_\x = p\psi_\x + \tu_\x(p-\tp),
    \]
    and using integration by parts, we obtain
    \[
    \begin{aligned}
        \mathcal{J} &= \int_\R R \frac{\th^2}{v^2}\phi_{\x}\psi_{\x\x}\,d\x + \int_\R \big(p\psi_\x + \tu_\x(p-\tp)\big)\vt_{\x\x}\,d\x \\
        &\quad - \int_\R \left(p \vt_{\x\x} - \left(R\frac{\th^2}{v^2}\phi_\x\right)_\x - \left(\left(R\frac{\th^2}{v^2} - R\frac{\tth^2}{\tv^2}\right)\tv_\x \right)_\x + (p-\tp) \tth_{\x\x} - \vt \tp_{\x\x}\right)\psi_\x \,d\x\\
        &= \int_\R (p-\tp)\vt_{\x\x}\tu_\x\,d\x + \int_\R \left(\left(R\frac{\th^2}{v^2} - R\frac{\tth^2}{\tv^2}\right)\tv_\x \right)_\x \psi_\x\,d\x - \int_\R \big((p-\tp)\tth_{\x\x} - \vt \tp_{\x\x} \big)\psi_\x\,d\x\\
        &=: \mathbf{J}_1 + \mathbf{J}_2 +\mathbf{J}_3.
    \end{aligned}
    \]
    For $\mathbf{J}_1$, we use integration by parts, \eqref{eq:p_xi}, Lemma~\ref{lem:rar_prop}, Lemma~\ref{thm:ex}, and Young's inequality to have 
    \[
    \begin{aligned}
    |\mathbf{J}_1| &= \left|-\int_\R (p-\tp)_\x \vt_\x \tu_\x \,d\x -\int_\R (p-\tp) \vt_\x \tu_{\x\x} \,d\x \right| \\
    &\leq C\int_\R \big(|(\phi,\vt)_\x| + |(\tv,\tth)_\x||(\phi,\vt)|\big)|\vt_\x| |\tu_\x| \,d\x+ C\int_\R |(\phi,\vt)||\vt_\x||\tu_{\x\x}|\,d\x\\
    &\leq C\big(\delta_S + (\e_R\delta_R)^{1/2}\big)\big(\cG^S + \cG^R + D_{v_1} + D_{\th_1}\big).
    \end{aligned}
    \]
    Similarly, using integration by parts and Young's inequality, we have
    \[
    \begin{aligned}
        |\mathbf{J}_2|&= \left|\int_\R \left(R\frac{\th^2}{v^2} - R\frac{\tth^2}{\tv^2}\right)\tv_\x \psi_{\x\x}\,d\x \right| \leq C\int_\R |(\phi,\vt)||\psi_{\x\x}||\tv_{\x}|\,d\x\\
        &\leq C\big(\delta_S + (\e_R\delta_R)^{1/2}\big)\big(\cG^S + \cG^R + D_{u_2}\big).
    \end{aligned}
    \]
    Finally, using Young's inequality, we have
    \[
    \begin{aligned}
    |\mathbf{J}_3| &\leq C\int_\R |(\phi,\vt)||\tth_{\x\x}||\psi_\x|\,d\x +C\int_\R |\vt||\psi_\x||\tp_{\x\x}| \,d\x \leq  C\big(\delta_S + (\e_R\delta_R)^{1/2}\big)\big(\cG^S + \cG^R + D_{v_1} + D_{u_1}\big).
    \end{aligned}
    \]
    Combining the above estimates completes the proof.
\end{proof}
Next, we state a lemma that provides a dissipation estimate for $(v-\tv)_\x$.

\begin{lemma}\label{lem:vH1com}
    Under the hypotheses of Proposition~\ref{prop:apri}, there exist positive constants $C$ and $C_2 \geq 1$ such that, for all $t \in [0,T]$,
    \begin{equation}\label{est:v_xi}
    \begin{aligned}
        \|\phi_\xi\|_{L^2}^2 + \int_0^t D_{v_1}\,ds &\le  C\|(\psi_0,\phi_{0\xi})\|_{L^2}^2 + C\left(\delta_0^{1/4} + \e_1 \right)\int_0^t(\cG^S + \cG^R)\,ds \\
        &\quad + C\ds^2\int_0^t|\sX(s)|^2\,ds + C_2\left(\int_0^t(D_{u_1} + D_{\theta_1})\,ds+\|\psi\|_{L^2}^2 \right) + C\delta_0^{1/4}.
    \end{aligned}
\end{equation}
\end{lemma}
\begin{proof}
Multiplying $\eqref{eq:pertur_sys}_1$ and $\eqref{eq:pertur_sys}_2$ by $-\mu\phi_{\xi\xi}$ and $-v\phi_\xi$, respectively, and integrating over $\R$ yields
\begin{equation}\label{eq:vthid}
    \begin{aligned}
        \frac{d}{dt}\int_\R\left(\frac{\mu}{2}|\phi_\xi|^2 - v\psi\phi_\xi\right)\,d\xi + \int_\R\frac{R\theta}{v}|\phi_\xi|^2\,d\xi =\sum_{i=1}^{6}L_i,
    \end{aligned}
\end{equation}
where
\begin{equation*}
\begin{split}
    &\begin{aligned}
        L_1 &:= -\int_\R(v_t-\sigma v_\xi)\psi\phi_\xi\,d\xi, &&
        L_2 := -\int_\R v\psi\left(\phi_t -\sigma\phi_\xi\right)_\xi\,d\xi, \\
        L_3 &:= -\sX(t)\int_\R\phi_\xi[-\mu v^S_{\xi\xi} + vu_\xi^S]\,d\xi, &&
        L_4 := \int_\R R\phi_\xi\vt_\xi\,d\xi, 
    \end{aligned}\\
    &\begin{aligned}
        L_5 &:= \int_\R v\phi_\xi\left(R\tth_\xi\left(\frac{1}{v} -\frac{1}{\tv}\right) - \frac{R\tv_\xi}{v^2}\vt - R\tth\tv_\xi\left(\frac{1}{v^2}-\frac{1}{\tv^2}\right)\right)\,d\xi \\
        &\quad -\mu\int_\R v\phi_\xi\left(\tu_{\xi\xi}\left(\frac{1}{v}-\frac{1}{\tv}\right)-\frac{u_\xi}{v^2}\phi_\xi -\frac{\tv_\xi}{v^2}\psi_\xi - \tu_\xi\tv_\xi\left(\frac{1}{v^2}-\frac{1}{\tv^2}\right)\right)\,d\xi, \\
        L_6 &:= \int_\R v\cP_1\phi_\xi\,d\xi. 
    \end{aligned}
\end{split}
\end{equation*}
$\bullet$ \textbf{Estimate of $L_1$}: 
    Using equation $\eqref{eq:t_xi_sys}_1$ and Young's inequality, we obtain
    \begin{equation*}
        \begin{aligned}
            |L_1| &\le \int_\R|u_\xi||\psi||\phi_\xi|\,d\xi \le \int_\R\left(|\tu_\x|+|\psi_\xi|\right)|\psi||\phi_\xi|\,d\xi \\
            &\le \frac{1}{8}D_{v_1} + C\ds\cG^S + C\e_1D_{u_1} + C\int_\R|u_\xi^R|^2|\psi|^2\,d\xi.
        \end{aligned}
    \end{equation*}

    Applying the interpolation inequality to the last term yields 
    \begin{equation}\label{est:urphi}
        \begin{aligned}
            \int_\R|u^R_\xi|^2|\psi|^2\,d\xi &\le \|u_\xi^R\|_{L^2}^2\|\psi\|_{L^\infty}^2 \le \|u_\xi^R\|_{L^2}^2\|\psi\|_{L^2}\|\psi_\xi\|_{L^2} \le C\e_1\left(D_{u_1} + \|u_\xi^R\|_{L^2}^4\right) \\
            &\le C\e_1D_{u_1} + C\e_1\|u^R_\xi\|_{L^2}\|u_\xi^R\|_{L^2}^3 \le C\e_1D_{u_1} + C\e_1\dr\e_R^{1/2}\frac{\dr^{3/2}}{(1+t)^{3/2}}.
        \end{aligned}
    \end{equation}

    Thus, we have
    \begin{equation*}
        \begin{aligned}
            |L_1| &\le \frac{1}{8}D_{v_1} + C\ds\cG^S + C\e_1D_{u_1} + C\e_1\dr^{5/2}\e_R^{1/2}(1+t)^{-3/2}.
        \end{aligned}
    \end{equation*}
$\bullet$ \textbf{Estimate of $L_2$}:
    By using integration by parts and the equation $\eqref{eq:pertur_sys}_1$, we get
    \begin{equation*}
        \begin{aligned}
            |L_2| &= \left|\int_\R \left(v\psi\right)_\xi (\phi_t - \sigma\phi_\xi)\,d\xi\right| \le \int_\R \left|v_\xi\psi + v\psi_\xi\right||\sX(t)v^S_\xi + \psi_\xi|\,d\xi \\
            &\le C\int_\R \left(|v^R_\xi||\psi|+|v^S_\xi||\psi|+|\phi_\xi||\psi| + |\psi_\xi|\right)\left(\left|\sX(t)v^S_\xi\right| + |\psi_\xi|\right)\,d\xi \\
            &\le C\ds^2|\sX(t)|^2 + C\ds\cG^S + C\e_1D_{v_1} + CD_{u_1} + C\int_\R|v^R_\xi|^2|\psi|^2\,d\xi.
        \end{aligned}
    \end{equation*}

    Since $|u^R_\xi| \sim |v^R_\xi|$, \eqref{est:urphi} yields
    \begin{equation*}
        \begin{aligned}
            |L_2| &\le C\ds^2|\sX(t)|^2 + C\ds\cG^S + C\e_1D_{v_1} + CD_{u_1} + C\e_1\dr^{5/2}\e_R^{1/2}(1+t)^{-3/2}.
        \end{aligned}
    \end{equation*}
$\bullet$ \textbf{Estimate of $L_3$ and $L_4$}:
By Young's inequality, we have
    \begin{equation*}
        \begin{aligned}
            |L_3| &\le C|\sX(t)|\int_\R|\phi_\xi|\left(|v^S_{\xi\xi}| + |u_\xi^S|\right)\,d\xi \le C\ds(\ds|\sX(t)|^2 + D_{v_1}),\\
            |L_4| &\le C\int_\R|\phi_\xi||\vt_\xi|\,d\xi \le \frac{1}{8}D_{v_1} + CD_{\theta_1}.
        \end{aligned}
    \end{equation*}
$\bullet$ \textbf{Estimate of $L_5$}:
    By using the a priori assumption, we have
    \begin{equation*}
        \begin{aligned}
            |L_5| &\le C\int_{\R} |\phi_{\x}|\big[|(\tv_\x,\tth_\x,\tu_{\x \x},\tu_\x \tv_{\x})||(\phi,\vt)| + |u_\x||\phi_\x|+|\tu_\x||\psi_\x| \big]\,d\x \\
            &\le C\left(\ds + (\dr\e_R)^{1/2} +\e_1\right)(\cG^S + \cG^R + D_{v_1} + D_{u_1}) .
        \end{aligned}
    \end{equation*}
$\bullet$ \textbf{Estimate of $L_6$}:
    Using Lemma~\ref{lem:int_est}, we have
    \begin{equation*}
        \begin{aligned}
            |L_6| &\le \int_\R|\cP_1||\phi_\xi|\,d\xi \le \frac{1}{8}D_{v_1} + C\|\cP_1\|_{L^2}^2 \le \frac{1}{8}D_{v_1} + C\|\cP_1^I\|_{L^2}^2 + C\|\cP_1^R\|_{L^2}^2 
        \end{aligned}
    \end{equation*}

Summing the above estimates, integrating \eqref{eq:vthid}, and using Lemma~\ref{lem:int_est}, we have
\begin{equation*}
    \begin{aligned}
        &\int_\R\frac{\mu}{2}|\phi_\xi|^2\,d\xi + \frac{1}{2}\int_0^t D_{v_1}\,ds \\
        &\quad \le C\|\phi_{0\xi}\|_{L^2}^2 +\int_\R v\psi\phi_\xi\,d\xi - \int_\R v_0\psi_0\phi_{0\xi}\,d\xi + C\left(\ds + (\e_R\dr)^{1/2} + \e_1 \right)\int_0^t(\cG^S + \cG^R )\,ds \\
        &\qquad + C\ds^2\int_0^t|\sX(s)|^2\,ds + C\int_0^t(D_{u_1} + D_{\theta_1})\,ds + C\delta_0^{1/4}.
    \end{aligned}
\end{equation*}

In addition, by Young's inequality, we have
\begin{equation*}
    \begin{aligned}
        \int_\R v\psi\phi_\xi\,d\xi - \int_\R v_0\psi_0\phi_{0\xi}\,d\xi 
        \le \frac{\mu}{4}\|\phi_\xi\|_{L^2}^2 + C\|\psi\|_{L^2}^2 + C\|(\psi_0,\phi_{0\xi})\|_{L^2}^2.
    \end{aligned}
\end{equation*}
Combining all these estimates, we obtain the desired result in Lemma~\ref{lem:vH1com}.
\end{proof}
\subsection{Proof of Lemma~\ref{lem:mainH1}}\label{sec:lemH1}

Let $M>0$ be a positive constant, which will be chosen later. Now, combining \eqref{est:L2}, \eqref{est:Uh1} and \eqref{est:v_xi}, multiplied by $1$, $M^2$ and $\frac{1}{2C_2}$, respectively, together with \eqref{est:J}, we have

\begin{equation*}
    \begin{aligned}
        &\frac{1}{2}\|(\phi,\psi,\vt,\sqrt{\tau}Q)(t,\cdot)\|_{L^2}^2 +M^2\|(\phi,\psi,\vt,\sqrt{\tau}Q)_\x(t,\cdot)\|_{L^2}^2 + \delta_S\left(1-CM^2\ds\right) \int_0^t |\dot{X}(s)|^2\,ds \\
        &\quad +\frac{M^2}{2}\int_0^t (D_{q_1} + D_{u_2}) \,ds + \frac{1}{2C_2}\int_0^t D_{v_1}\,ds + \int_0^t (\cG^R + \cG^S + \bQ)\,ds + \frac{1}{2}\int_0^t (D_{u_1} + D_{\th_1})\,ds \\
        &\leq CM^2 \|(\phi_0,\psi_0,\vt_0,\sqrt{\tau}Q_0)\|_{H^1}^2 + C_1\big((\tau + \tau^2)\int_0^t D_{q_1}\,ds + \tau\|\vt_\x(t,\cdot)\|_{L^2}^2 \big) \\
        &\quad + CM^2\big(\delta_0^{1/4} + \e_1^{1/2}\big) \int_0^t\big( D_{u_1} + D_{v_1} + D_{\theta_1} + \cG^S + \cG^R \big)\,ds + CM^2\delta_0^{1/8}. 
    \end{aligned}
    \end{equation*}

    To absorb the terms involving $\tau$ into the left-hand side, we set
    \begin{equation*}
        M^2 := \max\left\{1, 4C_1\left(M_m+M_m^2\right)\right\}.
    \end{equation*}
    For such $M$, we take sufficiently small $\delta_0$ and $\e_1$ such that 
    \[
    CM^2\left(\delta_0^{1/4}+\e_1^{1/2}\right) \le \min\left\{\frac14,\frac{1}{4C_2}\right\}.
    \]
    Absorbing the corresponding terms into the left-hand side and redefining the generic constant $C$, we obtain the desired estimate
    \begin{equation*}
        \begin{aligned}
        &\|(\phi,\psi,\vt,\sqrt{\tau}Q)(t,\cdot)\|_{H^1}^2 + \delta_S \int_0^t |\dot{X}(s)|^2\,ds \\
        &+\int_0^t (D_{q_1} + D_{u_2}) \,ds + \int_0^t D_{v_1}\,ds + \int_0^t (\cG^R + \cG^S + \bQ)\,ds + \int_0^t (D_{u_1} + D_{\th_1})\,ds \\
        &\leq C \|(\phi_0,\psi_0,\vt_0,\sqrt{\tau}Q_0)\|_{H^1}^2 + C\delta_0^{1/8} .
        \end{aligned}
    \end{equation*}

\section{$H^2$ energy estimates}\label{sec:h2}
In this subsection, we establish the higher-order $H^2$ energy estimates, which will finally complete the proof of Proposition \ref{prop:apri}. 

\medskip

\begin{lemma}\label{lem:vutq_2}
    Under the hypotheses of Proposition~\ref{prop:apri}, there exists a positive constant $C$ such that for all $t \in [0,T]$,
\begin{equation*}
\begin{aligned}
    &\|(\phi, \psi, \vt, \sqrt{\tau}Q)_{\x\x}\|_{L^2}^2 + \int_0^t\left(D_{q_2} + D_{u_3}\right)\,ds \\
    &\le C\|(\phi_0, \psi_0, \vt_0, \sqrt{\tau}Q_0)_{\x\x}\|_{L^2}^2 + C\int_0^t\left|\mathcal{K}\right|\,ds + C\ds^2\int_0^t|\sX(s)|^2\,ds + C\delta_0^{3/4} \\
    &\quad + C\left(\e_1 + \ds^{1/4} + (\e_R\dr)^{1/2}\right)\int_0^t(D_{\theta_1} +D_{\theta_2} + D_{u_1} + D_{v_1} + D_{u_2} + D_{v_2} +D_{q_1} + \cG^S + \cG^R) \,ds .
\end{aligned}
\end{equation*}
    
\end{lemma}

\begin{proof}
\textit{Step 1. Estimates for $\phi_{\x\x}$:} 
Differentiating equation $\eqref{eq:pertur_sys}_1$ twice with respect to $\xi$, multiplying the result by $\left(R\frac{\theta^2}{v^2}\phi_{\xi\xi}\right)$, and integrating over $\R$ yields
\begin{equation}\label{eq:v_xx}
\begin{aligned}
    \frac{d}{dt}\frac{R}{2}\int_\R\frac{\theta^2}{v^2}|\phi_{\xi\xi}|^2\,d\xi &=\frac{R}{2}\int_\R\left[\left(\frac{\theta^2}{v^2}\right)_t - \sigma\left(\frac{\theta^2}{v^2}\right)_\x\right]|\phi_{\xi\xi}|^2\,d\xi \\
    &\quad +\sX(t)\int_\R R\frac{\theta^2}{v^2}v^S_{\xi\xi\xi}\phi_{\xi\xi}\,d\xi \underbrace{+R\int_\R\frac{\theta^2}{v^2}\psi_{\xi\xi\xi}\phi_{\xi\xi}\,d\xi}_{=:\mathcal{K}_1} =: \sum_{i=1}^2 H_i +\mathcal{K}_1.
\end{aligned}
\end{equation}
$\bullet$ \textbf{Estimate of $H_1$}: Using the equations $\eqref{eq:t_xi_sys}$, 
\begin{equation*}
    \begin{aligned}
        |H_1| &\le C\int_\R|\theta_t-\sigma\theta_\xi||\phi_{\xi\xi}|^2\,d\xi +C\int_\R|v_t-\sigma v_\xi||\phi_{\xi\xi}|^2\,d\xi \\
        &\le C\int_\R\left|-pu_\xi-q_\xi+\mu\frac{u^2_\xi}{v}\right||\phi_{\xi\xi}|^2\,d\xi + C\int_\R|u_\xi||\phi_{\xi\xi}|^2\,d\xi \\
        &\le C\left(\e_1+\ds^2+\dr\e_R\right)D_{v_2} + C\int_\R|Q_\xi||\phi_{\xi\xi}|^2\,d\xi.
    \end{aligned}
\end{equation*}
For the last term, we use Sobolev embedding to get
\begin{equation}\label{est:QV}
    \begin{aligned}
        \int_\R|Q_\xi||\phi_{\xi\xi}|^2\,d\xi &\le C\|Q_\xi\|_{L^\infty}\int_\R|\phi_{\xi\xi}|^2\,d\xi \le C\|Q_\xi\|_{L^2}^{1/2}\|Q_{\xi\xi}\|_{L^2}^{1/2}\int_\R|\phi_{\xi\xi}|^2\,d\xi \\
        &\le C\e_1\|\phi_{\xi\xi}\|_{L^2}(\|Q_\xi\|_{L^2}+\|Q_{\xi\xi}\|_{L^2}) \le C\e_1(D_{v_2}+ D_{q_1}+D_{q_2}).
    \end{aligned}
\end{equation}
Thus, we get
\begin{equation*}
    |H_1|\le C\left(\e_1+\ds^2+\dr\e_R\right)\left(D_{v_2} + D_{q_1}+D_{q_2}\right).
\end{equation*}
$\bullet$ \textbf{Estimate of $H_2$}: Applying Young's inequality yields
\begin{equation*}
    \begin{aligned}
        |H_2| &\le C\ds|\sX(t)|\int_\R|v^S_{\xi}||\phi_{\xi\xi}|\,d\xi \le C\ds\left(\ds|\sX(t)|^2 + D_{v_2}\right).
    \end{aligned}
\end{equation*}
Substituting the estimates for $H_1$ and $H_2$ into \eqref{eq:v_xx} yields
\begin{equation}\label{est:phi_xx}
    \frac{d}{dt}\frac{R}{2}\int_\R\frac{\theta^2}{v^2}|\phi_{\xi\xi}|^2\,d\xi \le C\ds^2|\sX(t)|^2+C\left(\e_1+\ds+\dr\e_R\right)\left(D_{v_2}+D_{q_1}+D_{q_2}\right) +\mathcal{K}_1.
\end{equation}
\medskip

\textit{Step 2. Estimates of $\psi_{\x\x}$:} Now, differentiating $\eqref{eq:pertur_sys}_2$ twice with respect to $\xi$, multiplying the result by $\theta\psi_{\xi\xi}$, and integrating with respect to $\xi$, we obtain
\begin{equation}\label{est:u_h2}
    \begin{aligned}
        \frac{d}{dt}\int_\R \frac{\theta|\psi_{\xi\xi}|^2}{2}\,d\xi &= \sX(t)\int_\R \theta u_{\xi\xi\xi}^S\psi_{\xi\xi}\,d\xi +\int_\R\frac{|\psi_{\xi\xi}|^2}{2}\left(\theta_t-\sigma\theta_\xi\right)\,d\xi + \mu\int_\R\left(\frac{u_\xi}{v} -\frac{\tu_\xi}{\tv}\right)_{\xi\xi\xi}\theta\psi_{\xi\xi}\,d\xi \\
        &-\int_\R (\cP_1)_{\xi\xi}\theta\psi_{\xi\xi}\,d\xi \underbrace{- \int_\R\theta(p-\tp)_{\xi\xi\xi}\psi_{\xi\xi}\,d\xi}_{=:\mathcal{K}_2} =: \sum_{i=1}^{4} N_i +\mathcal{K}_2.
    \end{aligned}
\end{equation}
$\bullet$ \textbf{Estimate of $N_1$}:
    By Young's inequality, we have
    \begin{equation*}
        \begin{aligned}
            |N_1| \le C\ds^2(|\sX(t)|^2 + D_{u_2}).
        \end{aligned}
    \end{equation*}
$\bullet$ \textbf{Estimate of $N_2$}: Using $\eqref{eq:t_xi_sys}_3$, we obtain
\begin{equation*}
    \begin{aligned}
        |N_2|&\le C\int_\R|\psi_{\xi\xi}|^2\left|-pu_\xi-q_\xi+\mu\frac{u^2_\xi}{v}\right|\,d\xi \le C\left(\e_1+\ds^2+\dr\e_R\right)D_{u_2} + C\int_\R|Q_\xi||\psi_{\xi\xi}|^2\,d\xi.
    \end{aligned}
\end{equation*}
Estimating the last term as in \eqref{est:QV}, we obtain
\begin{equation*}
    |N_2| \le C\left(\e_1+\ds^2+\dr\e_R\right)\left(D_{u_2}+D_{q_1}+D_{q_2}\right) .
\end{equation*}
    
$\bullet$ \textbf{Estimate of $N_3$}:
    Applying integration by parts, we have
    \begin{equation*}
        N_3 = -\mu\int_\R\left(\frac{u_\xi}{v}-\frac{\tu_\xi}{\tv}\right)_{\xi\xi}\theta_\xi\psi_{\xi\xi}\,d\xi -\mu\int_\R\left(\frac{u_\xi}{v}-\frac{\tu_\xi}{\tv}\right)_{\xi\xi}\theta\psi_{\xi\xi\xi}\,d\xi .
    \end{equation*}
    By Young's inequality, we have
    \begin{equation*}
        \begin{aligned}
            N_3 &= -\mu\int_\R\left(\frac{\psi_\xi}{v} - \tu_\xi \frac{\phi}{v\tv}\right)_{\xi\xi}\left(\theta_\xi\psi_{\xi\xi}+\theta\psi_{\xi\xi\xi}\right)\,d\xi \\
            &= -\mu\int_\R\left(\frac{\psi_{\xi\xi}}{v}-\frac{\psi_\xi v_\xi}{v^2} -\tu_{\xi\xi}\frac{\phi}{v\tv} -\tu_\xi\frac{\phi_\xi}{v\tv} + \tu_\xi\frac{\phi(v_\xi\tv + v\tv_\xi)}{(v\tv)^2}\right)_\xi\left(\theta_\xi\psi_{\xi\xi}+\theta\psi_{\xi\xi\xi}\right)\,d\xi \\
            &\le -\mu\int_\R\frac{\theta|\psi_{\xi\xi\xi}|^2}{v}\,d\xi + C\int_\R \left(|\theta_\xi||\psi_{\xi\xi}|+|\psi_{\xi\xi\xi}|\right)\bigg[||\psi_{\xi\xi}||v_\xi| + |\psi_\xi||v_{\xi\xi}| + |\psi_\xi||v_\xi|^2 \\
            &\qquad + |\tu_{\xi\xi\xi}||\phi| + |\tu_{\xi\xi}||\phi_\xi| + |\tu_{\xi\xi}||\phi|\left(|v_\xi| + |\tv_\xi|\right) + |\tu_\xi||\phi_{\xi\xi}| + |\tu_\xi||\phi_\xi|(|v_\xi|+|\tv_\xi|) \\
            &\qquad + |\tu_\xi||\phi|(|v_{\xi\xi}|+|v_\xi||\tv_\xi|+|\tv_{\xi\xi}|) + |\tu_\xi||\phi|(|v_\xi|+|\tv_\xi|)^2\bigg]\,d\xi + C\int_\R|\theta_\xi||\psi_{\xi\xi}||\psi_{\xi\xi\xi}|\,d\xi \\
            &\le -\mu\int_\R\frac{\theta|\psi_{\xi\xi\xi}|^2}{v}\,d\xi + C(\ds+(\dr\e_R)^{1/2}+\e_1)(D_{u_2}+D_{u_3}+D_{u_1}+\cG^S + \cG^R + D_{v_1} + D_{v_2}).
        \end{aligned}
    \end{equation*}
$\bullet$ \textbf{Estimate of $N_4$}:
    By taking integration by parts and Young's inequality, we have
    \begin{equation*}
        |N_4| \le \int_\R |(\cP_1)_\xi|\left|\theta_\xi\psi_{\xi\xi}+\theta\psi_{\xi\xi\xi}\right|\,d\xi \le \frac{1}{4}D_{u_3} +C\left(\e_1+\ds+\e_R\dr\right)D_{u_2}+ C\|(\cP_1)_{\xi}\|_{L^2}^2.
    \end{equation*}

Thus, substituting the estimates for $N_i$ into \eqref{est:u_h2} yields
\begin{equation}\label{est:psi_xx}
    \begin{aligned}
        \frac{d}{dt}\int_\R \theta\frac{|\psi_{\xi\xi}|^2}{2}\,d\xi + \frac{1}{2} D_{u_3} &\le \mathcal{K}_2+C\ds^2|\sX(t)|^2 + C\|(\cP_1)_{\xi}\|_{L^2}^2 + C(\ds+(\dr\e_R)^{1/2}+\e_1)(\cG^S + \cG^R) \\
        &\quad + C(\ds+(\dr\e_R)^{1/2}+\e_1)(D_{u_2} + D_{u_1} + D_{v_1} + D_{v_2}+D_{q_1}+D_{q_2}).
    \end{aligned}
\end{equation}

\medskip

\textit{Step 3. Estimates for $\vt_{\xi\xi}$ and $Q_{\xi\xi}$:}     Multiplying $\eqref{eq:pertur_sys}_3$ by $\vt_{\xi\xi\xi\xi}$ and integrating with respect to $\xi$, we have
    \begin{equation}\label{eq:h2_1}
        \begin{aligned}
            &\frac{d}{dt}\int_\R\frac{R}{2(\gamma-1)}|\vt_{\xi\xi}|^2\,d\xi -\int_\R Q_{\xi\xi}\vt_{\xi\xi\xi}\,d\xi \\
            &= \underbrace{- \int_\R(pu_\xi -\tp\tu_\xi)_{\xi\xi}\vt_{\xi\xi}\,d\xi}_{=:\mathcal{K}_3} + \frac{R}{\gamma-1}\sX(t)\int_\R\theta^S_\xi\vt_{\xi\xi\xi\xi}\,d\xi + \mu\int_\R\left(\frac{u_\xi^2}{v} - \frac{\tu_\xi^2}{\tv}\right)_{\xi\xi}\vt_{\xi\xi}\,d\xi - \int_\R\cP_2\vt_{\xi\xi\xi\xi}\,d\xi.
        \end{aligned}
    \end{equation}

    Differentiating $\eqref{eq:pertur_sys}_4$ twice with respect to $\xi$, multiplying the result by $\frac{v}{\kappa}Q_{\xi\xi}$, and integrating with respect to $\xi$, we obtain
    \begin{equation}\label{eq:h2_2}
        \begin{aligned}
            &\frac{d}{dt}\int_\R\frac{\tau}{2\kappa}v|Q_{\xi\xi}|^2\,d\xi + \int_\R\frac{v}{\kappa}|Q_{\xi\xi}|^2\,d\xi + \int_\R\vt_{\xi\xi\xi}Q_{\xi\xi}\,d\xi \\
            &= \frac{\tau}{\kappa}\sX(t)\int_\R vq^S_{\xi\xi\xi}Q_{\xi\xi}\,d\xi + \frac{\tau}{2\kappa}\int_\R(v_t-\sigma v_\xi)|Q_{\xi\xi}|^2\,d\xi -\frac{1}{\kappa}\int_\R v(\cP_3)_{\xi\xi}Q_{\xi\xi} \,d\xi \\
            &\quad - \int_\R\left(\tth_\xi\left(\frac{1}{v} - \frac{1}{\tv}\right)\right)_{\xi\xi}vQ_{\xi\xi}\,d\xi + 2\int_\R\frac{1}{v}Q_{\xi\xi}\vt_{\xi\xi}v_\xi\,d\xi - 2\int_\R\frac{1}{v^2}Q_{\xi\xi}\vt_\xi v_\xi^2\,d\xi + \int_\R\frac{1}{v}Q_{\xi\xi}\vt_\xi v_{\xi\xi}\,d\xi.
        \end{aligned}
    \end{equation}

    Summing \eqref{eq:h2_1} and \eqref{eq:h2_2} yields
    \begin{equation}\label{est:th_q_h2}
        \begin{aligned}
            &\frac{d}{dt}\int_\R\left[\frac{R}{2(\gamma-1)}|\vt_{\xi\xi}|^2 + \frac{\tau}{2\kappa}v|Q_{\xi\xi}|^2\right]\,d\xi + \int_\R\frac{v}{\kappa}|Q_{\xi\xi}|^2\,d\xi\\
            &= \mathcal{K}_3 + \sX(t)\int_\R\left[\frac{R}{\gamma-1}\theta^S_{\xi\xi\xi}\vt_{\xi\xi} + \frac{\tau}{\kappa} vq^S_{\xi\xi\xi}Q_{\xi\xi} \right]\,d\xi + \mu\int_\R\left(\frac{u_\xi^2}{v} - \frac{\tu_\xi^2}{\tv}\right)_{\xi\xi}\vt_{\xi\xi}\,d\xi \\
            &\quad + \frac{\tau}{2\kappa}\int_\R(v_t-\sigma v_\xi)|Q_{\xi\xi}|^2\,d\xi -\int_\R\left[(\cP_2)_{\xi\xi}\vt_{\xi\xi} + \frac{v}{\kappa}(\cP_3)_{\xi\xi}Q_{\xi\xi}\right] \,d\xi \\
            &\quad - \int_\R\left(\tth_\xi\left(\frac{1}{v} - \frac{1}{\tv}\right)\right)_{\xi\xi}vQ_{\xi\xi}\,d\xi + 2\int_\R\frac{1}{v}Q_{\xi\xi}\vt_{\xi\xi}v_\xi\,d\xi - 2\int_\R\frac{1}{v^2}Q_{\xi\xi}\vt_\xi v_\xi^2\,d\xi + \int_\R\frac{1}{v}Q_{\xi\xi}\vt_\xi v_{\xi\xi}\,d\xi \\
            &=: \mathcal{K}_3 + \sum_{i=1}^{8}M_i.
        \end{aligned}
    \end{equation}
$\bullet$ \textbf{Estimate of $M_1$}:
    By using the Lemma~\ref{thm:ex} and Young's inequality, we have
    \begin{equation*}
        \begin{aligned}
            |M_1| &\le C|\sX(t)|\int_\R \left(|\theta^S_{\xi\xi\xi}||\vt_{\xi\xi}| + \tau |q^S_{\xi\xi\xi}||Q_{\xi\xi}| \right)\,d\xi \\
            &\le C\ds|\sX(t)|\int_\R \left(|\theta^S_{\xi}||\vt_{\xi\xi}| + \tau |v^S_{\xi}||Q_{\xi\xi}| \right)\,d\xi \le C\ds^3|\sX(t)|^2 + C\ds^2(D_{\theta_2} + D_{q_2}).
        \end{aligned}
    \end{equation*}
$\bullet$ \textbf{Estimate of $M_2$}: 
    From \eqref{est:i3}, we have
    \begin{equation*}
        \begin{aligned}
            \left(\frac{u_\xi^2}{v} - \frac{\tu_\xi^2}{\tv}\right)_{\xi\xi} &= \frac{2u_{\xi\xi}}{v}\psi_{\xi\xi} + \frac{2u_\xi}{v}\psi_{\xi\xi\xi} - \frac{2u_\xi v_\xi}{v^2}\psi_{\xi\xi} + \frac{2\tu_{\xi\xi\xi}}{v}\psi_\xi + \frac{2\tu_{\xi\xi}}{v}\psi_{\xi\xi} - \frac{2\tu_{\xi\xi}v_\xi}{v^2}\psi_\xi \\
            &\quad + 2\tu_{\xi\xi}^2\left(\frac{1}{v} -\frac{1}{\tv}\right) + 2\tu_\xi\tu_{\xi\xi\xi}\left(\frac{1}{v}-\frac{1}{\tv}\right) - 2\tu_\xi\tu_{\xi\xi}\left(\frac{v_\xi}{v^2} - \frac{\tv_\xi}{\tv^2}\right) \\
            &\quad - \frac{2u_\xi u_{\xi\xi}}{v^2}\phi_\xi - \frac{u_\xi^2}{v^2}\phi_{\xi\xi} + \frac{2u_\xi^2 v_\xi}{v^3}\phi_\xi - \frac{\tv_{\xi\xi}}{v^2}(u_\xi + \tu_\xi)\psi_\xi -\frac{\tv_\xi}{v^2}(u_{\xi\xi} + \tu_{\xi\xi})\psi_\xi \\
            &\quad - \frac{\tv_\xi}{v^2}(u_\xi+\tu_\xi)\psi_{\xi\xi} + \frac{2\tv_\xi v_\xi}{v^3}(u_\xi + \tu_\xi)\psi_\xi - 2\tu_\xi\tu_{\xi\xi}\tv_\xi\left(\frac{1}{v^2} - \frac{1}{\tv^2}\right) \\
            &\quad - \tu_\xi^2\tv_{\xi\xi}\left(\frac{1}{v^2} - \frac{1}{\tv^2}\right) - \tu_\xi^2\tv_\xi\left(-\frac{2v_\xi}{v^3} + \frac{2\tv_\xi}{\tv^3}\right).
        \end{aligned}
    \end{equation*}

    Substituting this expansion, we obtain
    \begin{equation*}
        \begin{aligned}
            |M_2| &\le C\int_\R \left|\left(\frac{u_\xi^2}{v} - \frac{\tu_\xi^2}{\tv}\right)_{\xi\xi}\right||\vt_{\xi\xi}|\,d\xi \\
            & \le C\int_\R |\vt_{\xi\xi}|\Big(|u_{\xi\xi}||\psi_{\xi\xi}| + |u_\xi||\psi_{\xi\xi\xi}| + |u_\xi||v_\xi||\psi_{\xi\xi}| + |\tu_{\xi\xi\xi}||\psi_\xi| + |\tu_{\xi\xi}||\psi_{\xi\xi}| + |\tu_{\xi\xi}||v_\xi||\psi_\xi| \\
            &\quad + |\tu_{\xi\xi}|^2|\phi| + |\tu_\xi||\tu_{\xi\xi\xi}||\phi| + |\tu_\xi||\tu_{\xi\xi}|\left(|\tv_\xi||\phi| + |\phi_\xi|\right) + |u_\xi| |u_{\xi\xi}||\phi_\xi| + |u_\xi|^2|\phi_{\xi\xi}| \\
            &\quad + |u_\xi|^2 |v_\xi||\phi_\xi| + |\tv_{\xi\xi}|(|u_\xi| + |\tu_\xi|)|\psi_\xi| + |\tv_\xi|(|u_{\xi\xi}| + |\tu_{\xi\xi}|)|\psi_\xi| + |\tv_\xi|(|u_\xi| + |\tu_\xi|)|\psi_{\xi\xi}| \\
            &\quad + |\tv_\xi||v_\xi|(|u_\xi| + |\tu_\xi|)|\psi_\xi| + |\tu_\xi||\tu_{\xi\xi}||\tv_\xi||\phi| + |\tu_\xi|^2|\tv_{\xi\xi}||\phi| + |\tu_\xi|^2|\tv_\xi|\left(|\phi_\xi| + |\tv_\xi||\phi|\right) \Big)\,d\xi.
        \end{aligned}
    \end{equation*}

    To bound the first term, we use $|u_{\x\x}| \leq |\tu_{\x\x}| + |\psi_{\x\x}|$, H\"older's inequality, interpolation inequality, the a priori assumption, and Young's inequality to have
    \begin{equation*}
        \begin{aligned}
            &\int_\R|\vt_{\xi\xi}||\psi_{\xi\xi}|^2\,d\xi 
            \le \|\vt_{\xi\xi}\|_{L^2}\|\psi_{\xi\xi}\|_{L^4}^2 
            \le C\|\vt_{\xi\xi}\|_{L^2}\|\psi_{\xi\xi}\|_{L^2}^{3/2}\|\psi_{\xi\xi\xi}\|_{L^2}^{1/2} \\
            &\quad \leq C\e_1\|\vt_{\xi\xi}\|_{L^2}\|\psi_{\xi\xi}\|_{L^2}^{1/2}\|\psi_{\xi\xi\xi}\|_{L^2}^{1/2}  \leq C\e_1(D_{u_3} + D_{\theta_2} + D_{u_2}).
        \end{aligned}
    \end{equation*}

    Applying similar arguments to the remaining terms, we conclude
    \begin{equation*}
        \begin{aligned}
            |M_2| &\le C\left(\ds^2 + \dr\e_R + \e_1 \right)(D_{v_1} + D_{u_1} + D_{v_2} + D_{u_2} + D_{\theta_2} + D_{u_3} + \cG^S + \cG^R ).
        \end{aligned}
    \end{equation*}
$\bullet$ \textbf{Estimate of $M_3$}:
    From $\eqref{eq:t_xi_sys}_1$, we have
    \begin{equation*}
        \begin{aligned}
            |M_3| &\le C\tau \int_\R |u_\xi||Q_{\xi\xi}|^2\,d\xi \le C\tau (\ds^2 +\e_R\dr + \e_1)D_{q_2}.
        \end{aligned}
    \end{equation*}
$\bullet$ \textbf{Estimate of $M_4$}:
    By Young's inequality, we have
    \begin{equation*}
        \begin{aligned}
            |M_4| &\le C\ds^{-1/4}\|(\cP_2,\cP_3)_{\xi\xi}\|_{L^2}^2 + \ds^{1/4}(D_{q_2} + D_{\theta_2}).
        \end{aligned}
    \end{equation*}
$\bullet$ \textbf{Estimate of $M_5$}:
    From direct differentiation, we obtain
    \begin{equation*}
        \begin{aligned}
            |M_5| &\le C\int_\R |Q_{\xi\xi}|\Big(|\tth_{\xi\xi\xi}||\phi| + |\tth_{\xi\xi}|\left(|\phi_\xi| + |\phi||v_\xi| + |\phi||\tv_\xi|\right) \\
            &+ |\tth_\xi|\left(|\phi_{\xi\xi}| + |\phi_\xi||v_\xi| + |\phi_\xi||\tv_\xi| + |\phi|(|v_{\xi\xi}|+|v_\xi||\tv_\xi| + |\tv_{\xi\xi}|) +|\phi|(|v_\xi|^2+|v_\xi||\tv_\xi|+|\tv_\xi|^2)\right)\Big)\,d\xi \\
            &\le C(\ds +(\dr\e_R)^{1/2})(\cG^S + \cG^R + D_{q_2} + D_{v_1} + D_{v_2}) .
        \end{aligned}
    \end{equation*}
$\bullet$ \textbf{Estimate of $M_6$, $M_7$, and $M_8$}:
    By Young's inequality, we have
    \begin{equation*}
        \begin{aligned}
            |M_6| &\le C\int_\R |Q_{\xi\xi}||\vt_{\xi\xi}||v_\xi|\,d\xi \le C(\ds^2 +\e_R\dr + \e_1)(D_{q_2} + D_{\theta_2}),\\
            |M_7| &\le C\int_\R |Q_{\xi\xi}||\vt_\xi||v_{\xi}|^2\,d\xi \le C(\ds^2 + \e_R\dr + \e_1)^2(D_{q_2} + D_{\theta_1}),\\
            |M_8| &\le C\int_\R |Q_{\xi\xi}||\vt_\xi||v_{\xi\xi}|\,d\xi \le C(\ds^2 + \e_R\dr)(D_{q_2} + D_{\theta_1}) + C\e_1(D_{q_2} + D_{v_2}).
        \end{aligned}
    \end{equation*}

Thus, substituting the estimates for $M_i$ into \eqref{est:th_q_h2} yields
    \begin{equation}\label{est:thq_xx}
        \begin{aligned}
            &\frac{d}{dt}\int_\R\left[\frac{R}{2(\gamma-1)}|\vt_{\xi\xi}|^2 + \frac{\tau}{2\kappa}v|Q_{\xi\xi}|^2\right]\,d\xi + \frac{1}{2} D_{q_2} \\
            &\quad\le \mathcal{K}_3 + C\ds^2|\sX(t)|^2 + C\ds^{-1/4}\|(\cP_2,\cP_3)_{\xi\xi}\|_{L^2}^2 \\
            &\qquad + C\left(\e_1 + \ds^{1/4} + (\e_R\dr)^{1/2}\right)(D_{\theta_1} +D_{\theta_2} + D_{u_1} + D_{v_1} + D_{u_2} + D_{v_2} +D_{u_3}+ \cG^S + \cG^R) .
        \end{aligned}
    \end{equation}

\medskip
\textit{Step 4. Conclusion:} Combining Step 1 - Step 3, especially estimates \eqref{est:phi_xx}, \eqref{est:psi_xx}, and \eqref{est:thq_xx}, together with 
\[
\mathcal{K} := \mathcal{K}_1 + \mathcal{K}_2 + \mathcal{K}_3,
\]
we have 
\begin{equation*}
\begin{aligned}
    &\frac{d}{dt}\int_\R \left(R\frac{\th^2}{2v^2}|\phi_{\x\x}|^2 + \frac{\th}{2}|\psi_{\x\x}|^2 + \frac{R}{2(\gamma-1)}|\vt_{\x\x}|^2 + \frac{\tau}{2\kappa}v|Q_{\x\x}|^2 \right)\,d\x + \frac{1}{4}\left(D_{q_2} + D_{u_3}\right) \\
    &\le \mathcal{K} + C\ds^2|\sX(t)|^2 + C\|(\cP_1)_{\xi}\|_{L^2}^2 + C\ds^{-1/4}\|(\cP_2,\cP_3)_{\xi\xi}\|_{L^2}^2 \\
    &\quad + C\left(\e_1 + \ds^{1/4} + (\e_R\dr)^{1/2}\right)(D_{\theta_1} +D_{\theta_2} + D_{u_1} + D_{v_1} + D_{u_2} + D_{v_2} +D_{q_1} + \cG^S + \cG^R) .
\end{aligned}
\end{equation*}
Integrating the above inequality on $[0,t]$ for any $0\leq t \leq T$, and using Lemma~\ref{lem:cP_i}, we obtain the desired estimates in Lemma~\ref{lem:vutq_2}.

\end{proof}

\begin{lemma}\label{lem:estK}
Under the hypothesis of Proposition~\ref{prop:apri}, there exists a positive constant $C$ such that for all $t \in [0,T]$,
\[
|\mathcal{K}| \leq  C(\e_1 + \delta_S + (\e_R \delta_R))(\cG^R + \cG^S + D_{v_1} + D_{u_1} + D_{\th_1} + D_{v_2} + D_{u_2} + D_{\th_2}),
\]
where $\mathcal{K}$ is defined by 
\[
\mathcal{K}:= \int_\R R\frac{\th^2}{v^2}\phi_{\x\x}\psi_{\x\x\x}\,d\x - \int_\R \theta \psi_{\x\x} (p-\tp)_{\x\x\x}\,d\x - \int_\R (p u_\x - \tp \tu_\x)_{\x\x} \vt_{\x\x}\,d\x.
\]
\end{lemma}
\begin{proof}
    The proof is similar to that of Lemma~\ref{lem:estJ}. Using the identity
    \[
    p_{\x\x\x} =\frac{R}{v}\theta_{\x\x\x}-\frac{R\theta}{v^2}v_{\x\x\x}-\frac{3R}{v^2}(v_\x\theta_{\x\x}+\theta_\x v_{\x\x})+\frac{6R}{v^3}\theta_\x v_\x^2+\frac{6R\theta}{v^3}v_\x v_{\x\x}-\frac{6R\theta}{v^4}v_\x^3,
    \]
    we obtain the following identities: 
    \begin{equation}\label{id:p3rd}
    \begin{aligned}
        &(p-\tp)_{\x\x\x} = \frac{R}{v}\vt_{\x\x\x} - \frac{R\th}{v^2}\phi_{\x\x\x} + \mathcal{H},\\
        &(pu_\x - \tp \tu_\x)_{\x\x} = p \psi_{\x\x\x} + 2p_\x \psi_{\x\x} + p_{\x\x} \psi_\x + ((p-\tp)\tu_\x)_{\x\x},
    \end{aligned}
    \end{equation}
    where $\mathcal{H}$ is defined by 
    \begin{equation}\label{def:H}
    \begin{aligned}
        \mathcal{H} &:= R\left(\frac{1}{v} - \frac{1}{\tv}\right)\tth_{\x\x\x} - R\left(\frac{\th}{v^2} - \frac{\tth}{\tv^2}\right)\tv_{\x\x\x} - \frac{3R}{v^2}(v_\x \vt_{\x\x} + \th_\x \phi_{\x\x} + \phi_\x \tth_{\x\x} + \vt_{\x}\tv_{\x\x})\\
        &\quad -3R\left(\frac{1}{v^2} - \frac{1}{\tv^2}\right)(\tv_{\x}\tth_{\x\x} + \tth_{\x}\tv_{\x\x}) + \frac{6R}{v^3}(\vt_{\x}v_\x^2 + \tth_{\x}(v_\x + \tv_{\x})\phi_{\x})\\
        &\quad + 6R\left(\frac{1}{v^3} - \frac{1}{\tv^3}\right)\tth_{\x} \tv_\x^2 + \frac{6R\th}{v^3}(v_\x \phi_{\x\x} + \phi_{\x}\tv_{\x\x}) + 6R\left(\frac{\th}{v^3} - \frac{\tth}{\tv^3} \right)\tv_{\x}\tv_{\x\x}\\
        &\quad -\frac{6R\th}{v^4}(v_\x^2 + v_\x\tv_\x + \tv_\x^2)\phi_\x - 6R \left(\frac{\th}{v^4} - \frac{\tth}{\tv^4}\right)\tv_\x^3.
    \end{aligned}
    \end{equation}
    Note that
    \[
    \begin{aligned}
    |\mathcal{H}| &\leq C|(\phi,\vt)||(\tth_{\x\x\x},\tv_{\x\x\x},\tv_{\x}\tth_{\x\x},\tv_{\x\x}\tth_{\x},\tv_{\x}^2\tth_{\x},\tv_{\x}\tv_{\x\x},\tv_{\x}^3)|\\
    &\quad+ C|(\phi_\x,\vt_\x)||(\tth_{\x\x},\tv_{\x\x},v_\x^2,v_\x,\tv_\x,\tv_{\x\x}, v_\x \tv_\x, \tv_{\x}^2)|+ C|(\phi_{\x\x},\vt_{\x\x})||(v_\x,\th_\x)|.
    \end{aligned}
    \]
    Substituting \eqref{id:p3rd} into $\mathcal{K}$, and using integration by parts, we obtain
    \[
    \begin{aligned}
        \mathcal{K} &= \int_\R \frac{R \th^2}{v^2}\big(\phi_{\x\x}\psi_{\x\x\x} + \phi_{\x\x\x}\psi_{\x\x}\big)\,d\x - \int_\R p\big(\psi_{\x\x}\vt_{\x\x\x} + \psi_{\x\x\x}\vt_{\x\x} \big)\,d\x - \int_\R \theta \psi_{\x\x}\mathcal{H}\,d\x \\
        & \quad - \int_\R \big(2p_\x \psi_{\x\x} + p_{\x\x}\psi_\x + ((p-\tp)\tu_\x)_{\x\x} \big)\vt_{\x\x}\,d\x\\
        &= -\int_\R \left(\frac{R\th^2}{v^2}\right)_\x \phi_{\x\x}\psi_{\x\x}\,d\x - \int_\R p_\x \psi_{\x\x}\vt_{\x\x}\,d\x - \int_\R \theta \psi_{\x\x}\mathcal{H}\,d\x - \int_\R p_{\x\x}\psi_{\x}\vt_{\x\x}\,d\x\\
        &\quad - \int_\R ((p-\tp)\tu_\x)_{\x\x} \big)\vt_{\x\x}\,d\x =: \mathbf{K}_1 +\mathbf{K}_2 +\mathbf{K}_3 + \mathbf{K}_4 + \mathbf{K}_5.
    \end{aligned}  
    \]
    For $\mathbf{K}_1$ and $\mathbf{K}_2$, we use
    \[
    |(v,\th)_\x| \leq |(\phi,\vt)_\x| + |(\tv,\tth)_\x| \leq C(\e_1 + \delta_S + (\e_R \delta_R)),
    \]
    to have 
    \[
    |\mathbf{K}_1| + |\mathbf{K}_2| \leq C\int_\R |(v,\th)_\x||\psi_{\x\x}|(|\phi_{\x\x}| + |\vt_{\x\x}|) \leq C(\e_1 + \delta_S + (\e_R \delta_R))(D_{v_2} + D_{u_2} + D_{\th_2}).
    \]
    For $\mathbf{K}_3$, it follows from \eqref{def:H}, the a priori assumption that 
    \[
    |\mathbf{K}_3| \leq C(\e_1 + \delta_S + (\e_R \delta_R))(\cG^R + \cG^S + D_{v_1} + D_{\th_1} + D_{v_2} + D_{u_2} + D_{\th_2}).
    \]
    For $\mathbf{K}_4$, using 
    \[
    |p_{\x\x}| \leq C|(\th_{\x\x},\th_\x v_\x, v_\x^2, v_{\x\x})| \leq C|(\phi_{\x\x},\vt_{\x\x})| + C(\e_1 + \delta_S +  (\e_R \delta_R)),
    \]
    together with $|\psi_\x|\leq C\e_1$, we obtain
    \[
    \begin{aligned}
      |\mathbf{K}_4| &\leq C\int_\R  |(\phi_{\x\x},\vt_{\x\x})||\psi_{\x}||\vt_{\x\x}|\,d\x + C(\e_1 + \delta_S +  (\e_R \delta_R))\int_\R |\psi_{\x}||\vt_{\x\x}|\,d\x\\
      &\leq C(\e_1 + \delta_S +  (\e_R \delta_R))\big(D_{u_1} + D_{v_2} + D_{\th_2}\big).
    \end{aligned}
    \]
    Next, observe that
    \[
     |\mathbf{K}_5| \leq C\int_\R |\vt_{\x\x}|(p-\tp)||\tu_{\x\x\x}|\,d\x + C\int_\R |\vt_{\x\x}|(p-\tp)_\x||\tu_{\x\x}|\,d\x+ C\int_\R |\vt_{\x\x}|(p-\tp)_{\x\x}||\tu_{\x}|\,d\x.
    \]
    Using \eqref{eq:p_xi}, we have 
    \[
    \int_\R |\vt_{\x\x}|(p-\tp)||\tu_{\x\x\x}|\,d\x + \int_\R |\vt_{\x\x}|(p-\tp)_\x||\tu_{\x\x}|\,d\x \leq C(\delta_S + (\e_R \delta_R))(\cG^R + \cG^S + D_{v_1} + D_{\th_1} + D_{\th_2}).
    \]
    Similarly, using 
    \[
    |(p-\tp)_{\x\x}| \leq C|(\phi,\vt)||(\tv_{\x\x},\tth_{\x\x},\tv_{\x}\tth_\x,\tv_\x^2)| + C|(\phi_\x,\vt_\x)|(|\phi_\x| + |(\tv_\x,\tth_\x)|) + C|(\phi_{\x\x},\vt_{\x\x})|,
    \]
    we obtain
    \[
    \int_\R |\vt_{\x\x}|(p-\tp)_{\x\x}||\tu_{\x}|\,d\x \leq C(\e_1 + \delta_S + (\e_R \delta_R))(\cG^R + \cG^S + D_{v_1} + D_{\th_1} + D_{v_2} + D_{\th_2}).
    \]
    Therefore,
    \[
    |\mathbf{K}_5| \leq C(\e_1 + \delta_S + (\e_R \delta_R))(\cG^R + \cG^S + D_{v_1} + D_{\th_1} + D_{v_2} + D_{\th_2}).
    \]
    Combining all these estimates, we obtain the desired estimates in Lemma~\ref{lem:estK}.
\end{proof}

\begin{lemma}\label{lem:qth_2}
     Under the hypotheses of Proposition~\ref{prop:apri}, there exist positive constants $C$ and $C_4$ such that for all $t\in[0,T]$,
 \begin{equation*}
\begin{aligned}
-\tau\|\vt_{\xi\xi}\|_{L^2}^2 + \frac12\int_0^t D_{\theta_2}\,ds
&\le \|\sqrt{\tau}Q_\xi\|_{L^2}^2+C\|(\sqrt{\tau}Q_{0\xi},\vt_{0\xi\xi})\|_{L^2}^2\\
&\quad+C\ds^2\int_0^t|\sX(s)|^2\,ds+C\ds^{3/4} +C_4\tau\int_0^t(D_{q_2}+D_{u_2})\,ds+C_4\int_0^t D_{q_1}\,ds\\
&\quad+C(\delta_0^{1/4}+\e_1)\int_0^t(D_{\theta_1}+D_{u_1}+D_{v_1}+\cG^S+\cG^R)\,ds.
\end{aligned}
\end{equation*}
\end{lemma}
\begin{proof}
Now, differentiating equation $\eqref{eq:pertur_sys}_4$ with respect to $\xi$, multiplying the result by $\vt_{\xi\xi}$, and integrating with respect to $\xi$ yields
\begin{equation}\label{eq:qth_1}
    \begin{aligned}
        &\frac{d}{dt}\int_\R \tau Q_\xi \vt_{\xi\xi}\,d\xi +\kappa\int_\R\frac{|\vt_{\xi\xi}|^2}{v}\,d\xi \\
        &= \tau\int_\R(\vt_t -\sigma\vt_\xi)_{\xi\xi}Q_\xi\,d\xi + \tau\sX(t)\int_\R q^S_{\xi\xi}\vt_{\xi\xi}\,d\xi -\int_\R Q_\xi\vt_{\xi\xi}\,d\xi \\
        &\quad +\kappa\int_\R \vt_{\xi\xi}\left(\frac{v_\xi\vt_\xi}{v^2} +\frac{\tth_{\xi\xi}\phi}{v\tv} + \frac{\tth_\xi\phi_\xi}{v\tv} - \frac{v_\xi\tv + v\tv_\xi}{(v\tv)^2}\tth_\xi\phi\right)\,d\xi -\int_\R (\cP_3)_\xi\vt_{\xi\xi}\,d\xi =:\sum_{i=1}^{5}Z_i.
    \end{aligned}
\end{equation}

$\bullet$ \textbf{Estimate of $Z_1$}: Substituting $\eqref{eq:pertur_sys}_3$ into $Z_1$ and integrating by parts gives
    \begin{equation*}
        \begin{aligned}
            |Z_1| &= \left|\tau\int_\R \frac{\gamma-1}{R}\left(\frac{R}{\gamma-1}\sX(t)\theta^S_\xi - (pu_\xi-\tp\tu_\xi) - Q_\xi + \mu\left(\frac{u_\xi^2}{v} - \frac{\tu_\xi^2}{\tv}\right) - \cP_2 \right)_{\xi\xi}Q_\xi\,d\xi\right| \\
            &\le C\tau \left[|\sX(t)|\int_\R|\theta^S_{\xi\xi\xi}Q_\xi|\,d\xi + \int_\R |(pu_\xi-\tp\tu_\xi)_{\xi}Q_{\xi\xi}|\,d\xi + \int_\R\left|\left(\frac{u_\xi^2}{v} -\frac{\tu_\xi^2}{\tv}\right)_{\xi}Q_{\xi\xi}\right|\,d\xi \right] \\
            &\quad + C\tau\left[\int_\R|(\cP_2)_{\xi\xi}Q_\xi|\,d\xi + \int_\R |Q_{\xi\xi}|^2\,d\xi\right] \\
            &\le C\tau D_{q_2} + C\ds^2|\sX(t)|^2 + C\tau\ds^{1/4}D_{q_1} + C\tau\ds^{-1/4}\|(\cP_2)_{\xi\xi}\|_{L^2}^2 \\
            &\quad + C\tau\int_\R|(pu_\xi -\tp\tu_\xi)_{\xi}||Q_{\xi\xi}|\,d\xi + C\tau\int_\R\left|\left(\frac{u_\xi^2}{v} - \frac{\tu_\xi^2}{\tv}\right)_{\xi}\right||Q_{\xi\xi}|\,d\xi.
        \end{aligned}
    \end{equation*}

    Now, we estimate the last two terms on the right-hand side.

    Using the estimate \eqref{est:pu_xi}, we have
\begin{equation*}
    \begin{aligned}
        &\int_\R |(pu_\xi - \tp\tu_\xi)_{\xi}||Q_{\xi\xi}|\,d\xi \\
        &\le C\e_1\int_\R |Q_{\xi\xi}|\left(|\psi_\xi| +  |(\tv,\tth)_\x||(\phi,\vt)| + |\psi_{\xi\xi}|\right)\,d\xi + C\int_\R|\tu_{\xi\xi}||(\phi,\vt)||Q_{\xi\xi}|\,d\xi \\
        &\quad + C(\ds^2 + \dr\e_R)\int_\R|Q_{\xi\xi}|\left(|(\phi,\vt)_\x| + |(\tv,\tth)_\x||(\phi,\vt)| + |\psi_\xi|\right)\,d\xi + C\int_\R|\psi_{\xi\xi}||Q_{\xi\xi}|\,d\xi \\
        &\leq C\big(\e_1 + \ds^2 + (\dr\e_R)^{1/2}\big) \big(D_{\theta_1} + D_{u_1} + D_{v_1} + \cG^S + \cG^R \big) + C D_{q_2} + CD_{u_2}.
    \end{aligned}
\end{equation*}
    
    Following the arguments in the estimate of $I_2$, we obtain
    \[
    \int_\R\left|\left(\frac{u_\xi^2}{v} - \frac{\tu_\xi^2}{\tv}\right)_\xi\right||Q_{\xi\xi}|\,d\xi \leq  C(\ds^2 + \dr\e_R + \e_1)(D_{u_1}+D_{u_2}+D_{v_1} + D_{q_2}+\cG^S +\cG^R).
    \]

   Thus, we have 
    \begin{equation*}
        \begin{aligned}
            |Z_1| &\le C\ds^2|\sX(t)|^2 + C\tau\ds^{-1/4}\|(\cP_2)_{\xi\xi}\|_{L^2}^2 + C\tau (D_{q_2} + D_{q_1} + D_{u_2} ) \\
            &\quad + C\tau(\ds^2 + (\dr\e_R)^{1/2} + \e_1)(\cG^S + \cG^R  + D_{u_1} + D_{\theta_1} + D_{v_1}).
        \end{aligned}
    \end{equation*}
$\bullet$ \textbf{Estimates of $Z_2$ and $Z_3$}:
    Applying Young's inequality yields
    \begin{equation*}
        \begin{aligned}
            |Z_2| &\le C\tau\ds D_{\theta_2} + C\ds^2|\sX(t)|^2,\\
            |Z_3| &\le \int_\R |Q_\xi||\vt_{\xi\xi}|\,d\xi \le \frac{1}{100}D_{\theta_2} + C D_{q_1}.
        \end{aligned}
    \end{equation*}
$\bullet$ \textbf{Estimate of $Z_4$}: The term $Z_4$ can be estimated directly as 
    \begin{equation*}
        \begin{aligned}
            |Z_4| &\le C\int_\R |\vt_{\xi\xi}|\left(|v_\xi||\vt_\xi| + |\tth_{\xi\xi}||\phi| + |\tth_\xi||\phi_\xi| + (|v_\xi| + |\tv_\xi|)|\tth_\xi||\phi|\right)\,d\xi \\
            &\le C(\ds + (\dr\e_R)^{1/2} + \e_1)(D_{\theta_1} + D_{\theta_2} + D_{v_1} + \cG^S + \cG^R).
        \end{aligned}
    \end{equation*}
    
$\bullet$ \textbf{Estimate of $Z_5$}: Using integration by parts and Young's inequality, we obtain
    \begin{equation*}
        \begin{aligned}
            |Z_5| &\le C\ds^{-\frac{1}{4}}\|(\cP_3)_{\xi\xi}\|_{L^2}^2 + C\ds^{1/4}D_{\theta_1}.
        \end{aligned}
    \end{equation*}

Thus, substituting the estimates for $Z_i$ into \eqref{eq:qth_1} yields
\begin{equation*}
    \begin{aligned}
        \frac{d}{dt}\int_\R \tau Q_\xi \vt_{\xi\xi}\,d\xi + \frac{1}{2}D_{\theta_2}
        & \le C\ds^2|\sX(t)|^2 + C\ds^{-\frac{1}{4}}\left(\tau\|(\cP_2)_{\xi\xi}\|_{L^2}^2+\|(\cP_3)_{\xi\xi}\|_{L^2}^2\right) + C_4\tau (D_{q_2} + D_{u_2}) \\
        &\quad + C_4 D_{q_1} + C(\delta_0^{1/4} + \e_1)(D_{\theta_1} + D_{u_1} + D_{v_1} + \cG^S + \cG^R )
    \end{aligned}
\end{equation*}
for some positive constant $C_4$.
Integrating the above equation over $[0,t]$ for all $0<t<T$, 
and using Young's inequality
\begin{equation*}
        \begin{aligned}
            \int_\R \tau Q_\xi\vt_{\xi\xi}\,d\xi \ge - \|\sqrt{\tau} Q_\xi\|_{L^2}^2 - \tau\|\vt_{\xi\xi}\|_{L^2}^2,
        \end{aligned}
    \end{equation*}
we get the desired estimate.

\end{proof}
\begin{lemma}\label{lem:phi_2}
    Under the hypotheses of Proposition~\ref{prop:apri}, there exist positive constants $C$ and $C_5$ such that for all $t \in [0,T]$,
    \begin{equation*}
    \begin{aligned}
        \|\phi_{\xi\xi}\|_{L^2}^2 + \int_0^t D_{v_2}\,ds 
        &\le C\|(\psi_{0\xi},\phi_{0\xi\xi})\|_{L^2}^2 + C\ds^2\int_0^t|\sX(s)|^2\,ds + C_5\left(\int_0^t (D_{u_2} + D_{\theta_2})\,ds +\|\psi_\xi\|_{L^2}^2\right) \\
        &\quad + C(\delta_0^{1/4} + \e_1)\int_0^t( D_{u_1} + D_{v_1} + D_{\theta_1} + \cG^S + \cG^R)\,ds + C\delta_0.
    \end{aligned}
\end{equation*}
\end{lemma}


\begin{proof}
Differentiating $\eqref{eq:pertur_sys}_1$ twice with respect to $\xi$, multiplying the result by $\mu\phi_{\xi\xi}$, and integrating with respect to $\xi$, we obtain
\begin{equation}\label{est:phi_h2_1}
    \begin{aligned}
        \mu\frac{d}{dt}\int_\R\frac{|\phi_{\xi\xi}|^2}{2}\,d\xi -\mu\int_\R\phi_{\xi\xi}\psi_{\xi\xi\xi}\,d\xi = \mu\int_\R\sX(t)v_{\xi\xi\xi}^S\phi_{\xi\xi}\,d\xi.
    \end{aligned}
\end{equation}

Now, differentiating $\eqref{eq:pertur_sys}_2$ with respect to $\xi$, multiplying the result by $-v\phi_{\xi\xi}$, and integrating with respect to $\xi$, we obtain
\begin{equation}\label{est:phi_h2_2}
    \begin{aligned}
        &-\frac{d}{dt}\int_\R v\phi_{\xi\xi}\psi_\xi\,d\xi + \int_\R (v_t-\sigma v_\xi)\phi_{\xi\xi}\psi_\xi\,d\xi +\int_\R v(\phi_t- \sigma \phi_\xi)_{\xi\xi}\psi_\xi\,d\xi \\
        & = -\sX(t) \int_\R vu_{\xi\xi}^S\phi_{\xi\xi}\,d\xi + \int_\R v(p-\tp)_{\xi\xi}\phi_{\xi\xi}\,d\xi -\mu\int_\R v\phi_{\xi\xi}\left(\frac{u_\xi}{v} - \frac{\tu_\xi}{\tv}\right)_{\xi\xi}\,d\xi + \int_\R v\phi_{\xi\xi}(\cP_1)_\xi\,d\xi.
    \end{aligned}
\end{equation}

Adding \eqref{est:phi_h2_1} and \eqref{est:phi_h2_2} yields
\begin{equation}\label{est:phi_h2}
    \begin{aligned}
        &\frac{d}{dt}\int_\R\left(\mu\frac{|\phi_{\xi\xi}|^2}{2} - v\phi_{\xi\xi}\psi_{\xi}\right)\,d\xi \\
        & = \sX(t)\int_\R(\mu v_{\xi\xi\xi}^S\phi_{\xi\xi} - vu_{\xi\xi}^S\phi_{\xi\xi})\,d\xi - \int_\R(v_t-\sigma v_{\xi})\phi_{\xi\xi}\psi_\xi\,d\xi - \int_\R v(\phi_t -\sigma \phi_\xi)_{\xi\xi}\psi_\xi\,d\xi \\
        & \quad + \int_\R v(p-\tp)_{\xi\xi}\phi_{\xi\xi}\,d\xi + \int_\R v\phi_{\xi\xi}(\cP_1)_{\xi}\,d\xi + \left(\mu\int_\R\phi_{\xi\xi}\psi_{\xi\xi\xi}\,d\xi - \mu\int_\R v\phi_{\xi\xi}\left(\frac{u_\xi}{v} - \frac{\tu_\xi}{\tv}\right)_{\xi\xi}\,d\xi\right) \\
        &= : \sum_{i=1}^{6} W_i.
    \end{aligned}
\end{equation}
$\bullet$ \textbf{Estimate of $W_1$}:
    Applying the Young's inequality yields
    \begin{equation*}
        \begin{aligned}
            |W_1| &\le C|\sX(t)|\int_\R\left(|v_{\xi\xi\xi}^S||\phi_{\xi\xi}| + |u^S_{\xi\xi}||\phi_{\xi\xi}|\right)\,d\xi \le C\ds^2|\sX(t)|^2 + C\ds D_{v_2}.
        \end{aligned}
    \end{equation*}
$\bullet$ \textbf{Estimate of $W_2$}:
    By using the equation $\eqref{eq:t_xi_sys}_1$ and Young's inequality, we have
    \begin{equation*}
        \begin{aligned}
            |W_2| &= \left|\int_\R u_\xi\phi_{\xi\xi}\psi_\xi\,d\xi\right| \le C(\ds^2 +\dr\e_R + \e_1)(D_{v_2} + D_{u_1}).
        \end{aligned}
    \end{equation*}
$\bullet$ \textbf{Estimate of $W_3$}:
    Using the equation $\eqref{eq:pertur_sys}_1$ and taking integration by parts, we have
    \begin{equation*}
        \begin{aligned}
            |W_3| &= \left|\int_\R \left(\sX(t)v_\xi^S + \psi_\xi\right)_{\xi}(v\psi_\xi)_{\xi}\,d\xi\right| \le \int_\R \left|\sX(t)v^S_{\xi\xi} + \psi_{\xi\xi}\right||v_\xi\psi_\xi + v\psi_{\xi\xi}|\,d\xi \\
            &\le C\ds^2|\sX(t)|^2 + C(\ds^2 +\dr\e_R + \e_1)(D_{u_2} + D_{u_1}) + CD_{u_2}.
        \end{aligned}
    \end{equation*}
$\bullet$ \textbf{Estimate of $W_4$}:
Note that differentiating \eqref{eq:p_xi} with respect to $\xi$ yields
\begin{equation}\label{eq:p_xixi}
    \begin{aligned}
        (p-\tp)_{\xi\xi} 
        & = \frac{R\vt_{\xi\xi}}{v} - \frac{R\vt_\xi v_\xi}{v^2} + R\tth_{\xi\xi}\left(\frac{1}{v} - \frac{1}{\tv}\right) - \frac{R\tth_\xi\phi_\xi}{v^2} - 2R\tth_\xi\tv_\xi\left(\frac{1}{v^2} - \frac{1}{\tv^2}\right) \\
        &\quad -\frac{R\theta_\xi \phi_\xi}{v^2} - \frac{R\theta\phi_{\xi\xi}}{v^2} - \frac{R\tv_{\xi\xi}\vt}{v^2} - \frac{R\tv_\xi\vt_\xi}{v^2} - R\tth\tv_{\xi\xi}\left(\frac{1}{v^2}-\frac{1}{\tv^2}\right) \\
        &\quad + \frac{2R}{v^3}\left(v_\xi\theta\phi_\xi + \tv_\xi\vt v_\xi + \tth\tv_\xi\phi_\xi \right) + 2R\tth(\tv_\xi)^2\left(\frac{1}{v^3} - \frac{1}{\tv^3}\right).
    \end{aligned}
\end{equation}
    
    By using the estimate \eqref{eq:p_xixi}, we have
    \begin{equation*}
        \begin{aligned}
            W_4 
            &\le -\int_\R\frac{R\theta}{v}|\phi_{\xi\xi}|^2\,d\xi + C\int_\R|\phi_{\xi\xi}|\Bigg(|\vt_{\xi\xi}| + |\vt_\xi|| v_\xi| + |\tth_{\xi\xi}||\phi| +|\tth_\xi||\phi_\xi| +|\tth_\xi||\tv_\xi||\phi| \\
            &\quad + |\theta_\xi| |\phi_\xi| + |\tv_{\xi\xi}||\vt| + |\tv_\xi||\vt_\xi| + |\tv_{\xi\xi}||\phi| + |v_\xi||\phi_\xi| + |\tv_\xi||\vt| |v_\xi| + |\tv_\xi||\phi_\xi| + |\tv_\xi|^2|\phi|\Bigg)\,d\xi \\
            &\le -\frac{1}{2}D_{v_2} + CD_{\theta_2} + C(\ds + (\dr\e_R)^{1/2} + \e_1)(D_{\theta_1} + \cG^S + \cG^R + D_{v_1}).
        \end{aligned}
    \end{equation*}
$\bullet$ \textbf{Estimate of $W_5$}:
    Applying Young's inequality yields
    \begin{equation*}
        \begin{aligned}
            |W_5| &\le \frac{1}{8}D_{v_2} + C\|(\cP_1)_\xi\|_{L^2}^2.
        \end{aligned}
    \end{equation*}
$\bullet$ \textbf{Estimate of $W_6$}:
    Similarly, by Young's inequality, we have
    \begin{equation*}
        \begin{aligned}
            |W_6| 
            &= \left|\mu\int_\R\phi_{\xi\xi}\psi_{\xi\xi\xi}\,d\xi - \mu\int_\R v\phi_{\xi\xi}\left(\frac{\psi_{\xi\xi}}{v} - \frac{\psi_\xi v_\xi}{v^2} - \tu_{\xi\xi}\frac{\phi}{v\tv} - \tu_\xi\frac{\phi_\xi}{v\tv} + \tu_\xi\frac{\phi(v_\xi\tv + v\tv_\xi)}{(v\tv)^2}\right)_\xi\,d\xi\right| \\
            &\le C\int_\R|\phi_{\xi\xi}|\bigg(|\psi_{\xi\xi}||v_\xi| + |\psi_\xi||v_{\xi\xi}| + |\psi_\xi||v_\xi|^2 + |\tu_{\xi\xi\xi}||\phi| + |\tu_{\xi\xi}||\phi_\xi| + |\tu_{\xi\xi}||\phi|(|v_\xi| + |\tv_\xi|) \\
            &\qquad + |\tu_\xi||\phi_{\xi\xi}| + |\tu_\xi||\phi_\xi|(|v_\xi| + |\tv_\xi|) + |\tu_\xi||\phi|(|v_{\xi\xi}|+|v_\xi||\tv_\xi| + |\tv_{\xi\xi}|) + |\tu_\xi||\phi|(|v_\xi|+|\tv_\xi|)^2\bigg)\,d\xi \\
            &\le C(\ds + (\dr\e_R)^{1/2} + \e_1)(D_{v_2} + D_{u_2} + D_{u_1} + D_{v_1} + \cG^S + \cG^R).
        \end{aligned}
    \end{equation*}

Therefore, using \eqref{est:phi_h2} and all estimates for $W_i$, we have
\begin{equation*}
    \begin{aligned}
        \frac{d}{dt}\int_\R\left(\mu\frac{|\phi_{\xi\xi}|^2}{2} - v\phi_{\xi\xi}\psi_{\xi}\right)\,d\xi + \frac{1}{4}D_{v_2} &\le C\ds^2|\sX(t)|^2 + C(D_{u_2} + D_{\theta_2}) + C\|(\cP_1)_\xi\|_{L^2}^2 \\
        &\quad + C(\ds + (\dr\e_R)^{\frac{1}{2}} + \e_1)( D_{u_1} + D_{v_1} + D_{\theta_1} + \cG^S + \cG^R).
    \end{aligned}
\end{equation*}

Integrating the above equation over $[0,t]$, we have
\begin{equation*}
    \begin{aligned}
        &\int_\R \frac{\mu}{2}|\phi_{\xi\xi}|^2 \,d\xi + \frac{1}{4}\int_{0}^{t} D_{v_2}\,ds \\
        &\le C\|\phi_{0\xi\xi}\|_{L^2}^2 + \int_\R v\phi_{\xi\xi}\psi_{\xi} \,d\xi - \int_\R v_0\phi_{0\xi\xi}\psi_{0\xi} \,d\xi + C\ds^2\int_0^t|\sX(s)|^2\,ds + C\int_0^t (D_{u_2} + D_{\theta_2})\,ds \\
        &\quad + C(\ds + (\dr\e_R)^{1/2} + \e_1)\int_0^t( D_{u_1} + D_{v_1} + D_{\theta_1} + \cG^S + \cG^R)\,ds+ C\int_0^t\|(\cP_1)_\xi\|_{L^2}^2\,ds .
    \end{aligned}
\end{equation*}

In addition, using
\begin{equation*}
    \begin{aligned}
        \int_\R v\phi_{\xi\xi}\psi_\xi\,d\xi - \int_\R v_0\phi_{0\xi\xi}\psi_{0\xi}\,d\xi &\le C\left(\|\psi_\xi\|_{L^2}\|\phi_{\xi\xi}\|_{L^2} + \|\psi_{0\xi}\|_{L^2}\|\phi_{0\xi\xi}\|_{L^2}\right) \\
        &\le \frac{\mu}{4}\|\phi_{\xi\xi}\|_{L^2}^2 + C\|\psi_\xi\|_{L^2}^2 + C\|(\psi_{0\xi},\phi_{0\xi\xi})\|_{L^2}^2,
    \end{aligned}
\end{equation*}

and Lemma~\ref{lem:cP_i}, we can get
\begin{equation*}
    \begin{aligned}
        \|\phi_{\xi\xi}\|_{L^2}^2 + \int_0^t D_{v_2}\,ds 
        &\le C\|\psi_\xi\|_{L^2}^2 + C\|(\psi_{0\xi},\phi_{0\xi\xi})\|_{L^2}^2 + C\ds^2\int_0^t|\sX(s)|^2\,ds + C_5\int_0^t (D_{u_2} + D_{\theta_2})\,ds \\
        &\quad + C(\delta_0^{1/4} + \e_1)\int_0^t( D_{u_1} + D_{v_1} + D_{\theta_1} + \cG^S + \cG^R)\,ds + C\delta_0
    \end{aligned}
\end{equation*}
for some constant $C_5>1$.
\end{proof}

\subsection{Proof of Proposition~\ref{prop:apri}}\label{sec:lemH2}
In this subsection, we complete the proof of Proposition~\ref{prop:apri}.

To this end, let $\hat{M}_2 \geq 1$ be a positive constant, which will be chosen later. Combining Lemma~\ref{lem:vutq_2}, Lemma~\ref{lem:qth_2}, and Lemma~\ref{lem:phi_2} multiplied by $\hat{M}_2^2$, 1, and $\frac{1}{4C_5}$, respectively, together with Lemma~\ref{lem:estK}, we have
\[
\begin{aligned}
    &\hat{M}_2^2 \|(\phi,\psi,\vt,\sqrt{\tau}Q)_{\x\x}\|_{L^2}^2-\tau\|\vt_{\xi\xi}\|_{L^2}^2 + \hat{M}_2^2 \int_0^t (D_{q_2} + D_{u_3})\,ds + \frac{1}{4}\int_0^t D_{\th_2}\,ds + \frac{1}{4C_5}\int_0^t D_{v_2}\,ds\\
    &\leq C\hat{M}_2^2 \|(\phi_0,\psi_0,\vt_0,\sqrt{\tau}Q_0)_{\x\x}\|_{L^2}^2 + C\|\sqrt{\tau}Q_{0\x}\|_{L^2}^2 + C\|(\psi_{0\xi},\phi_{0\xi\xi})\|_{L^2}^2 +\|\sqrt{\tau}Q_\xi\|_{L^2}^2+C\tau\ds^{3/4} \\
    &\quad + C\hat{M}_2^2(\e_1 + \delta_S^{1/4} + (\e_R\delta_R)^{1/2})\int_0^t \left(\cG^R + \cG^S + \sum_{i=1}^2 (D_{v_i} + D_{u_i} + D_{\th_i} + D_{q_i})\right)\,ds\\
    &\quad + C\hat{M}_2^2 \delta_S^2 \int_0^t |\dot{X}|^2\,ds + C_4\int_0^t(\tau(D_{q_2} + D_{u_2}) + D_{q_1})\,ds + \frac{1}{4}\int_0^t D_{u_2}\,ds + \frac{1}{4}\|\psi_{\x}\|_{L^2}^2+ C\hat{M}_2^2\delta_0^{1/8}.
\end{aligned}
\]

Since $0<\tau<M_m$, we fix $\hat{M}_2>0$ by
\[
\hat{M}_2^2:=\max\{2,4C_4, 4(1+C_4)M_m\}.
\]
Then,
\[
\hat{M}_2^2-\tau\ge\frac34\hat{M}_2^2,\qquad \hat{M}_2^2-C_4\tau\ge\frac34\hat{M}_2^2.
\]
For this fixed $\hat{M}_2$, we choose $\delta_0$ and $\e_1$ sufficiently small so that
\[
C\hat{M}_2^2\left(\e_1+\delta_0^{1/4}\right)\le\min\left\{\frac18,\frac{1}{8C_5}\right\}.
\]
The terms involving $D_{v_2}$, $D_{\theta_2}$, and $D_{q_2}$ on the right-hand side can then be absorbed into the left-hand side.
Therefore, we obtain 
\[
\begin{aligned}
    &\|(\phi,\psi,\vt,\sqrt{\tau}Q)_{\x\x}\|_{L^2}^2 + \int_0^t (D_{q_2} + D_{u_3})\,ds + \int_0^t D_{\th_2}\,ds + \int_0^t D_{v_2}\,ds\\
    &\leq C\|(\phi_0,\psi_0,\vt_0,\sqrt{\tau}Q_0)_{\x\x}\|_{L^2}^2 + C\|(\psi_{0},\sqrt{\tau}Q_{0})_{\x}\|_{L^2}^2\\
    &\quad + C(\e_1 + \delta_S^{1/4} + (\e_R\delta_R)^{1/2})\int_0^t \left(\cG^R + \cG^S + (D_{v_1} + D_{u_1} + D_{\th_1} + D_{q_1}+ D_{u_2})\right)\,ds\\
    &\quad + C \delta_S^2 \int_0^t |\dot{X}|^2\,ds + C_6 \left[\int_0^t(D_{u_2} + D_{q_1})\,ds + \|\psi_{\x}\|_{L^2}^2 +\|\sqrt{\tau}Q_\xi\|_{L^2}^2\right] +C\delta_0^{1/8}.
\end{aligned}
\]
for some constant $C_6\ge 1$. Multiplying $\frac{1}{2C_6}$ to the above inequality, adding the $H^1$ estimate in Lemma~\ref{lem:mainH1}, and using the smallness of $\delta_S$ and $\e_1$, we obtain the desired estimate in Proposition~\ref{prop:apri}.

\section{Proof of Theorem~\ref{thm:rl}}\label{sec:rl}
\setcounter{equation}{0}
In this section, we prove Theorem~\ref{thm:rl}. To this end, we denote by $(v^\tau,u^\tau,\th^\tau,q^\tau)$ the solution to the NSCC system \eqref{eq:tx_sys} corresponding to the relaxation parameter $\tau>0$, and by $\tU^{\tau}$ the corresponding composite wave. We note that the dependence of $\tU^{\tau}$ on $\tau$ arises only through the viscous shock wave and its shift. We therefore write 
\[
(U^S)^{\tau} := U^S(x-\s t), \quad (U^S)^{\tau,X_\tau} := U^S(x-\s t - X_\tau(t)), 
\]
where $U^S$ and $X_\tau$ denote the viscous shock profile and shift function, respectively, corresponding to the relaxation parameter $\tau>0$.

Recall from Proposition~\ref{prop:apri} that for any $0<\tau < M_m$ and for any $t>0$, it holds that
\begin{equation}\label{est:apinf}
\begin{aligned}
    &\|(v^\tau-\tv^{\tau}, u^\tau-\tu^\tau, \theta^\tau-\tth^\tau, \sqrt{\tau}(q^\tau-\tq^\tau))(t, \cdot)\|_{H^2}^2 + \ds\int_{0}^{t}|\sX_\tau(s)|^2\,ds \\
    &+ \int_{0}^{t}\left(\cG^S + \cG^R\right)\,ds + \int_{0}^{t} \|(v^\tau-\tv^\tau,\theta^\tau-\tth^\tau)_\xi\|_{H^1}^2\,ds + \int_{0}^{t}\|(u^\tau-\tu^\tau)_{\xi}\|_{H^2}^2\,ds +\int_{0}^{t}\|q^\tau-\tq^\tau\|_{H^2}^2\,ds \\
    &\le C_0 \|\big(v_0-\tv^\tau(0,\cdot), u_0-\tu^\tau(0,\cdot), \theta_0-\tth^\tau(0,\cdot), \sqrt{\tau}(q_0^\tau-\tq^\tau(0,\cdot)) \big)\|_{H^2}^2 + C_0\delta_0^{1/8}.
\end{aligned}
\end{equation}
For any fixed $T>0$, Lemma~\ref{thm:ex} provides the following uniform bounds on the viscous shock profiles:
\begin{equation}\label{est:vsunif}
  \begin{aligned}
    &\|((v^S)^{\tau} - v_m, (u^S)^\tau - u_m, (\th^S)^\tau - \th_m)\|_{L^2(\mathbb{R}_-)} + \|((v^S)^{\tau} - v_+, (u^S)^\tau - u_+, (\th^S)^\tau - \th_+)\|_{L^2(\mathbb{R}_+)}\\
    &\qquad +\|((v^S)^{\tau}_{\x},(u^S)^{\tau}_{\x},(\th^S)^{\tau}_{\x})\|_{H^2(\mathbb{R})} +\|(q^S)^{\tau}\|_{H^3(\mathbb{R})} \leq C.
\end{aligned}  
\end{equation}
Together with the assumption \eqref{hyp:id} on the initial data,
these bounds imply that the right-hand side of \eqref{est:apinf}
is bounded uniformly in $\tau$. Consequently, \eqref{est:apinf}
provides uniform bounds for all the quantities on its left-hand
side, independently of $\tau$ and $t\in[0,T]$.

Moreover, the uniform bounds in \eqref{est:vsunif} imply that, up to a subsequence, there exists $(q^S)^0\in L^\infty(0,T;H^2(\mathbb{R}))$ such that 
\begin{equation}\label{VSrel}
\begin{aligned}
    &((v^S)^{\tau},(u^S)^{\tau},(\th^S)^{\tau},(q^S)^\tau) \to ((v^S)^{0},(u^S)^{0},(\th^S)^{0},(q^S)^0) \quad \text{in }  C([0,T];H^2_{loc}(\mathbb{R})), \, \, \text{as } \tau \to 0+,
\end{aligned}
\end{equation}
where $((v^S)^{0},(u^S)^{0},(\th^S)^{0})$ denotes the viscous shock wave for the Navier--Stokes--Fourier system connecting $(v_m,u_m,\th_m)$ to $(v_+,u_+,\th_+)$. Moreover, since $(q^S)^\tau$ is bounded in $C([0,T];H^3(\mathbb{R}))$, we have
\[
\tau (q^S)^{\tau}_\x \to 0 \quad \text{in } C([0,T];H^2(\mathbb{R})).
\]
\begin{remark}
    Passing to the limit in \eqref{eq:vs}$_4$, and using \eqref{VSrel}, we obtain
\begin{equation*}
    (q^S)^0 = -\kappa \frac{(\th^S)_\x^0}{(v^S)^0}.
\end{equation*}
\end{remark}
We next consider the convergence of the shifts $X_\tau$.
Observe that the shifts $X_\tau$ are uniformly bounded on $[0,T]$ by $|X_\tau|\leq C\e_1 t \leq C\e_1 T$. Moreover, since $\|\sX_\tau\|_{L^2(0,T)}$ is uniformly bounded from \eqref{est:apinf}, we have
\[
|X_\tau(t) - X_\tau(s)| \leq \|\sX_\tau\|_{L^2(0,T)}|t-s|^{1/2}
 \leq C|t-s|^{1/2}.
\] 
Thus, the family $X_\tau$ is uniformly bounded and equicontinuous on $[0,T]$. By the Arzela--Ascoli theorem, it is precompact in $C([0,T])$. Hence, up to a subsequence, there exists $X_0 \in C([0,T])$ such that
\[
X_\tau \to X_0 \quad \text{in } C([0,T]).
\]
We now claim that, up to a subsequence, 
\begin{equation}\label{VSconv}
    \begin{aligned}
        &((v^S)^{\tau,X_\tau},(u^S)^{\tau,X_\tau},(\th^S)^{\tau,X_\tau},(q^S)^{\tau,X_\tau}) \\
        &\quad \quad \to ((v^S)^{0,X_0},(u^S)^{0,X_0},(\th^S)^{0,X_0},(q^S)^{0,X_0}) \,\, \text{in } C([0,T];H^2_{loc}(\mathbb{R})).
    \end{aligned}
\end{equation}
Indeed, we write
\[
\begin{aligned}
    |(v^S)^{\tau,X_\tau} - (v^S)^{0,X_0}| \leq |(v^S)^{\tau,X_\tau} - (v^S)^{\tau,X_0}| + |(v^S)^{\tau,X_0} - (v^S)^{0,X_0}|=:I_1 + I_2.
\end{aligned}
\]
For $I_1$, using the uniform $H^2$-bound for $(v^S)^{\tau}_\x$, we have
\[
\sup_{t \in [0,T]}\|(v^S)^{\tau,X_\tau} - (v^S)^{\tau,X_0}\|_{H^2(\mathbb{R})} \leq \sup_{t \in [0,T]}|X_\tau(t) - X_0(t)|\|(v^S)_\x\|_{H^2(\mathbb{R})} \to 0, \quad \text{as } \tau \to 0+.
\]
For $I_2$, it follows directly from \eqref{VSrel} that $I_2 \to 0$ in $C([0,T];H^2_{loc}(\mathbb{R}))$. A similar argument applies to $(u^S)^{\tau,X_\tau}, (\th^S)^{\tau,X_\tau}$, and $(q^S)^{\tau,X_\tau}$. This proves \eqref{VSconv}.

Therefore, by \eqref{VSconv} and \eqref{def:cw}, we have 
\begin{equation}\label{tUconv}
    \begin{aligned}
        &\tv^\tau = v^R + (v^S)^{\tau,X_\tau} - v_m \to v^R + (v^S)^{0,X_0} - v_m =: \tv^0 \quad \text{in } C([0,T];H^2_{loc}(\mathbb{R})),\\
        &\tu^\tau = u^R + (u^S)^{\tau,X_\tau} - u_m \to u^R + (u^S)^{0,X_0} - u_m =: \tu^0 \quad \text{in } C([0,T];H^2_{loc}(\mathbb{R})),\\
        &\tth^\tau = \th^R + (\th^S)^{\tau,X_\tau} - \theta_m \to \th^R + (\th^S)^{0,X_0} - \th_m =: \tth^0 \quad \text{in } C([0,T];H^2_{loc}(\mathbb{R})),\\
        &\tq^\tau = (q^S)^{\tau,X_\tau} - \kappa\frac{\th_\x^R}{v^R} \to (q^S)^{0,X_0} - \kappa\frac{\th_\x^R}{v^R}=: \tq^0 \quad \text{in } C([0,T];{H^1_{loc}}(\mathbb{R})).
    \end{aligned}
\end{equation}
On the other hand, by \eqref{hyp:id} and \eqref{est:apinf}, $(\phi^\tau,\psi^\tau,\vt^\tau)$ is uniformly bounded in $L^\infty(0,T;H^2(\mathbb{R}))$. Moreover, it follows from \eqref{eq:pertur_sys} and \eqref{est:apinf} that $(\phi^\tau_t,\psi^\tau_t,\vt^\tau_t)$ is uniformly bounded in $L^2(0,T;H^1(\mathbb{R}))$. Therefore, by the Aubin--Lions Lemma, up to a subsequence, there exists $(\phi^0,\psi^0,\vt^0)$ such that 
\[
(\phi^0,\psi^0,\vt^0) \in L^\infty(0,T;H^2(\mathbb{R})), \quad (\phi^0_t,\psi^0_t,\vt^0_t) \in  L^2(0,T;H^1(\mathbb{R})),
\]
and
\[
(\phi^\tau,\psi^\tau,\vt^\tau) \to (\phi^0,\psi^0,\vt^0) \,\, \text{in } C([0,T];H^1_{loc}(\mathbb{R})).
\]
Combining with \eqref{tUconv}, we deduce that 
\begin{equation}\label{relvuth}
    (v^\tau,u^\tau,\th^\tau) \to (\phi^0 + \tv^0, \psi^0 + \tu^0, \vt^0 + \tth^0) =: (v^0,u^0,\th^0) \quad \text{in } C([0,T];H^1_{loc}(\mathbb{R})).
\end{equation}
Now, since $\sqrt{\tau}Q^\tau$ is uniformly bounded in $L^\infty(0,T;H^2(\mathbb{R}))$ by \eqref{est:apinf}, we have 
\[
\tau Q_t^\tau \to 0 \, \, \text{in } \mathcal{D}'((0,T) \times \mathbb{R}).
\]
Moreover, it follows from $\eqref{tUconv}_4$ that  $\tau \tq^{\tau}_t \to 0$ in $\mathcal{D}'((0,T)\times \mathbb{R})$. Hence, we obtain
\begin{equation}\label{tqto0}
   \tau q^\tau_t \to 0 \, \, \text{in } \mathcal{D}'((0,T) \times \mathbb{R}).
\end{equation}
On the other hand, since $Q^\tau$ is uniformly bounded in $L^2(0,T;H^2(\mathbb{R}))$ by \eqref{est:apinf},  there exists $Q^0 \in L^2(0,T;H^2(\mathbb{R}))$ such that
\[
Q^\tau \rightharpoonup Q^0 \quad \text{in } L^2(0,T;H^2(\mathbb{R})).
\]
Together with \eqref{tUconv}, we have 
\begin{equation}\label{qtauconv}
    q^\tau \rightharpoonup Q^0 + \tq^0 =: q^0 \quad \text{in } L^2(0,T;H^1(\mathbb{R})). 
\end{equation}
Passing to the limit for \eqref{eq:t_xi_sys}$_4$ and using \eqref{relvuth}, we further obtain 
\begin{equation}\label{id:q0}
    q^0 = -\kappa\frac{\th^0_\x}{v^0}.
\end{equation}
Finally, passing to the limit in \eqref{eq:t_xi_sys} and using \eqref{relvuth}, \eqref{tqto0}, \eqref{qtauconv}, and \eqref{id:q0}, we conclude that the limit $(v^0,u^0,\th^0)$ is a strong solution to the Navier--Stokes--Fourier system.


\begin{appendix}
\section{Proof of Lemma \ref{lem:cP_i}}\label{app:Pi}
\setcounter{equation}{0}
For convenience, we write $W^R:=(v^R,u^R,\theta^R)$ in this section.
Recall that from \eqref{def:p}, we have
\begin{equation*}
    \begin{aligned}
        \cP_i := \cP_i^I + \cP_i^R,\quad i=1,2,3,
    \end{aligned}
\end{equation*}
where $\cP_i^I$ and $\cP_i^R$ are defined in $\eqref{def:p^I}$ and $\eqref{def:p^R}$, respectively. First, by using $|u^R_\xi| \sim |v^R_\xi|$, $|u^R_{\xi\xi}|\leq C|v^R_{\xi\xi}|+C|(v^R_{\x})^2|$, and Lemma \ref{lem:rar_prop}, we have
\begin{equation}\label{est:p^r_1}
    \begin{aligned}
        \int_0^t\|\left(\cP_1^R\right)_\xi\|_{L^2}^2\,ds 
        &=\int_0^t \int_\R \left|-\mu\left(\frac{u^R_\xi}{v^R}\right)_{\xi\xi} \right|^2\,d\x\,ds\\
        &\le C\int_0^t\left(\|W^R_{\xi\xi\xi}\|_{L^2}^2 + \|W^R_{\xi\xi}\|_{L^4}^4 + \|W^R_\xi\|_{L^4}^4 + \|W^R_\xi\|_{L^8}^8\right)\,ds \le C\ds.
    \end{aligned}
\end{equation}

Similarly, we have
\begin{equation*}
    \begin{aligned}
        (\cP_2^R)_{\xi} &= \left(-\mu\frac{(u^R_\xi)^2}{v^R} - \kappa\left(\frac{\theta^R_\xi}{v^R}\right)_\xi\right)_{\xi} = -\mu\frac{2u^R_\xi u^R_{\xi\xi}}{v^R} + \mu\frac{(u^R_\xi)^2 v^R_\xi}{(v^R)^2} - \kappa\left(\frac{\theta^R_{\xi\xi}}{v^R} - \frac{\theta^R_\xi v^R_\xi}{(v^R)^2}\right)_{\xi} \\
        & = -\mu\frac{2u^R_\xi u^R_{\xi\xi}}{v^R} + \mu\frac{(u^R_\xi)^2 v^R_\xi}{(v^R)^2} - \kappa\left(\frac{\theta^R_{\xi\xi\xi}}{v^R} - 2\frac{\theta^R_{\xi\xi}v^R_\xi}{(v^R)^2} -\frac{\theta^R_\xi v^R_{\xi\xi}}{(v^R)^2} + 2\frac{\theta^R_\xi (v^R_\xi)^2}{(v^R)^3}\right),
    \end{aligned}
\end{equation*}
and
\begin{equation*}
    \begin{aligned}
        |(\cP^R_2)_{\xi\xi}| &=\left|\left(-\mu\frac{(u^R_\xi)^2}{v^R} - \kappa\left(\frac{\theta^R_\xi}{v^R}\right)_\xi\right)_{\xi\xi}\right|\\
        &\le C\bigg(|u^R_{\xi\xi}|^2 + |u^R_\xi||u^R_{\xi\xi\xi}| + |u^R_\xi||u^R_{\xi\xi}||v^R_\xi| + |u^R_\xi|^2|v^R_{\xi\xi}| + |u^R_\xi|^2|v^R_\xi|^2 + |\theta^R_{\xi\xi\xi\xi}| \\
        &\quad + |\theta^R_{\xi\xi\xi}||v^R_\xi| + |\theta^R_{\xi\xi}||v^R_{\xi\xi}| + |\theta^R_{\xi\xi}||v^R_\xi|^2 + |\theta^R_\xi||v^R_{\xi\xi\xi}| + |\theta^R_\xi||v^R_{\xi\xi}||v^R_\xi| + |\theta^R_\xi||v^R_\xi|^3 \bigg).
    \end{aligned}
\end{equation*}

By Lemma~\ref{lem:rar_prop}, we get
\begin{equation}\label{est:p^r_2}
    \begin{aligned}
        \int_0^t \|(\cP^R_2)_{\xi}\|_{H^1}^2\,ds \le C\int_0^t\left(\|(W^R_{\xi\xi\xi\xi},W^R_{\xi\xi\xi})\|_{L^2}^2 + \|(W^R_{\xi\xi\xi},W^R_{\xi\xi},W^R_\xi)\|_{L^4}^4 + \|W^R_\xi\|_{L^8}^8 \right)\,ds \le C\ds. 
    \end{aligned}
\end{equation}

For $\cP_3^R$, we use \eqref{eq:sr_sys} to obtain
\begin{equation*}
    \begin{aligned}
        (\cP_3^R)_\xi 
        &= \tau\kappa \left(\frac{1}{v^R}\frac{\gamma-1}{R}\left(p^Ru^R_\xi\right)_\xi + \frac{\theta^R_\xi}{(v^R)^2}u^R_\xi\right)_\xi \\
        &= \tau \kappa \bigg(\frac{\gamma-1}{Rv^R}\bigg[p^R_{\xi\xi}u^R_\xi + 2p^R_\xi u^R_{\xi\xi} + p^R u^R_{\xi\xi\xi} - \frac{v^R_\xi}{v^R}(p^R_\xi u^R_\xi + p^Ru^R_{\xi\xi})\bigg] \\
        &\qquad\quad+\frac{\theta^R_{\xi\xi}u^R_\xi+\theta^R_\xi u^R_{\xi\xi}}{(v^R)^2} - 2\frac{\theta^R_\xi u^R_{\xi}v^R_\xi}{(v^R)^3}\bigg),
    \end{aligned}
\end{equation*}
and
\begin{equation*}
    \begin{aligned}
        |(\cP_3^R)_{\xi\xi}| 
        &\le C\tau \bigg( |p^R_{\xi\xi\xi}||u^R_\xi| + |p^R_{\xi\xi}||u^R_{\xi\xi}| + |p^R_\xi||u^R_{\xi\xi\xi}| + |u^R_{\xi\xi\xi\xi}| + \left(|v^R_{\xi\xi}| + |v^R_\xi|^2\right)\left(|p^R_\xi||u^R_\xi| + |u^R_{\xi\xi}|\right) \\
        &\qquad + |v^R_\xi|\left(|p^R_{\xi\xi}||u^R_\xi| + |p^R_\xi||u^R_{\xi\xi}| + |u^R_{\xi\xi\xi}|\right) + |\theta^R_{\xi\xi\xi}||u^R_\xi| + |\theta^R_{\xi\xi}||u^R_{\xi\xi}| + |\theta^R_{\xi\xi}||u^R_\xi||v^R_\xi| \\
        &\qquad + |\theta^R_\xi||u^R_{\xi\xi\xi}| + |\theta^R_\xi||u^R_{\xi\xi}||v^R_\xi| + |\theta^R_\xi||u^R_\xi||v^R_{\xi\xi}| + |\theta^R_\xi||u^R_\xi||v^R_\xi|^2\bigg).
    \end{aligned}
\end{equation*}
Using Lemma~\ref{lem:rar_prop}, $|p^R_\x| \leq C\left(|\theta^R_\xi| + |v^R_\xi|\right)$ together with the estimates
\begin{equation*}
    \begin{aligned}
        |p^R_{\xi\xi}| 
        &\le C\left(|\theta^R_{\xi\xi}| + |\theta^R_\xi||v^R_\xi| + |v^R_{\xi\xi}| + |v^R_\xi|^2\right), \\
        |p^R_{\xi\xi\xi}| &\le C\left(|\theta^R_{\xi\xi\xi}| + |\theta^R_{\xi\xi}||v^R_\xi| + |\theta^R_\xi||v^R_{\xi\xi}| + |\theta^R_\xi||v^R_\xi|^2 + |v^R_{\xi\xi\xi}| + |v^R_{\xi\xi}||v^R_\xi| + |v^R_\xi|^3\right),
    \end{aligned}
\end{equation*}

we obtain
\begin{equation}\label{est:p^r_3}
    \begin{aligned}
        \int_0^t \|(\cP^R_3)_{\xi}\|_{H^1}^2\,ds \le C\int_0^t \left(\|(W^R_{\xi\xi\xi\xi},W^R_{\xi\xi\xi})\|_{L^2}^2 + \|(W^R_{\xi\xi\xi}, W^R_{\xi\xi},W^R_{\xi})\|_{L^4}^4 + \|W^R_\xi\|_{L^8}^8\right)\,ds \le C\ds.
    \end{aligned}
\end{equation}

Similarly, using
\begin{equation*}
        \begin{aligned}
            (\tp-p^R-p^S)_\xi &= R\theta^R_\xi\left(\frac{1}{\tv}-\frac{1}{v^R}\right) + R\theta^S_\xi\left(\frac{1}{\tv}-\frac{1}{v^S}\right)-v^R_\xi\left(\frac{\tp}{\tv}-\frac{p^R}{v^R}\right)-v^S_\xi\left(\frac{\tp}{\tv}-\frac{p^S}{v^S}\right),
        \end{aligned}
    \end{equation*}

we have
\begin{equation}\label{est:p^i_1}
    \begin{aligned}
        |(\cP^I_1)_\xi| &=\left|\left(\tp - p^R - p^S\right)_{\xi\xi} + \mu\left( u^R_\xi\frac{(v^S-v_m)}{\tv v^R} + u^S_\xi\frac{(v^R-v_m)}{\tv v^S}\right)_{\xi\xi}\right| \\
        &\le C\bigg( |(v^R_{\xi\xi},(v^R_\xi)^2, v^R_{\xi\xi\xi}, v^R_{\xi\xi}v^R_\xi, (v^R_\xi)^3)|\big(|v^S-v_m| + |\theta^S-\theta_m|\big) \\
        &\qquad + |(v^S_{\xi\xi},(v^S_\xi)^2, v^S_{\xi\xi\xi}, v^S_{\xi\xi}v^S_\xi, (v^S_\xi)^3)|\big(|v^R-v_m| + |\theta^R-\theta_m|\big) \\
        &\qquad + |v^S_\xi||(v^R_{\xi\xi}, (v^R_\xi)^2)| + |v^R_\xi||(v^S_{\xi\xi}, (v^S_\xi)^2)| + |v^S_\xi||v^R_\xi|\bigg) .
    \end{aligned}
\end{equation}

Next, note that
\begin{equation*}
    \begin{aligned}
        (\cP_2^I)_\xi 
        & = \left(u^R_\xi(\tp-p^R) + u^S_\xi(\tp-p^S)\right)_\xi  -\mu\left(-\frac{(u^R_\xi)^2}{\tv v^R}(v^S-v_m) - \frac{(u^S_\xi)^2}{\tv v^S}(v^R-v_m) + \frac{2u^S_\xi u^R_\xi}{\tv}\right)_\xi.
    \end{aligned}
\end{equation*}
Using $|v^S-v_m|\sim|\th^S-\th_m|$ together with the estimates
\begin{equation*}
    \begin{aligned}
        &|\tp-p^R| \le C|v^S-v_m|, \quad \quad
        |(\tp - p^R)_\xi| \le C\left(|v^R_\xi||v^S-v_m| + |v^S_\xi|\right), \\
        &|(\tp - p^R)_{\xi\xi}| \le C\left((|v^R_{\xi\xi}| + |v^R_\xi|^2)|v^S-v_m| + |v^S_\xi|^2 + |v^S_\xi||v^R_\xi| + |v^S_{\xi\xi}|\right),
    \end{aligned}
\end{equation*}
we deduce that
\begin{equation}\label{est:p^i_21}
    \begin{aligned}
        |(\cP_2^I)_\xi| \le C\Big(&\big|(u_{\xi\xi}^R,(u_\xi^R)^2,u_\xi^Ru_{\xi\xi}^R,(u_\xi^R)^3)\big||v^S-v_m| + \big|(u_{\xi\xi}^S,(u_\xi^S)^2, u_\xi^Su_{\xi\xi}^S,(u_\xi^S)^3)\big||v^R-v_m| \\
        & + |u_{\xi\xi}^R||u_\xi^S| + |u_\xi^R||u_{\xi\xi}^S| + |u_\xi^Ru_\xi^S| \big( 1 + |u_\xi^R| + |u_\xi^S| \big) \Big),
\end{aligned}
\end{equation}
and
\begin{equation}\label{est:p^i_2}
    \begin{aligned}
        |(\cP^I_2)_{\xi\xi}| 
        &\le C\bigg(\left|\left(u^R_{\xi\xi\xi},u^R_{\xi\xi}u^R_\xi, (u^R_\xi)^3, (u^R_{\xi\xi})^2, u^R_\xi u^R_{\xi\xi\xi}, (u^R_\xi)^2u^R_{\xi\xi}, (u^R_\xi)^4\right)\right|\left|v^S-v_m\right| \\
        &\qquad + \left|\left(u^S_{\xi\xi\xi},u^S_{\xi\xi}u^S_\xi, (u^S_\xi)^3, (u^S_{\xi\xi})^2, u^S_\xi u^S_{\xi\xi\xi}, (u^S_\xi)^2u^S_{\xi\xi}, (u^S_\xi)^4\right)\right|\left|v^R-v_m\right| \\
        &\qquad + \left(|u^R_{\xi\xi}| + |u^R_\xi|^2 + |u^R_\xi||u^R_{\xi\xi}| + |u^R_{\xi\xi\xi}| + |u^R_\xi|^3\right)|u^S_\xi| \\
        &\qquad + \left(|u^S_{\xi\xi}| + |u^S_{\xi}|^2 + |u^S_\xi||u^S_{\xi\xi}| + |u^S_{\xi\xi\xi}| + |u^S_\xi|^3\right)|u^R_\xi| \\
        &\qquad + |u^R_\xi|^2|u^S_{\xi\xi}| + |u^S_\xi|^2|u^R_{\xi\xi}| + |u^R_\xi|^2|u^S_\xi|^2 + |u^S_{\xi\xi}||u^R_{\xi\xi}| \bigg).
    \end{aligned}
\end{equation}

Similarly, we obtain
\begin{equation}\label{est:p^i_31}
    \begin{aligned}
        |(\cP_3^I)_\xi| &= \left|\kappa\left(-\frac{\theta_\xi^R}{\tv v^R}(v^S-v_m)-\frac{\theta_\xi^S}{\tv v^S}(v^R-v_m)\right)_\xi\right|\\
        &\le C\Big(\big(|\theta_{\xi\xi}^R|+|u_\xi^R|^2\big)|v^S-v_m|+\big(|\theta_{\xi\xi}^S|+|u_\xi^S|^2\big)|v^R-v_m|+|u_\xi^R||u_\xi^S|\Big),
    \end{aligned}
\end{equation}
and
\begin{equation}\label{est:p^i_3}
    \begin{aligned}
        |\left(\cP_3^I\right)_{\xi\xi}| 
        & = \left|\kappa \left( - \frac{\theta^R_\xi}{\tv v^R}(v^S-v_m) - \frac{\theta^S_\xi}{\tv v^S}(v^R-v_m)\right)_{\xi\xi}\right|\\
        &\le C\bigg(|(u^R_{\xi\xi\xi}, u^R_{\xi\xi}u^R_\xi, (u^R_\xi)^3)||v^S-v_m| + |(u^S_{\xi\xi\xi}, u^S_{\xi\xi}u^S_\xi, (u^S_\xi)^3)||v^R-v_m| \\ 
        & \qquad + |(u^R_{\xi\xi}, (u^R_\xi)^2)||u^S_\xi| + |(u^S_{\xi\xi}, (u^S_\xi)^2)||u^R_\xi|\bigg).
    \end{aligned}
\end{equation}

Therefore, from \eqref{est:p^i_1}, \eqref{est:p^i_21}, \eqref{est:p^i_2}, \eqref{est:p^i_31}, \eqref{est:p^i_3}, \eqref{eq:Ri_est}, and Lemma~\ref{thm:ex}, we have
\begin{equation*}
    \begin{aligned}
        \int_0^t\left(\sum_{i=1}^3\|(\mathcal P_i^I)_\xi\|_{L^2}^2 +\|(\mathcal P_2^I,\mathcal P_3^I)_{\xi\xi}\|_{L^2}^2 \right)\,ds \le C\int_0^t\|(R_1,R_2,R_3)\|_{L^2}^2\,ds \le C\ds.
    \end{aligned}
\end{equation*}

These estimates, together with \eqref{est:p^r_1}, \eqref{est:p^r_2}, and \eqref{est:p^r_3}, complete the proof of Lemma \ref{lem:cP_i}.

\qed
\end{appendix}

\vspace{0.3cm}
\noindent \textbf{Statements and Declarations}\\

\noindent \textbf{Declaration of the use of AI:} Generative AI was used solely to assist with the final editing and proofreading of this manuscript. All results and proofs are made by the authors.\vspace{0.3cm}

\noindent \textbf{Data availability:} No datasets were generated or analyzed during the current study. \vspace{0.3cm}

\noindent \textbf{Conflict of interest:} The authors declare that they have no conflicts of interest with this work.


\bibliographystyle{acm}
	\bibliography{reference}

\end{document}